\documentclass{amsart}
\usepackage[utf8]{inputenc}
\usepackage{amsmath, amsthm, amssymb}
\usepackage[usenames,dvipsnames,svgnames,table]{xcolor}
\usepackage[margin=1.3in]{geometry}
\usepackage{hyperref}
	\hypersetup{colorlinks=true, allcolors=blue}
\usepackage[noadjust]{cite}
\usepackage{enumerate}
\usepackage{nicefrac,microtype}
	\newcommand{\nfrac}{\nicefrac}
	\newcommand{\sfrac}{\nfrac}
\usepackage{dsfont}
\usepackage{tikz,tikz-3dplot}
    \usetikzlibrary{patterns}
    \usetikzlibrary{calc}
\usepackage[normalem]{ulem}
\usepackage{comment}
\usepackage{stmaryrd}
\usepackage{cancel}

\newcommand{\step}[1]{{\scriptscriptstyle\rm Step{#1}}}

\newtheorem{theorem}{Theorem}[section]
\newtheorem{proposition}[theorem]{Proposition}
	\AddToHook{env/proposition/begin}
		{\zcsetup{countertype={theorem=proposition}}}
\newtheorem{lemma}[theorem]{Lemma}
	\AddToHook{env/lemma/begin}
		{\zcsetup{countertype={theorem=lemma}}}

	\AddToHook{env/definition/begin}
		{\zcsetup{countertype={theorem=definition}}}

	\AddToHook{env/remark/begin}
		{\zcsetup{countertype={theorem=remark}}}
\newtheorem{corollary}[theorem]{Corollary}
	\AddToHook{env/corollary/begin}
		{\zcsetup{countertype={theorem=corollary}}}

\usepackage{zref-clever}
	\newcommand{\Cref}{\zcref[S]}

\newcommand{\E}{\mathbb E}
\newcommand{\N}{\mathbb N}
\newcommand{\PP}{\mathbb P}
\newcommand{\R}{\mathbb R}
\renewcommand{\S}{\mathbb S}

\newcommand{\eps}{\varepsilon}

\newcommand{\dd}{\, \mathrm{d}}

\newcommand{\tr}{\mbox{tr}}
\newcommand{\1}{\mathds{1}}
\newcommand{\rel}[1]{\frac{#1}{\langle#1\rangle}}

\newcommand{\dt}{\,dt}

\newcommand{\ds}{\,ds}

\newcommand{\dpp}{\,dp}
\newcommand{\dq}{\,dq}

\newcommand{\loc}{{\rm loc}}
\newcommand{\Y}[1]{\left(\partial_t + \rel{#1} \cdot\nabla_x\right)}
\newcommand{\Yt}[1]{\left(\partial_t + \tau({#1}) \cdot\nabla_x\right)}

\DeclareMathOperator{\dist}{dist}

\DeclareMathOperator{\Id}{Id}
\DeclareMathOperator{\supp}{supp}
\DeclareMathOperator{\Tr}{Tr}
\DeclareMathOperator{\Vac}{\mathcal R_{Vac}}
\DeclareMathOperator{\Fill}{\mathcal R_{Fill}}
\DeclareMathOperator{\Int}{Int}

\newcommand{\QRL}{{\mathcal Q}_{\rm RL}}

\renewcommand{\tt}{\langle t \rangle}
\newcommand{\ott}{\langle \sfrac1t \rangle}

\newcommand{\pp}{\langle p\rangle}
\newcommand{\qq}{\langle q\rangle}
\newcommand{\cdcd}{\langle \cdot \rangle}
\newcommand{\ppo}{\langle p_0\rangle}
\newcommand{\bpp}{\langle \bar p\rangle}

\newcommand{\cF}{\mathcal F}

\newcommand{\cO}{\mathcal O}
\newcommand{\cP}{\mathcal P}

\newcommand{\cV}{\mathcal V}

\newcommand{\be}{\begin{equation}}
\newcommand{\ee}{\end{equation}}

\numberwithin{equation}{section}

\newcommand{\masscore}{
		\def\r{1}
		\def\len{3}
		\begin{tikzpicture}
		  \draw[<->](-\len,0) -- (\len,0)
		  	node[below] {\tiny $x$};
		  \draw[<->](0,-.25) -- (0,1.15*\len)
		  	node[right] {\tiny $p$};	  
		  \fill[red,opacity=.5] (0,\len/1.5) circle (\r);
	  
		  \filldraw (0,\len/1.5) circle (1.5pt) node[below right] {\tiny$(x_0,p_0)$};
	
	\end{tikzpicture}
	\quad\quad
		\begin{tikzpicture}
		  \draw[<->](-\len,0) -- (\len,0)
		  	node[below] {\tiny $x$};
		  \draw[<->](0,-.25) -- (0,1.15*\len)
		  	node[right] {\tiny $p$};	  
		    \foreach \i in {0,1,2,...,8} {
				\fill[red!30] (0+0.05*\i, \len/1.5) circle ({\r/(1+.04*\i)});
			}
		    \foreach \i in {0,1,2,...,8} {
				\draw[draw=red] (0+0.05*\i, \len/1.5) circle ({\r/(1+.04*\i)});
			}
		  \draw[thick, fill = black!30] (0,\len/1.5) circle (\r/5);
			\filldraw (0,\len/1.5) circle (1.5pt);%
	
	\end{tikzpicture}
}

\newcommand{\spreadinginp}{
		\def\r{.5}
		\def\len{2}
		\def\s{.9}
		\begin{tikzpicture}[scale=\s]
		  \draw[<->](-\len,0) -- (\len,0)
		  	node[below] {\tiny $x$};
		  \draw[<->](0,-\len) -- (0,\len)
		  	node[above] {\tiny $p$};	  
		  \fill[red, opacity =.75, thick] (0,0) circle (\r);
		  \node at (0, -1.25*\len) {Step one: mass core};
	
	\end{tikzpicture}
	\qquad
		\def\len{2}
		\def\N{40}
		\def\eps{0.0005}
		\begin{tikzpicture}[scale=\s]
		  \draw[<->](-\len,0) -- (\len,0)
		  	node[below] {\tiny $x$};
		  \draw[<->](0,-\len) -- (0,\len)
		  	node[above] {\tiny $p$};
		\fill[fill=gray, opacity=.3] (0,0) circle (\r);
		\foreach \i in {1,...,\N} {
			\pgfmathsetmacro{\ya}{\len*(\i-1)/\N}
			\pgfmathsetmacro{\yb}{\len*\i/\N}
			\pgfmathsetmacro{\opcty}{100*(1-.5*(\i-1)/\N)^2}

			\fill[red!\opcty, draw=none]
				(-\r/2,\ya-\eps) rectangle (\r/2,\yb+\eps);

			\fill[red!\opcty, draw=none]
				(-\r/2,-\yb-\eps) rectangle (\r/2,-\ya+\eps);
  }
  
		  \node at (0, -1.25*\len) {Step two: spreading in $p$};
	
	\end{tikzpicture}
	\qquad
\pgfmathsetmacro{\lowerbd}{0.55*\len}
		\begin{tikzpicture}[scale=\s]
		  \draw[<->](-.75*\len,0) -- (.75*\len,0)
		  	node[below] {\tiny $x$};
		  \draw[<->](0,-\len) -- (0,\len)
		  	node[above] {\tiny $p$};
		\fill[gray, opacity = .25] (-\r/2,-\len) rectangle (\r/2,\len);
		\filldraw[fill=red, fill opacity=0.75, draw=none, thick]
			plot[domain=\len:\lowerbd, samples=100, variable=\t]
				({1.25*\t/sqrt(1+\t*\t)}, {\t}) --
			plot[domain=\lowerbd:\len, samples=100, variable=\t]
				({1.25*\t/sqrt(1+\t*\t) - \r}, {\t}) --
			cycle;
		\draw[->, red] (.5*\len, {.5*\lowerbd+.5*\len}) -- (.65*\len,{.5*\lowerbd+.5*\len});
		
		\filldraw[fill=red, fill opacity=0.75, draw=none, thick]
			plot[domain=\len:\lowerbd, samples=100, variable=\t]
				({-1.25*\t/sqrt(1+\t*\t)}, {-\t}) --
			plot[domain=\lowerbd:\len, samples=100, variable=\t]
				({-1.25*\t/sqrt(1+\t*\t)+\r}, {-\t}) --
			cycle;
		\draw[->, red] (-.5*\len, {-.5*\lowerbd-.5*\len}) -- (-.65*\len,{-.5*\lowerbd-.5*\len});

		  \node at (0, -1.25*\len) {Step three: sustained mass};

	\end{tikzpicture}
}

\newcommand{\shortpath}{
		\def\r{.5}
		\def\len{3}
		\begin{tikzpicture}
        
		  \draw[<->](-\len/3,0) -- (\len,0);
		  \draw[<->](0,-\len) -- (0,\len);

        \fill (.75*\len, .75*\len) circle (.05)
            node[above right] {\footnotesize $(x,p)$};
            
        \fill[gray, opacity = .25]
            (0,0) circle  (-\r);;
        \node[below left] at (-.75*\r, -.75*\r) {\scriptsize$\supp f_{\rm in}$};

        \draw[blue, ultra thick, dashed, -> ] (0,\r) -- (0, .7*\len)
            node[rotate=90, midway, above, align=center] {\footnotesize{Diffuse} \\[-.5em] \footnotesize{in $p$}};
        \draw[blue, ultra thick, dashed, ->]
            (0, .75*\len) -- (.7*\len, .75*\len)
            node[midway, above, align=center] {\footnotesize{Transport} \\[-.4em] \footnotesize{in $x$ by $\rel p$}};

        \draw[red, ->, very thick] (\r,0) -- (3*\r,0) node [midway, below] {\footnotesize $\cV_t(x,f_{\rm in})$};

	\end{tikzpicture}
}

\newcommand{\longpath}{
		\def\r{.5}
		\def\len{3}
        \begin{tikzpicture}
        
		  \draw[<->](-\len/3,0) -- (\len,0);
		  \draw[<->](0,-\len) -- (0,\len);

        \fill (.75*\len, -.75*\len) circle (.05)
            node[right] {\footnotesize $(x,p)$};
        \fill[gray, opacity = .25]
            (0,0) circle  (-\r);
            
        \node[below left] at (-.75*\r, -.75*\r) {\scriptsize$\supp f_{\rm in}$};

        \draw[blue, ultra thick, dashed, -> ] (0,\r) -- (0, .7*\len)
            node[rotate=90, midway, above, align=center] {\footnotesize{Diffuse} \\[-.5em] \footnotesize{in $p$}};
        \draw[blue, ultra thick, dashed, ->]
            (0, .75*\len) -- (.7*\len, .75*\len)
            node[midway, above, align=center] {\footnotesize{Transport} \\[-.4em] \footnotesize{in $x$ by $\rel{p_{t,x}}$}};
        \draw[blue, ultra thick, dashed, -> ] (.75*\len,.7*\len) -- (.75*\len, -.7*\len)
            node[rotate=270, pos=.35, above, align=center] {\footnotesize{Diffuse} \\[-.5em] \footnotesize{in $p$}};

        \draw[red, ->, very thick] (\r,0) -- (3*\r,0) node [midway, below] {\footnotesize $\cV_t(x,f_{\rm in})$};

        \fill (.75*\len, .75*\len) circle (.05)
            node[right]{\footnotesize$(x,p_{t,x})$};

	\end{tikzpicture}
}

\newcommand{\doublexponential}{
		\def\r{.5}
		\def\len{4}
        \def\smallscale{.25}
        \begin{tikzpicture}
        
		  \draw[<->](-\len*\smallscale,0) -- (1.25*\len,0)
            node[below]{\tiny $x$};
		  \draw[<->](0,-\len*\smallscale) -- (0,\len)
            node[left]{\tiny $p$};

        \fill[gray, opacity = .25]
            (0,0) circle  (-\r);
        \node[below left] at (-.75*\r, -.75*\r) {\scriptsize$\supp f_{\rm in}$};

        \fill[pattern color=blue, pattern=dots,opacity=.25] (-\len*\smallscale,-\len*\smallscale) rectangle (.75*\len,\len);

        \draw[dotted, - ] (.75*\len,-\len*\smallscale) -- (.75*\len, \len);

        \node[blue, align=center] at (-\len*\smallscale, \len/2) {\tiny nonvacuum \\[-.5em] \tiny $(\footnotesize \eps_{t,x} \tiny > 0)$};

        \node[align=center] at (\len*1.1, \len/2) {\tiny vacuum \\[-.5em] \tiny $( \eps_{t,x} \leq 0)$};

        \draw[red, ->, very thick] (\r,0) -- (3*\r,0) node [midway, below] {\footnotesize $\cV_t(x,f_{\rm in})$};

        \draw[
            red, 
            ultra thick, 
            dashed, 
            variable=\y, 
            domain=.3*\len:\len, 
            samples=100]
            plot ({0.75*\len - 3/(\y^2)}, {\y});
        
        \node[red, align=center] at (.4*\len, .75*\len){\scriptsize\bf exponential \\[-.4em]\scriptsize\bf in \normalsize $\sfrac{1}{\eps_{t,x}}$};
        
        \node[red, align=center] at (.625*\len, .285*\len){\scriptsize\bf double \\[-.5em] \scriptsize\bf exponential\\[-.4em] \scriptsize\bf  in \normalsize $\sfrac{1}{\eps_{t,x}}$};

	\end{tikzpicture}
}

\newcommand{\Rfigure}{
    \begin{tikzpicture}
    \def\len{4}
    \def\os{.1}
    
    \draw[->, thick] (-1.7*\len, 0) -- (1.7*\len, 0) node[right] {\scriptsize $|x|$};
    \draw[->, thick] (0, -0.1*\len) -- (0, .6*\len);

    \node[blue] at (.6*\len, .4*\len) {\scriptsize $R(|x|)$};
    \draw[thick, blue, samples=100, domain=-\len/2:\len/2] 
        plot (\x, {.5*\len*(1 - (16/3)*(\x/\len)^4) });
    \draw[thick,blue,samples=50, domain = \len/2:\len]
        plot (\x, {.5*\len*(8/3 - (16/3)*(\x/\len) + (8/3)*(\x/\len)^2)});
    \draw[thick,blue,samples=50, domain = -\len:-\len/2]
        plot (\x, {.5*\len*(8/3 + (16/3)*(\x/\len) + (8/3)*(\x/\len)^2)});
    \draw[thick, blue] (\len,0) -- ( 1.6*\len,0);
    \draw[thick, blue] (-\len,0) -- (- 1.6*\len,0);

    \draw (\len,.01*\len) -- (\len, -.01*\len) node[below]{\tiny $|x|=1$};
    \draw (.5*\len,.01*\len) -- (.5*\len, -.01*\len) node[below]{\tiny $|x|=
    \sfrac12$};
    \draw (-.5*\len,.01*\len) -- (-.5*\len, -.01*\len) node[below]{\tiny $|x|=\sfrac12$};
    \draw (-\len,.01*\len) -- (-\len, -.01*\len) node[below]{\tiny $|x|=1$};

    \end{tikzpicture}
}

\newcommand{\Aplusminus}{
    \tdplotsetmaincoords{70}{120}
    \begin{tikzpicture}[tdplot_main_coords, scale=1]

        \def\r{.5};
        \def\os{1};
        \def\h{5};
        \draw[thick,<->] (-.75*\h,0,0) -- (.75*\h,0,0) node[anchor=north east]{$y$};
        \draw[thick,<->] (0,-.9*\h,0) -- (0,.9*\h,0) node[anchor=north west]{$x$};
        \draw[thick,<->] (0,0,-.1*\h) -- (0,0,\h+1) node[anchor=south]{$z$};

        \draw[gray, dotted] (\os,-\os,0) -- (\os,-\os,\h);
        \draw[gray, dotted] (\os,0,0) -- (\os,-\os,0) -- (0,-\os,0);
        
        \draw[gray, dotted] (-\os,-\os,0) -- (-\os,-\os,\h);
        \draw[gray, dotted] (-\os,0,0) -- (-\os,-\os,0) -- (0,-\os,0);
        
        \node[circle, minimum size=\r cm, shading=ball, ball color=blue!70!white] at (\os,-\os,\h) {};
        \node[above left,blue] at (\os,-\os,\h+0.25) {\scriptsize $A_+$};
    
        \node[circle, minimum size=\r cm, shading=ball, ball color=red!70!white] at (-\os,-\os,\h) {};
        \node[above left, red] at (-\os,-\os,\h+0.25) {\scriptsize $A_-$};

        \node[below right, DarkGreen] at (0,0,\h) {\scriptsize $\bar p$};
        \node[circle, fill=DarkGreen, minimum size=1.5mm, inner sep=0pt] at (0,0,\h) {};
            
        \node[circle, minimum size= 3.5*\os cm, draw, dashed, thick, DarkGreen,shading=ball, ball color=DarkGreen, opacity=0.1]
            at (0,0,\h) {};
        \begin{scope}[shift={(0,0,\h)}]
            \draw[dashed, thick, color=DarkGreen,opacity=.3] plot[domain=-60:120, samples=90] ({1.75*\os*cos(\x)}, {1.75*\os*sin(\x)}, 0);
        \end{scope}

        \node[right, DarkGreen] at (-1.2*\os,1.2*\os,\h) {\scriptsize $B_r(\bar p)$};

        \node[below right] at (0,4*\os,\h) {\scriptsize $p$};
        \node[circle, fill=black, minimum size=1.25mm, inner sep=0pt] at (0,4*\os,\h) {};

        \draw[gray, dotted] (0,4*\os,0) -- (0,4*\os,\h);
    
    \end{tikzpicture}
}

\usepackage{mathtools}
	\mathtoolsset{showonlyrefs}

\title[Vacuum-filling for the relativistic Landau equation]
{Vacuum-filling and regularity up to the light cone for the relativistic Landau equation}

\author{Christopher Henderson}
\address{Department of Mathematics, University of Maryland, College Park, MD 20742 USA}
\email{ckhend@umd.edu}

\author{Stanley Snelson}
\address{Department of Mathematics and Systems Engineering, Florida Institute of Technology, Melbourne, FL 32901 USA}
\email{ssnelson@fit.edu}

\author{Andrei Tarfulea}
\address{Department of Mathematics, Louisiana State University, Baton Rouge, LA 70803 USA}
\email{tarfulea@lsu.edu}

\author{Maja Taskovi\'c}
\address{Department of Mathematics, Emory University, Atlanta, GA 30322 USA}
\email{maja.taskovic@emory.edu}

\thanks{
The authors thank the Banff International Research Station for its hospitality as this project began at the workshop {\em Recent Progress in Kinetic and Integro-Differential Equations}.  CH was supported by NSF grants DMS-2204615, 2337666, and 2617615. SS was supported by NSF grants DMS-2213407 and DMS-2511236. AT was supported by NSF grants DMS-2012333 and DMS-2408163. MT was supported by NSF grant DMS-2206187. The authors used AI to check for typos in the final draft of this work; however, no writing or mathematical development was done by or with the help of AI}

\begin{document}

\begin{abstract}
    We study the evolution of vacuum regions in the relativistic Landau equation, in which particles can only move at speeds less than the speed of light. We establish positivity of the particle density inside the light cone. As a corollary, we obtain smoothness of solutions inside the light cone under mild conditional assumptions. Moreover, we establish upper and lower bounds on the solution near the edge of the light cone that decay to zero double-exponentially in the distance to the interface, implying continuity across the light cone boundary.

    This paper contains two additional results that may be of independent interest.  First, we establish a lower bound on the ellipticity of the collision operator depending only on a pointwise lower bound on the solution.  Second, we provide a general formulation of the key ``mass spreading'' lemmas that are applicable to kinetic equations with classical or relativistic transport.  We expect these results to be useful in various settings for understanding the evolution of vacuum. 
\end{abstract}

\maketitle


\section{Introduction}

\subsection{The setting}
In this article, we study the size of the vacuum region for the relativistic Landau equation
\be\label{e.rLandau}
	\begin{cases}
		\left(\partial_t  + \rel{p} \cdot \nabla_x\right) f = \QRL(f,f),
			\qquad&\text{ in } (0,T)\times \R^3_x \times \R^3_p,\\
		f = f_{\rm in}
			\qquad&\text{ on } \{0\}\times \R^3_x \times \R^3_p.
	\end{cases}
\ee
Here $f$ is the density of plasma particles at time $t$, location $x$, and with momentum $p$.  Naturally, $f$ and $f_{\rm in}$ are nonnegative. 
The vacuum region at time $t$ is the set of spatial points $x$ where $f(t,x,p)= 0$ for all $p$.
We have chosen units so that the speed of light equals $1$, and we use the Japanese bracket notation
\be
	\langle p \rangle
		= \sqrt{1 + |p|^2}.
\ee
Note that $\sfrac p {\pp}$ is the velocity corresponding to momentum $p$. 
The collision operator $\QRL$ is given by
\be\label{e.nondivergence}
	\QRL(g,f)
		=  \tr\left(a^g D_p^2 f\right) + b^g\cdot \nabla_p f + c^g f,
\ee
with the coefficients defined by, for any $p\in \R^3$ and any suitable $h$,
\be\label{e.coefficients}
	\begin{split}
		&a^h(p) = \int \Phi(p,q) h(q) \dq,
	    \\&
        b^h(p) = 2 \int \Lambda(p,q)(\tau-2)(p+q) h(q) \dq, \quad\text{and}
		\\&
		c^h(p) = 4\int \frac{\tau-1}{\pp \qq \sqrt{\tau(\tau-2)}} h(q) \dq
							+ \kappa(p) h(p),
	\end{split}
\ee
where, additionally, we have
\be\label{e.coefficient_factors}
	\begin{split}
		&\Phi(p,q) = \Lambda(p,q) S(p,q),
			\qquad \Lambda(p,q) = \frac{(\tau-1)^2}{\pp\qq}\frac{1}{\left(\tau(\tau-2)\right)^{\sfrac{3}{2}}},
		\\&
		S(p,q) = \tau(\tau-2) \Id - (p-q)\otimes(p-q) + (\tau-2)(p\otimes q + q\otimes p),
		\\&
			\text{and}\qquad
			\tau = \pp \qq - p\cdot q + 1.
	\end{split}
\ee
Here $\kappa$ is a continuous function whose explicit form is unimportant to this work, satisfying
\begin{equation}
	0 \leq \kappa(p) \lesssim \pp^{-1}.
\end{equation}
See \cite{strain2004stability, strain2019relativistic} for the derivation of these formulas defining $\QRL$. Let us note that this is not the most common form in which to write $\QRL$. 
The conservative form is more common because it makes the conservation of mass and energy more immediately obvious.  The form above, however, is the most convenient for our purposes because it is amenable to the construction of barriers and stochastic analysis.

This nonlinear kinetic model was introduced by Budker and Beliaev~\cite{belyaev-budker1} in 1956 as a modification of the better-known classical Landau equation that incorporates  relativistic effects when particle speeds approach the speed of light, which is normalized here to be $1$. We see that it differs from the classical Landau equation in two immediate ways.  First, its transport operator is
\be
    \left( \partial_t + \rel p \cdot\nabla_x\right).
\ee
This enforces a unit speed limit to spatial movement, in contrast to the classical transport operator $(\partial_t + v\cdot\nabla_x)$, which allows any speed.  The second is the collision operator $\QRL$, which is significantly more complicated than the classical collision operator and satisfies fundamentally different bounds.  (For example, compare the bounds in \Cref{s.prelim} with those of \cite[Section 2]{HST2019rough}.)  In general, the behavior of the relativistic Landau equation is much less well understood than that of the classical version.

The differences between the classical and relativistic models are not just mathematical technicalities; there are phenomenological differences as well.  
One prominent difference is the persistence of vacuum.  
A striking fact about the classical Landau equation is that vacuum regions are filled  instantaneously~\cite{HST2018landau}.  This, in turn, provides access to kinetic regularity theory for all positive times yielding the smoothness of solutions, even for rough initial data~\cite{HST2019rough}. This relies on the fact that the transport operator $\partial_t + v\cdot \nabla_x$ allows for spatial movement at unbounded velocities $v$. Indeed, a particle moving from, say, the origin to a point $x$ in time $t \ll 1$ requires an average velocity $\sfrac{x}{t}$.

In contrast, in the present relativistic setting, only speeds slower than $1$ are available.  Intuitively, the best result one can hope for is that the support of $f$ in $x$ spreads at speed 1.  If we use $\Fill$ to denote the spatial nonvacuum (filled) region (see~\eqref{e.R_vac} below), then this translates to
\be\label{e.vacuum_set_expands}
    \Fill(f_{\rm in}) + \overline B_t = \Fill(f(t)).
\ee
The left hand side of~\eqref{e.vacuum_set_expands} is a time slice of the light cone, i.e. the set of all points that can be reached by light emanating from $\Fill(f_{\rm in})$. 

There are two main motivations for understanding vacuum in kinetic equations.  First, there is a natural physical interest in understanding how vacuum evolves in a gas or plasma.  Second, from a mathematical point of view, lower bounds on $f$ provide ellipticity to the collision operator.  This ellipticity enables gain of regularity via De Giorgi and Schauder estimates; see~\cite{GIMV,henderson2020smoothing} in the classical setting and~\cite{zhu2021averaging,HSTT} in the relativistic setting.  In particular, with sufficient decay, positive pointwise lower bounds imply solutions are smooth~\cite{henderson2020smoothing,HSTT}.  One expects that any proof establishing global well-posedness of these equations would use this gain of regularity in an essential way\footnote{Note that it is not at all clear at this moment whether one should expect global well-posedness or blow-up.  This is a difficult question outside the scope of this work.}.

In this work, we obtain upper and lower bounds for the solution $f$ that are sufficient to imply~\eqref{e.vacuum_set_expands} for the relativistic Landau equation~\eqref{e.rLandau}.  This is stated very roughly as follows:
\begin{quote}
    \textbf{Informal statement of main results:} 
    \em
    As long as the coefficients of~\eqref{e.rLandau} remain locally bounded,~\eqref{e.vacuum_set_expands} holds.  In other words,
    \begin{equation}
        f(t,x,p)>0
        \quad\text{ if and only if }\quad
        \dist(x, \Fill(f_{\rm in})) < t. 
    \end{equation}
    Moreover, when $f \in L^\infty_1 \cap L^1_{2^+}$, there are positive upper and lower bounds of $f(t,x,p)$ near the interface region
    \be
      \{ (t,x,p):  0 < t - \dist(x, \Fill(f_{\rm in})) \ll 1  \}
    \ee
    that tend to zero double exponentially in
    \begin{equation}\label{e.c061101}
        \frac{1}{t - \dist(x,\Fill(f_{\rm in}))} \gg 1.
    \end{equation}
\end{quote}
The main lower bound is \Cref{t.lower}, while the upper bound is \Cref{t.upper}.  We also provide a general formulation of the two mass spreading lemmas: \Cref{p.diffusion} (spreading in $p$ by diffusion) and \Cref{p.transport} (spreading in $x$ by transport). We believe these will be useful as the key building blocks for establishing vacuum-filling in other contexts.

A full discussion of the main ideas of each proof is given after the statement of each theorem. Briefly, though, the lower bound in \Cref{t.lower} follows by an intricate combination of the spreading lemmas \Cref{p.diffusion} and \Cref{p.transport}, which, themselves, are based on barrier constructions.  The upper bound in \Cref{t.upper} is based on an analysis of the underlying drift-diffusion stochastic process and the fact that, to get from the support of the initial data to near vacuum, the process must approximately follow ``null geodesics,'' that is, the path of light-speed photons, in phase space. One of the difficulties we face is obtaining pointwise upper and lower bounds with matching asymptotics near the light cone boundary. In order to get sufficiently precise bounds, we need to combine deterministic and probabilistic arguments. 

We emphasize that the double exponential nature of these bounds is fundamentally nonlinear; in any nondegenerate linear model, $f$ tends to zero only exponentially\footnote{Actually, it would be more correct to say ``Gaussian'' instead of exponential.  For us, however, we wish to mainly distinguish between decay of the form $\exp\{ - \exp\left\{\text{Large}\right\}\}$ and decay of the form $\exp\left\{-\text{Large}\right\}$.}.   We discuss this in much greater detail in \Cref{s.main}.  It is related to an essential difficulty in establishing mass spreading results: in order to fill vacuum, diffusion in $p$ is required, however, diffusion in $p$ is not available in vacuum because of the lack of ellipticity of $a^f$.

As a result of this paper and our previous work~\cite{HSTT}, our understanding of the regularity of $f$ is nearly complete.  On compact subsets of the light cone the solution is separated from vacuum, implying that $a^f>0$, and, thus, that the De Giorgi and Schauder estimates apply to $f$.  With enough decay, $f$ is smooth.  See \Cref{c.smoothness} for a full statement of this.  On the other hand, $f\equiv 0$ in the vacuum region $\Vac(f(t))$.  Hence, $f$ is smooth on this set. At the boundary between $\Vac(f(t))$ and $\Fill(f(t))$, our results imply strong continuity properties, but the higher regularity of $f$ across this interface is not settled;
%
see the discussion after \Cref{c.smoothness}.

\subsection{Organization of the paper}
We define our major concepts and notation, as well as rigorously state our results in \Cref{s.main}.  In particular, we give an overview of the main ideas of the lower bound after the statement of \Cref{t.lower} in \Cref{ss.lower}, an overview of the main ideas of the upper bound after the statement of \Cref{t.upper} in \Cref{ss.upper}, and a summary of related work in \Cref{ss.related}. 
Following this, we state preliminary bounds on the coefficients in \Cref{s.prelim}.  The results in \Cref{s.prelim} were previously known, with the exception of a new lower bound on $a^f$ based on pointwise lower bounds on $f$ (instead of bounds on macroscopic quantities like the mass density as in prior work).  After that, in \Cref{s.lower}, we prove the lower bounds, and, in \Cref{s.upper}, we prove the upper bounds. \Cref{ss.a^f_lower}   contains the proof of the lower ellipticity estimate (postponed from \Cref{s.prelim}),  \Cref{ss.general_mass_spreading} contains the proofs of the general spreading lemmas, and \Cref{ss.stopping_times} proves a technical lemma about stopping times. 

\section{Main results}\label{s.main}

We begin by introducing our key concepts and setting useful notation.

\subsection{Setting key notation}

We define the notion of vacuum region: given a measurable function $g: \R^{2d} \to [0,\infty)$ such that
\be\label{e.vacuum_property}
	x \mapsto \int g(x,p) \, dp
		\text{ is a measurable function whose support is the closure of an open set},
\ee
we define the vacuum and nonvacuum (filled) regions
\be\label{e.R_vac}
	\Vac(g)
		= \Int \Big\{x \in \R^d : \int g(x,p) \, dp = 0 \Big\}.
	\qquad\text{ and }\qquad
	\Fill(g) = \Vac(g)^c.
\ee
It might seem more intuitive to have $\Vac$ defined with the closure, not the interior.  For us, however, it is convenient to have $\Vac$ open and $\Fill$ closed. 
Denote the distance from a point $x$ to the initially filled region by
\be\label{e.d_x}
	d_x := \dist(x, \Fill(f_{\rm in})).
\ee
One can think of $(x,p)$ as a target position to which we wish to move mass.  Then $d_x$ measures the distance (in $x$) mass must move from the initial data to arrive at $x$.

Our results naturally depend on whether $d_x \geq t$ or $d_x < t$.  In the former case, $x$ is too far from the initial support for any plasma to have reached it by time $t$; that is, $x$ is outside of the light cone. We measure this by using:
\be\label{e.eps_tx}
		\eps_{t,x} := 1 - \frac{d_x}{t}.
\ee
This is the key quantity in our estimates.  It measures the speed required to move distance $d_x$ over time $t$; that is, the distance to the edge of the light cone at time $t$.  We recall that the slice of the light cone at time $t$ is given by $\Fill(g) + \overline B_t$.

Next, we define $\rho_{t,x}$, the magnitude of the characteristic momentum. $\rho_{t,x}$. In order to move mass, over time $t$, to distance $d_x =  t- t\eps_{t,x}$ (which is distance $ t\eps_{t,x}$ from the interface between vacuum and nonvacuum), one must utilize speeds close to the speed of light $c=1$.  This requires momenta with very large magnitude; that is $|p|$ must be at least as large as
\be\label{e.rho_x}
	\rho_{t,x}
		= \frac{d_x}{\sqrt{t^2 - d_x^2}}
		= \frac{1-\eps_{t,x}}{\sqrt{2 \eps_{t,x} - \eps_{t,x}^2}}
		\sim \frac{1}{\sqrt{2\eps_{t,x}}}.
\ee
This uses the useful correspondence that
\be\label{e.momentum_to_velocity}
	\frac{|p|}{\pp} \geq \theta
	\quad\text{ if and only if } \quad
	|p| \geq \frac{\theta}{\sqrt{1 - \theta^2}}
\ee
for any $\theta \in [0,1)$.

\begin{figure}
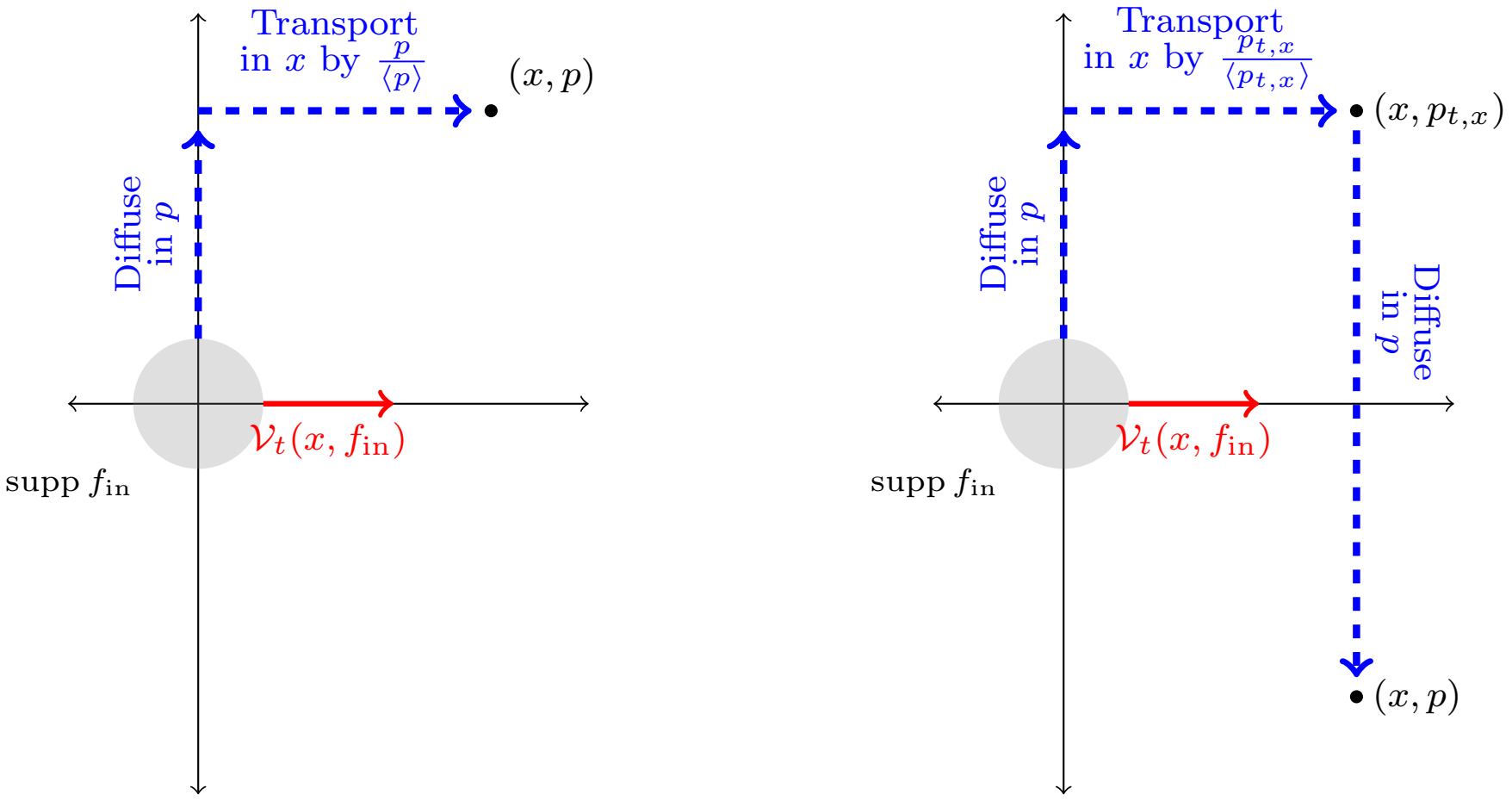


    \shortpath\qquad\qquad\longpath

    \caption{Above we show two examples illustrating the path mass must take from the initial data to $x$. Our picture is one dimensional; i.e., $x \in \R$ and $p\in \R$.  Notice that, here $\cV_t$ consists of only positive real numbers.  Hence, when $p>0$, it is aligned with $\cV_t$, which corresponds to a shorter path from the initial support to $(x,p)$.  This is the dashed line in the first plot.  On the other hand, when $p<0$, it is anti-aligned with $\cV_t$, which corresponds to a longer path from the initial support to $(x,p)$.  This is the dashed line in the second plot.  The latter leads to $f$ being smaller than in the former.}
    \label{f.alignment}
\end{figure}

Finally, one might wish to take into account the alignment of the initial mass with respect to $x$.  As illustrated in \Cref{f.alignment}, if the target position $(x,p)$ involves $p$ that points from the initial data to $x$, mass must move far less in phase space.  In contrast, if $p$ is anti-aligned to $x-\supp f_{\rm in}$, mass moves farther.  The former case corresponds to $f$ being larger and the latter to $f$ being smaller.

With this in mind, we are able to obtain a finer estimate when we take into  account how aligned $x - \supp f_{\rm in}$ and $p$ are.  To measure this, we define the set of good velocities as
\be\label{e.cV}
	\cV_t (x,f_{\rm in})
		= \Big\{ v \in \bar B_1 : x -  tv \in \Fill(f_{\rm in})\Big\}
\ee
and measure the normalized orientation of a momentum $p$ with $\cV_t$ by
\be\label{e.orientation}
	\cO_t(p, x, f_{\rm in}) = \max_{v\in \cV_t}\frac{p}{|p|} \cdot v.
\ee
Often we denote this simply $\cO_t(p,x)$ or $\cO_t$, depending on whether the dependence on $f_{\rm in}$, $p$, and $x$ needs to be emphasized.  The reason for the subtraction of $vt$ in~\eqref{e.cV} is because we start at a point $x$ and track {\em backwards} in time to get to the support of the initial data.

\subsection{The lower bound}
\label{ss.lower}

We state our lower bound first.  It establishes the unit speed spread of the initial data, and it provides quantitative bounds near the edge of the light cone; that is, at the boundary of the nonvacuum region $\Fill(f(t))$.  Note that the notation $\lesssim$ and $\approx$ is defined in \Cref{ss.notation}.

\begin{theorem}[Lower bounds]\label{t.lower}
	Fix $f_{\rm in}$ satisfying the following localized lower bound: there exists $\delta >0$, $r_x, r_p \in (0,1)$, and $x_0, p_0 \in \R^3$ such that
	\be\label{e.initial_mass_core}
		f_{\rm in}
			\geq \delta \1_{B_{r_x}(x_0) \times B_{r_p}(p_0)}.
	\ee
	Suppose that $f$ is a classical solution to~\eqref{e.rLandau} on $[0,T]\times \R^3\times \R^3$ that has bounded $L^\infty$ norm and energy density:
	\be\label{e.quantities}
		\|f\|_{L^\infty([0,T]\times \R^6)}
			+ \sup_{(t,x) \in [0,T]\times \R^3} \int \pp f(t,x,p) \dpp
			< \infty.
	\ee
	\begin{enumerate}[(i)]
		
		\item\label{i.generic}
		(Generic bound) For any compact set
			\be
            \begin{split}
				K
                &
                \subset \{(t,x,p) \in [0,T) \times \R^3 \times \R^3 : |x-x_0| < t + r_x\},
            \end{split}
			\ee
			we have
			\be
				\inf_K f > 0,
			\ee
			where the infimum depends on the value of the quantities in~\eqref{e.quantities}, $K$, $\delta$, $r_x$, and $r_p$. 
		
		\item \label{i.fast_decay}
		 (Improved bound in the fast decay case) Suppose that, for some $s>2$, 
			\be\label{e.fast_decay_conditions}
                \| \pp f \|_{L^\infty([0,T]\times\R^6)} + \sup_{(t,x) \in [0,T]\times\R^3} \int_{\R^3} \pp^s f(t,x,p) \dd p < \infty.
			\ee
			Then there is a constant $C>0$ depending on $s$, $r_p$ and $p_0$ and the quantities in~\eqref{e.fast_decay_conditions}, such that, if
			\be\label{e.near_vacuum}
				 0 <  t \eps_{t,x}
                \leq
                \min\left\{t, r_p^2, r_x \right\},
			\ee
			then
			\be
				f(t,x,p)
					\gtrsim \delta \exp\Bigg\{
						- \frac{\ott\tt^5}{r_p^5} \exp\left\{  C\ott \frac{\ppo^4}{\delta r_p^5} \left(\frac{ |p_0|^2}{\eps_{t,x}} + \frac{\tt^2}{\eps_{t,x}^3}\right)\right\}
						\left[ \frac{|p|^2}{\eps_{t,x}} + \frac{\tt^2}{ \eps_{t,x}^3}\right]
                    \Bigg\}.
			\ee
			
			\item \label{i.fast_decay_gm}
			(Improved bound with ``good'' momentum) There exists a universal constant $\theta>0$ such that, if, in addition to the assumptions of~\eqref{i.fast_decay}, we have
			\be\label{e.c070601}
				|p| \geq \frac{\tt}{\theta \eps_{t,x}}
				\qquad\text{ and }\qquad
				\frac{p}{|p|} \cdot \frac{x-x_0}{|x-x_0|}
					\geq 1 - \frac{\theta \eps_{t,x}^2}{\tt^2}
			\ee
			then
			\be
				f(t,x,p)
				\gtrsim \delta \exp\left\{- C \ott 
                \frac{\ppo^4}{\delta r_p^5} \left( \frac{|p_0-p|^2 + |p|^2\left[ 1 - \frac{p}{|p|}\cdot \frac{x-x_0}{|x-x_0|}\right]}{\eps_{t,x}}\right)\right\}.
			\ee
			
		\item (General bound away from vacuum) 
        If
        \be
             t \eps_{t,x} > \min\left\{t, r_p^2, r_x\right\}, 
        \ee
        then
			\be
				f(t,x,p) \geq \exp\left\{-\mu - \mu |p|^2\right\}
			\ee
			for some $\mu$ depending on $\delta$, $t$, $s$, $r_p$, and the quantities in~\eqref{e.fast_decay_conditions}. 

	\end{enumerate}
\end{theorem}

Let us note that the dependence of the lower bound on $K$ in case (i) can easily be computed explicitly by following the steps in our proof.  We also point out that the inner product in~\eqref{e.c070601} is a rough approximation of $\cO_t$. Indeed, we have
\begin{equation}
    \cO_t\left(p, x, \1_{B_{r_x}(x_0)\times B_{r_p}(p_0)}\right)
		= \frac{p}{|p|} \cdot \frac{x-x_0}{|x-x_0|} + O\left(\frac1t\right).
\end{equation}
Finally, we note that the assumption that $r_x,r_p < 1$ is made mainly for convenience; it simplifies many conditions.

\Cref{t.lower} follows by carefully combining generic linear estimates that may be of independent interest.  The first estimate shows how to move in $p$ using diffusion; see \Cref{p.diffusion}.  This can only be applied in nonvacuum regions where $a^f>0$.  The second shows how to move along transport when the diffusion is not available; that is, $a^f > 0$ has not yet been established.  See \Cref{p.transport}.  This step allows us to enlarge the nonvacuum region, so it is crucial that this step does not use the positive definiteness of $a^f$.

A rough description of how we combine these two estimates to obtain \Cref{t.lower} is the following:
\begin{enumerate}[(i)]

	\item The second estimate allows us to preserve a ``mass core'' where $f_{\rm in}$ is supported for some window of time $[0,\delta]$.
	
	\item Using the first estimate and the viscosity provided by step (i), we spread mass to all $p$ for any $t\in(0,\delta]$.  This is the leftmost vertical path in \Cref{f.alignment}.
	
	\item Using the second estimate and the mass at $(x_0,p)$ (guaranteed by the previous step), we move mass to $x_0 + \sfrac{(t-t')p}{\langle p\rangle}$ at time $t'$.  This is the horizontal path in \Cref{f.alignment}.

    \item Using the first estimate and the viscosity provided by step (iii), we spread mass from $(x_0 + \sfrac{(t-t')p}{\langle p \rangle},p)$ to  $(x_0 + \sfrac{(t-t')p}{\langle p \rangle},p')$ for any other $p'$.  This is the rightmost vertical path in \Cref{f.alignment}.

    \item Iterate this to increase the time interval.

\end{enumerate}
Of course, this is an idealized version of the argument.  Indeed, as we see in \Cref{ss.general_spreading_lemmas}, there are further time restrictions related to the size of $r_x$ and $r_p$ that cause nontrivial alterations in the actual proof.

This proof skeleton was used already for the classical Landau equation in~\cite[Section 4]{HST2018landau}.  Given the importance of mass spreading estimates in kinetic theory and the shared features of many kinetic equations, we believe that a secondary contribution of our work here is to provide these two key mass spreading lemmas written in generality.  We hope that this, plus the outline above, provides  a (nearly) black-box for future mass-spreading results.

Let us make a note about the double exponential character of \Cref{t.lower}.\eqref{i.fast_decay}. First, it is the correct behavior.  Indeed, we find an upper bound in \Cref{t.upper} that decays double exponentially near the edge of the light cone. Second, it reflects the fundamentally nonlinear behavior of the system. 
To see how it arises, we consider the path in the second plot of \Cref{f.alignment}.  The leftmost vertical path relies on diffusion where the initial data is supported (and also sustained).  It is, therefore, analogous to a linear estimate: it does not require any of the mass moved up to that point.  The horizontal path is simply following transport; that is, it uses $\partial_t + \rel p \cdot \nabla_x$, which is linear, to move mass.  These steps correspond to only exponential decay.  Roughly,
\be\label{e.c061001}
    f(t,x,p_{t,x})
        \gtrsim \exp\left\{- \frac{C_t}{\eps_{t,x}^3}\right\}.
\ee
In contrast, the rightmost vertical path relies on diffusion in momentum from $p_{t,x}$ to $p$ that can only occur here with mass at $x$ that arrived via mass spreading.  Indeed, a bound like~\eqref{e.c061001} yields
\be\label{e.a f gtrsim}
	a^f \gtrsim \exp\left\{- \frac{C_t}{\eps_{t,x}^3}\right\}.
\ee
This makes this path in momentum costly; see the rightmost vertical path in the second plot of \Cref{f.alignment}. It is in this step that we see the nonlinearity arising.  We note that linear estimates (that is, when $a^f(t,x,p)$ is replaced by a given matrix-valued function $a(t,x,p)$) would be exponential only (this can be deduced, e.g., from the work in~\cite{anceschi2022relativistic}).

\begin{figure}
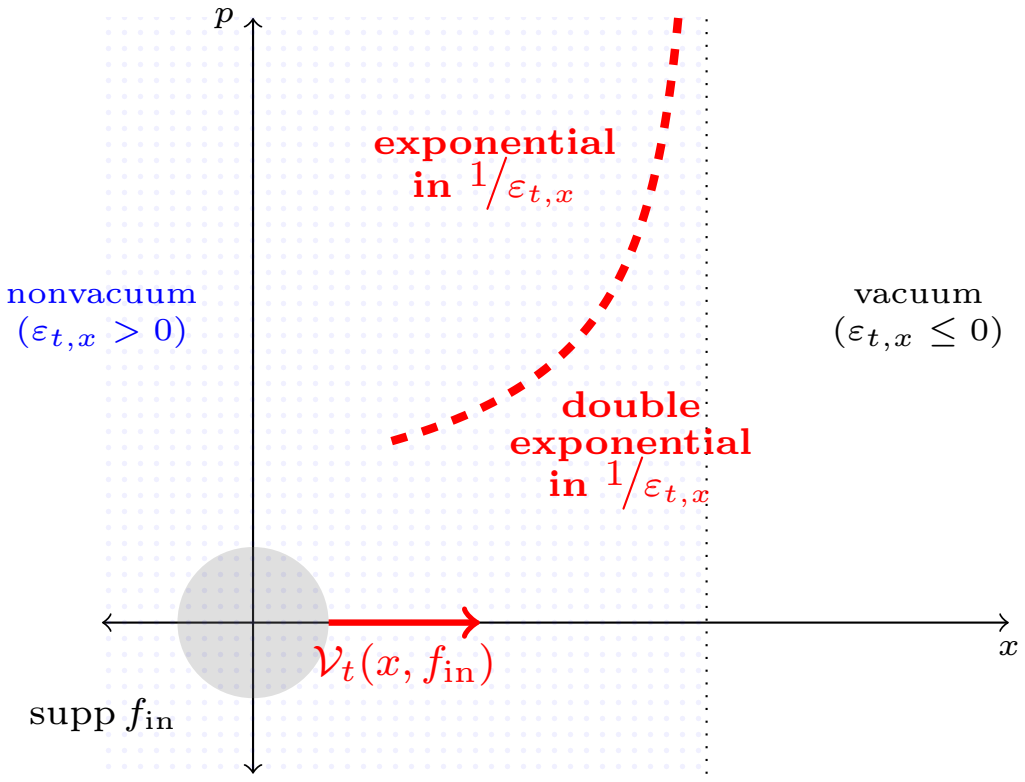

    \doublexponential
    \caption{A plot showing the transition from exponential to double exponential smallness of $f$ near the edge of the light cone and its dependence on $x$ and $p$.  The vacuum region is the white portion of the plot, the nonvacuum region is the blue dotted region.  Above the dashed red line, $f$ is exponentially small in $\sfrac{1}{\eps_{t,x}}$.  Below the dashed red line, $f$ is double exponentially small in $\sfrac{1}{\eps_{t,x}}$.}
    \label{f.double_exponential}
\end{figure}

We point out that ``aligned'' momenta $p$ must be larger in magnitude than $\sfrac{1}{\sqrt{\eps_{t,x}}}$.  For fixed $p$, this condition is violated as $\eps_{t,x} \to 0$.  As a result, \Cref{t.lower}.\eqref{i.fast_decay_gm} does not apply in the limit as $(t,x)$ approach the boundary of the light cone and we see only the double exponential behavior.  See \Cref{f.double_exponential}. 

\subsection{The upper bound}
\label{ss.upper}

We aim to obtain a matching upper bound of $f$ characterizing the speed $1$ expansion of the filled set $\Fill(f(t))$.  Moreover, our lower bound on $f(t,x,p)$ in \Cref{t.lower} degenerates to $0$ ``very quickly'' as $x$ approaches the vacuum region.  We aim for an upper bound on $f$ that reasonably matches this near the vacuum/nonvacuum interface; that is, at the boundary between $\Vac(f)$ and $\Fill(f)$.

Recall, by~\eqref{e.rho_x}, that $\rho_{t,x} \sim \sfrac{1}{\sqrt{2\eps_{t,x}}}$ near the boundary of the non-vacuum region. 
Our result is the following:
\begin{theorem}[Upper bounds]\label{t.upper}
	Suppose that $f$ solves~\eqref{e.rLandau} with initial data $f_{\rm in}$ such that~\eqref{e.vacuum_property} holds.  Further, suppose that there is $R>0$ such that
	\be\label{e.B_R support}
			 \supp f_{in} \subset \{(x,p) : |p| < R\}. 
	\ee
	If $a^f, b^f, c^f \in L^\infty$, there exists $C>0$, depending only on $R$, $\|a^f\|_{L^\infty}$, $\|b^f\|_{L^\infty}$, and $\|c^f\|_{L^\infty}$, such that the following holds.
	
	\begin{enumerate}[(i)]
	
	\item If $d_x \geq t$, then $f(t,x,p) = 0$.
	
	\item\label{i.upper_general}
		 There exists $\theta \in (0,1)$ sufficiently small, depending on $R$, $\|a^f\|_{L^\infty}$, $\|b^f\|_{L^\infty}$, and $\|c^f\|_{L^\infty}$, 
         such that, if  $\eps_{t,x} \leq \theta \min\{1, t^{-2}\}$,
		\be
		\frac{f(t,x,p)}{\|f_{\rm in}\|_{L^\infty}}
			\lesssim
            \exp\left\{
                Ct
                - \frac{\left( \frac{|p|}{2} - R\right)_+^2}{Ct \eps_{t,x}}
                - \frac{\left(\frac{3 \rho_{t,x}}{4} - |p|\right)_+^2}{Ct} \exp\left\{ \frac{1}{Ct\eps_{t,x}}\right\}
            \right\}.
	\ee

	\item\label{i.upper_orientation}
		Under the assumptions of~\eqref{i.upper_general}, the refined estimate holds:
		\be
			\frac{f(t,x,p)}{\|f_{\rm in}\|_{L^\infty}}
				\lesssim \frac{1}{\eps_{t,x}}
                    \exp\left\{
                        Ct
                        - \frac{1}{Ct \eps_{t,x}^2}
                        - \frac{\left( \frac{\rho_{t,x}}{2} - |p|\cO_t\right)_+^2}{Ct} \exp\left\{ \frac{1}{Ct\eps_{t,x}}\right\}
                    \right\}.
		\ee
	\end{enumerate}
\end{theorem} 
We note that the $\rho_{t,x}$-prefactors $\sfrac12$ and $\sfrac34$  showing up in \Cref{t.upper} can be increased to some degree with a more careful proof.  In \Cref{t.upper}.\eqref{i.upper_general}, it seems one can get arbitrarily close to $1$, while in \Cref{t.upper}.\eqref{i.upper_orientation}, our proof seems to have a limit of $\sfrac{1}{\sqrt{2}}$.  Since our constant $C$ is not explicit, we did not seek a sharp estimate in the prefactor of $\rho_{t,x}$. 

We comment on the relationship between \Cref{t.upper}.\eqref{i.upper_general} and~\eqref{i.upper_orientation}.  \Cref{t.upper}.\eqref{i.upper_orientation} is most useful in the case when $p$ is large and has bad alignment: $|p| \gg \rho_{t,x}$ and $|\cO_t - (-1)| \ll 1$.  In this case, we have
\be
	f(t,x,p)
		\lesssim
			\|f_{\rm in}\|_{L^\infty}
			\exp\left\{ Ct - \frac{|p|^2}{C t } \exp \left\{ \frac{1}{C t \eps_{t,x}}\right\}\right\},
\ee
in comparison to the estimate of \Cref{t.upper}.\eqref{i.upper_general}, which yields only
\be
		f(t,x,p)
		\lesssim
			\|f_{\rm in}\|_{L^\infty}
			\exp\left\{ Ct  - \frac{|p|^2}{C t \eps_{t,x}}\right\}.
\ee
On the other hand, for $p$ fixed, as $\eps_{t,x} \to 0$, that is, as $x$ approaches the vacuum/nonvacuum interface, $\rho_{t,x}\to \infty$; recall~\eqref{e.rho_x}.  In this case, both \Cref{t.upper}.\eqref{i.upper_general} and~\eqref{i.upper_orientation} yield the same bound:
\be
    f(t,x,p)
    \lesssim 
        \|f_{\rm in}\|_{L^\infty}
		\exp\left\{
            Ct
            - \frac{1}{C t \eps_{t,x}} \exp \left\{
                \frac{1}{C t \eps_{t,x}}
            \right\}
        \right\},
\ee
which tends to zero double exponentially fast.

The proof of the upper bound proceeds by  stochastic analysis.  We look at the underlying stochastic process ($X_s,P_s)$ and evaluate the probability it ends in $\Fill(f_{\rm in})$ at time $t$ after starting from some fixed $(x,p)$.  We note that the connection between PDE and stochastic processes involves a time reversal, which is why the process starts at an arbitrary point and then tries to make it back to the initial data after time $t$.  
What makes the argument work is that, when $\eps_{t,x} \ll 1$, the stochastic process must make a ``jump'' to a large magnitude momentum $|p| 
\to \rho_{t,x}$ in order to have a large enough speed and then a ``jump'' to a small magnitude momentum $\rho_{t,x} \to R$ in order to be in $\Fill(f_{\rm in})$.  We note that these are not truly jumps (the process is continuous), but this word choice captures the large deviations event that $P_s$ must make, traversing a large distance (in momentum space) in a short amount of time.

In contrast to the lower bound, where one ``good path'' has to be identified, here we have to consider all possible paths.  This is where the slight loss of sharpness comes from.  Indeed, the bound in \Cref{t.lower} involves a double exponential with $t \eps_t^2$ in the denominator, while \Cref{t.upper} has only a $t\eps_t$.  The origin of this disagreement between the estimates can be seen in~\eqref{e.a f gtrsim} and~\eqref{e.a f lesssim}.

Let us explain the intuition behind the negative terms in the exponential of \Cref{t.upper}.  This will, again, draw out the nonlinear nature of the argument. For consistency with the discussion of \Cref{t.lower}, we ignore the time reversal in Feynman-Kac.

In the discussion of \Cref{t.lower}, we observed that the double exponential bound was fundamentally nonlinear and came from the rightmost vertical path in the second plot of \Cref{f.alignment}.  We observe that here also, as we detail now.  A starting point is the standard large deviations heuristic for diffusion processes that the multiplicative ``cost'' for $P_s$ to travel distance $D$ over time $\tau$ with $|a^f| \approx A$ is
\be\label{e.cost}
   \exp\left\{ - \frac{C D^2}{A \tau}\right\}.
\ee
Notice that this is consistent with the heat kernel when $A = 1$, $D = |x|$, and $\tau=t$.
We use this within the context of the dynamics of the process to understand the two negative terms in the exponential in \Cref{t.upper}.\eqref{i.upper_general} and~\eqref{i.upper_orientation}.

The first negative term, which is linear in $\sfrac1{\eps_{t,x}}$ comes from the leftmost vertical path in the second plot in \Cref{f.alignment}, while the second negative term comes from the rightmost path in that plot.  We expect that the first ``jump'' happens with $X_s \in \Fill(f_{\rm in})$, whence $a^f$ is bounded from below in a way depending only on $f_{\rm in}$.  For this to occur, it must happen in the first $\approx t \eps_{t,x}$ units of time.  As a result, in~\eqref{e.cost}, $A \approx 1$, $\tau \approx t \eps_{t,x}$, and $D \approx L_{t,x,p} - R$ for $L = \max\{|p|,\rho_{t,x}\}$, which essentially leads to the value given in the first negative term in the exponential of \Cref{t.upper}.\eqref{i.upper_general}.

To obtain the second negative term in the exponential, which is itself exponential in $\sfrac{1}{\eps_{t,x}}$, one first proceeds with a suboptimal linear estimate showing that the amount of mass near the edge of the light cone is exponentially small in $\sfrac{1}{\eps_{t,x}}$, making the ellipticity bounds of $a^f$ exponentially small:
\be\label{e.a f lesssim}
	a^f \lesssim \exp\left\{- \frac{1}{Ct\eps_{t,x}}\right\}.
\ee
See \Cref{l.coefficients_near_vacuum}.  
For mass to arrive at $x$, the process $X_s$ must always remain within $\approx t\eps_{t,x}$ of the boundary of vacuum or it will fall too far behind to be able to make it from $\Fill(f_{\rm in})$ to $x$. This is due to the fact that the maximum speed is one.  As a result, the last ``jump'' in momentum occurs with diffusivity subject to~\eqref{e.a f lesssim}, making it costly.  Indeed, with this heuristic, we have $D = \rho_{t,x} - |p|$, $\tau \approx t$, and $A \approx \exp\left\{-\sfrac{1}{Ct\eps_{t,x}}\right\}$ in~\eqref{e.cost}, which leads to the second negative term in \Cref{t.upper}.

Finally, we note that the assumption of compactness of $f_{\rm in}$ in momentum can be removed.  The resulting upper bound will, however, be heavily dependent on the tails of $f_{\rm in}$ in $p$.  In particular, if $f_{\rm in}$ is merely $L^\infty_k$, then~\eqref{e.a f lesssim} will be replaced by an estimate for $a^f$ that is polynomially small in $\eps_{t,x}$.  Hence, the end estimate for $f$ near the vacuum/nonvacuum interface would no longer be double exponential.  As a result of this sensitive dependence on $f_{\rm in}$, we omit other cases, but we note that our proof provides a blueprint to obtain such bounds.

\subsection{Application: smoothness inside the light cone}

We now observe that the regularity of $f$ is a consequence of it being bounded pointwise from above and having bounded energy density.
\begin{corollary}\label{c.smoothness}
    Suppose that the conditions of \Cref{t.lower}.\eqref{i.generic} hold. Then there exists $\alpha \in (0,1)$ such that
    \be
        \|(\partial_t + \sfrac{p}{\pp}\cdot \nabla_x)f\|_{C^\alpha(K)}
        + \|D^2_p f\|_{C^\alpha(K)}
        \lesssim 1,
    \ee
    where $\alpha$ and the implied constant above depend on $K$, $\delta$, $r_x$, $r_p$, $x_0$, and $p_0$, as well as the quantities in~\eqref{e.quantities}.

    Moreover, for any partial derivative $\partial^\beta_{t,x,p}$, there exists $k$, depending on all of the same quantities and the order of $\partial^\beta_{t,x,p}$, such that if $\|f\|_{L^\infty_k} < \infty$, then
    \be
        \|\partial_{t,x,p}^\beta f\|_{L^\infty(K)}
        \lesssim 1.
    \ee
\end{corollary}

In effect, this strengthens~\cite[Theorem~1.2]{HSTT} by removing the assumptions that $f$ must have mass density bounded away from $0$ and entropy density bounded above.  Indeed, the role of these two assumptions  in~\cite{HSTT} is only to verify that $a^f>0$ where it is applied.  Due to \Cref{t.lower}.\eqref{i.generic} and \Cref{l.a^f_lower}, however, we see that the positivity of $a^f$ is self-generated inside the light cone.  We omit the proof because it is immediate from \Cref{t.lower}.\eqref{i.generic} and \Cref{l.a^f_lower} when combined with the work in~\cite{HSTT}.

Let us note that the smoothness of $f$ up to the edge of the non-vacuum region is open and not resolved by \Cref{t.upper} despite the fact that \Cref{t.upper} shows that $f$ decays super-polynomially when approaching the vacuum region.  A simple analogy is the behavior of
\be
    e^{-x^{-2}}\sin\left( e^{x^{-2}}\right).
\ee
at the origin.  This function also decays super-polynomially as $x\to0$, but it is not even $C^1$.  Given the degeneracy of the lower bound in \Cref{t.lower} near the edge of the non-vacuum region (and the resulting degeneracy of the ellipticity of $\QRL(f,\cdot)$), one cannot rely on smoothing estimates here. We do not have a clear heuristic as to whether one should expect higher regularity of $f$ at the interface.  This is an interesting topic for future work.

\subsection{The general mass spreading lemmas}\label{ss.general_spreading_lemmas}

Here, we give the statements of the spreading lemmas that are used in our proof of \Cref{t.lower}. We have made these lemmas as general as we can in the hope that they may be useful for future research.

Suppose that $g$ is a classical supersolution of the following linear relativistic equation:
\be\label{e.rkfp_lower}
	\begin{cases}
		\Yt{p} g
			\geq \Tr(a D^2_p g) + b\cdot \nabla_p g + c g
				\qquad&\text{ in } (0,T)\times \R^{2d},\\
		g = g_{\rm in}
			\qquad &\text{ on } \{0\} \times \R^{2d}.
	\end{cases}
\ee
Note that this linear equation is posed in a general spatial dimension $d$, while our main results about relativistic Landau are posed in three spatial dimensions. We make the assumptions that $\tau \in W^{1,\infty}$, $a, b,  c_-\in L^\infty_\loc$, and that $a$ is locally uniformly elliptic: there is a non-negative, measurable $\lambda$ such that
\be\label{e.ellipticity}
	\frac{1}{\lambda(t,x,p)} |\xi|^2
		\leq \xi \cdot a(t,x,p) \xi
			\qquad\text{ for all } \xi \in \R^d.
\ee
Often we assume that $\lambda \in L^\infty_{\rm loc}$; however, this need not be the case.  
By allowing $\tau$ to be general, we cover both the classical case $\tau(p)=p$ and the relativistic case $\tau(p) = \sfrac{p}{\pp}$.

We first show how the dynamics of~\eqref{e.rkfp_lower} spreads mass in $p$ when the viscosity is positive; that is, $\lambda \in L^\infty_{\rm loc}$.

\begin{proposition}\label{p.diffusion}
     Suppose that $g$ satisfies~\eqref{e.rkfp_lower}, and that there exist $\delta, r_p, r_x>0$ and $x_0, p_0 \in \R^d$ such that
	\be
		g_{\rm in} > \delta \1_{B_{r_x}(x_0)\times B_{r_p}(p_0)}.
	\ee
    For any $t_0\geq t > 0$ and $p_{t_0} \in \R^d$, define the paths
    \be\label{e.spreading_trajectory}
		p_t = p_0 + \frac{t}{t_0}(p_{t_0}-p_0)
		\qquad\text{ and }\qquad
		x_t = x_0 + \int_0^t \tau(p_s) ds,
	\ee
    and the moving ball
	\be\label{e.cP_t}
		\cP_t = \cP_{t, t_0,x_0,p_0,p_{t_0}, r_x, r_p} = \{(x,p) :
				|x - x_t| < r_x,
				|p - p_t| < r_p\}.
	\ee 
	Assume $t_0>0$ is sufficiently small that 
	\be\label{e.integral smallness condition}
		\int_0^{t_0}
			\frac{\|a\|_{L^\infty(\cP_t)}}{r_p^2} dt
			\leq \eps
        \qquad\text{ and }\qquad
        \frac{r_p}{r_x}\int_0^{t_0} \|D\tau\|_{L^\infty(\cP_t)} dt \leq \frac{\log 2}{3},
	\ee
    for some $\eps>0$ depending only on the dimension $d$.
    
	Then there exists $\bar \delta>0$, given explicitly below, such that
	\be\label{e.c073101}
		g\left(t_0, x_{t_0}, p_{t_0}\right)
			\gtrsim \bar \delta \1_{B_{\frac{r_x}{4}}(x_{t_0})\times B_{\frac{r_p}{2}}(p_{t_0})}.
	\ee
	 We have the following representation for $\bar \delta$: 
	\be
	\begin{split}
		\bar \delta
			= \delta
                \exp\Bigg\{-\int_0^{t_0}\|c_-\|_{L^\infty(\cP_t)} \dt
                - C \int_0^{t_0} \bigg[
                    &
                    \|D\tau\|_{L_{x,p}^\infty(\cP_t)}
                    + \|\lambda\|_{L^\infty(\cP_t)}
                        \Big(
                            \frac{|p_{t_0} - p_0|^2}{t_0^2}
                            + \|b\|_{L^\infty(\cP_t)}^2
                        \Big)
                    \\&
                    +\frac{1}{r_p}
                        \Big(
                            \frac{|p_{t_0} - p_0|}{t_0}
                            + \|b\|_{L^\infty(\cP_t)}
                        \Big)
                    \bigg]
                    dt
                    \Bigg\}.
	\end{split}
	\ee
    The constant $C$ depends only on the dimension $d$. 
\end{proposition}
Let us emphasize that $p_{t_0} \in \R^d$ can be chosen freely in this proposition, unlike $t_0$ (which satisfies a smallness condition) and $x_{t_0}$ (which is determined by $x_0$, $t_0$, and $p_{t_0}$). 

The main idea behind the proof of \Cref{p.diffusion} is, ignoring transport dynamics, to think of $g$ as solving a parabolic equation in $p$.  Hence, we aim for a lower bound that is Gaussian in $p$, depending on the initial data.  When $\lambda$ is constant, this is reflected in the $|p_{t_0}-p_0|^2/t_0$ term that results from computing the integral above.  To obtain \Cref{p.diffusion}, we construct an explicit lower barrier on a ``shrinking'' box that follows $p_t$ in momentum and follows transport $x_t$ in $x$. While the lower bound obtained here is undoubtedly not sharp, it has the advantage that it is localized to $\cP_t$.  This is essential in its application to \Cref{t.lower} due to the fact that~\eqref{e.rLandau} is nonlinear and, thus, $a^f$ is not bounded below everywhere.

Next, we quantify how $g$ spreads along transport.  This result does not use the lower ellipticity of the matrix $a$; that is, we allow $\lambda = +\infty$. 

\begin{proposition}\label{p.transport}
    Suppose that $g$ satisfies~\eqref{e.rkfp_lower}, and that there exist $\delta, r_p, r_x>0$ and $x_0,p_0\in \R^d$ such that
	\be
		g_{\rm in} > \delta \1_{B_{r_x}(x_0)\times B_{r_p}(p_0)}.
	\ee
    For any $t$, let
	\be\label{e.x_t}
		x_t = x_0 + t \tau(p_0),
	\ee
    and let $\cP_t = \cP_{t,x_0,p_0,r_x,r_p}$ be the time slices of the ball around $(x_t, p_0)$; see~\eqref{e.cP_t} with $p_t = p_0$ for all $t$. 
	Let $t_0>0$ satisfy the smallness assumption~\eqref{e.integral smallness condition}, as well as the condition
    \be\label{e.t_0}
		\int_0^{t_0}
            \frac{\|b\|_{L^\infty(\cP_t)}}{r_p}
            dt
			\leq \eps,
	\ee
    for $\eps$ sufficiently small, depending only on dimension $d$.

    Then there exists $\bar \delta>0$ such that
	\be
		g\left(t_0\right)
			\gtrsim \bar \delta \1_{B_{\frac{r_x}{4}}(x_{t_0}) \times B_{\frac{r_p}{2}}(p_0)}.
	\ee
	Moreover, we have the following representation for $\bar \delta$: there is $C>0$ depending only on dimension such that
	\be
		\bar \delta
			= \delta \exp\left\{ -\int_0^{t_0}\|c_-\|_{L^\infty(\cP_t)} \dt - C \int_0^{t_0} 
				\|D\tau\|_{L^\infty(\cP_t)} dt
					\right\}.
	\ee
\end{proposition}

To prove \Cref{p.transport}, we construct a barrier that follows $x_t$ and does not move in $p$.  Although our proof is not probabilistic, the essential idea is to understand how much the Brownian-type behavior in $p$ moves mass out of $\cP_t$.  This is done, again, via the construction of an explicit lower barrier.  We, again, point out that \Cref{p.transport} has the advantage that $\bar \delta$ has a localized dependence on the coefficients.

\subsection{Related work}
\label{ss.related}

\subsubsection{Lower bounds for classical kinetic equations}

Pointwise lower bounds are an important topic in collisional kinetic equations such as the Boltzmann and Landau equations, in particular because of the need to obtain coercivity estimates for the nonlocal collision operators. Early work focused on the spatially homogeneous Boltzmann equation.  This dates at least back to the work of Carleman~\cite{carleman1933boltzmann} nearly a century ago; see also the more recent work~\cite{pulvirenti1997boltzmann, fournier2001positivity}.  Later work~\cite{mouhot2005lowerbounds,Briant,Briant2} extended these results to the spatially inhomogeneous Boltzmann equation, albeit under a cutoff assumption or assuming that $D^2_v f$ is uniformly bounded.  Let us also mention the paper~\cite{imbert2019lowerbounds} of Imbert, Mouhot, and Silvestre, which establishes Gaussian lower bounds assuming boundedness of the mass, energy, and entropy densities, but with the assumption that the mass density is uniformly bounded from below.

The thread of research that we follow here begins with~\cite{HST2018landau}, in which three of the present authors showed, roughly, that if the diffusion coefficient in the classical Landau equation is bounded (depending on the setting, this can be done via bounds on the mass and energy densities only) and~\eqref{e.initial_mass_core} holds, then $f$ is positive everywhere in $(0,\infty)_t \times \R^3_x \times \R^3_v$.  This was done via a probabilistic argument.  A deterministic approach, based on barriers, was later developed by the same group to extend this result to the (non-cutoff) Boltzmann equation~\cite{HST2020lowerbounds}.  The ideas used here inspired a deterministic argument for the hard potentials case of the classical Landau equation~\cite{S2018hardpotentials}.
Let us also mention a recent work~\cite{anceschi2024fokkerplanck} of Anceschi and Zhu establishing a similar lower bound for a nonlinear kinetic Fokker-Planck equation along the lines of the work above, with the main difference being that spreading in $v$ is established using a Harnack chain.

Some of the results quoted in the previous paragraph, such as \cite{anceschi2024fokkerplanck, Briant2, HST2018landau, HST2020lowerbounds, snelson2024hardpotentials}, establish the instantaneous filling of vacuum regions for the classical Landau and Boltzmann equations. Let us emphasize again that this behavior is quite different from the finite-speed filling observed for relativistic kinetic equations in the present article.  The differences show up in many technical ways in the argument.  On the other hand, the similarities inspire us to contribute the general mass spreading lemmas: \Cref{p.diffusion} and \Cref{p.transport}.  These results are quite general, and their proofs are simple, explicit, and self-contained.  They do not rely on arduous-to-establish Harnack inequalities.  We hope they prove useful in future research.

\subsubsection{Small time upper bounds for classical kinetic equations}
Our second main result, \Cref{t.upper}, establishes double exponential decay near the edge of the light cone.  Of course, this question does not immediately translate to one for the classical equations. The closest analogue would be upper bounds away from the initial support for $t\ll 1$; that is, how fast a solution grows from vacuum.  To the best of our knowledge, this question has not been studied for the Landau and Boltzmann equations.  Our work here, however, provides a blueprint towards answering this.

\subsubsection{Results on relativistic kinetic equations}


Much of the mathematical theory on the relativistic Landau equation \eqref{e.rLandau} is concerned with solutions near a J\"uttner equilibrium state $J(t,x,p) = \exp\{-\pp\}$, which takes the place of the usual Maxwellian equilibrium of the classical setting. See the work of Lemou~\cite{lemou2000linearized} on the linearized operator around $J$, as well as the global existence result of Strain-Guo \cite{strain2004stability} for the relativistic Landau-Maxwell system (this proof can easily be adapted to the single equation \eqref{e.rLandau}). For further results on solutions near equilibrium, and convergence to equilibrium as $t\to \infty$ for \eqref{e.rLandau} as well as Vlasov-Poisson-Landau and Vlasov-Maxwell-Landau, we refer to \cite{luo2016spectrum, yang2010hypo, yang2012relativistic, li2017spectrum, liu2014optimal}. See also \cite{cao2025newtonian} for the Newtonian limit of relativistic Vlasov-Maxwell-Landau near equilibrium.

In the work of Lyu-Sun-Wu \cite{lyu2022finite}, the authors establish finite speed of propagation for solutions to \eqref{e.rLandau} near equilibrium. The framework in \cite{lyu2022finite} does not allow vacuum regions (it is the perturbation from equilibrium that is compactly supported, rather than the solution itself) and therefore the setting is quite different from the current article.

For solutions close to a {\it local} J\"uttner state (i.e. travelling relativistic Maxwellian), we refer to \cite{ouyang2022hilbert} for the fluid-dynamic limit of \eqref{e.rLandau}.

The relativistic Landau equation has also been studied in the space homogeneous case: see \cite{strain2019relativistic} for entropy dissipation estimates and existence of weak solutions, and \cite{strain2020uniqueness} for uniqueness. This is quite far from the setting here, where the spatial dynamics are the focus.

Regarding the far-from-equilibrium, inhomogeneous case, the present authors \cite{HSTT} studied global smoothing estimates for \eqref{e.rLandau} under the assumption of mass, energy, and entropy densities uniformly bounded above, and mass density bounded below. The results of the current article allow one to strengthen the result in \cite{HSTT} (see \Cref{c.smoothness}). 

We also refer to \cite{anceschi2022relativistic}, in which  pointwise lower bounds are established for solutions to a linear relativistic Fokker-Planck equation (see also the work~\cite{alcantara2011relativistic}).  The authors prove a Harnack inequality and iterate it along optimal paths 
to obtain a lower bound in terms of the fundamental solution.  The setting in \cite{anceschi2022relativistic} is quite different from ours: they consider a linear PDE for which lower ellipticity is available {\it a priori}, whereas we consider a nonlinear PDE for which lower ellipticity inside the light cone must be proven from scratch via vacuum-filling. Let us note that the lower bounds in \cite{anceschi2022relativistic} are exponentially small in $\eps_{t,x}$, which reflects the fact that our {\it upper bounds} from \Cref{t.upper} (which are double-exponentially small in $\eps_{t,x}$) do not hold at the linear level, as discussed above.


\subsection{Notation}\label{ss.notation}

We use the notation $A\lesssim B$ to mean that $A \leq C B$ for some constant $C>0$ that is universal (when our analysis is in three dimensions) or depending only on dimension (when our analysis is in $n$ dimensions).  When $A\lesssim B$ and $B\lesssim A$, we write $A\approx B$.  Occasionally, we abuse notation using $A\lesssim B$, where there is a dependence on some particular quantity; in this case, we clarify the dependence immediately after stating the inequality.

In order to help the reader parse the three types of inequalities -- those depending on the nonlinear dynamics of~\eqref{e.rLandau}, those depending on the linear dynamics of equations such as~\eqref{e.rkfp_lower}, and those that hold for generic functions -- we use, respectively, the functions $f$, $g$, and $h$.

For functions $h\in L^q(\R^3)$ and $k\in \R$, we define the $L^q_k$-norm as
\be
	\|h\|_{L^q_k}
		:= \|\cdcd^k h\|_{L^q}
		= \left( \int \pp^{kq} |h(p)|^q \dpp \right)^{\sfrac1q}.
\ee
with the appropriate modifications for the case $q=\infty$.  Recall, here, the Japanese bracket notation: for any $z \in \R^d$, let
\be
    \langle z \rangle = \left(1 + |z|^2\right)^{\sfrac12}.
\ee

\section{Preliminaries: bounds on the coefficients}\label{s.prelim}

Here, we state some bounds on the coefficients in~\eqref{e.rLandau}.  The first three lemmas given here were previously known; our new contribution, \Cref{l.a^f_lower}, is a lower bound on ellipticity from pointwise lower bounds on $f$.  Previous lower bounds, such as~\cite[Lemma~14]{strain2019relativistic}, deduce lower bounds on the ellipticity of $\QRL$ via integral bounds on $f$: a mass density lower bound is assumed, {\em as well as upper bounds on the mass and entropy densities}.  While the lower bound we assume here is stronger, an advantage to our approach is that we do not rely on any upper bounds.

\subsection{Upper bounds on the coefficients}


Let us begin by stating upper bounds on the diffusivity $a^f$ in~\eqref{e.rLandau}.
\begin{lemma}
	{\cite[Lemmas 13 and 14]{strain2019relativistic}}
	\label{l.a^f_upper}
	Suppose that $h \in L^1_1(\R^3)\cap L^3(\R^3)$.  Then
    \be
		a^h(p) \lesssim \pp\|h\|_{L^1_1 \cap L^3} \Id.
	\ee
    If, additionally, $h \in L^1_s(\R^3)$ for $s>2$, then
	\be
		a^h(p) \lesssim \|h\|_{L^1_s \cap L^3}\Id.
	\ee
	
\end{lemma}

Here, the notation $M \lesssim N$ for matrices $M,N$ means that $CN - M$ is nonnegative definite for some constant $C>0$.

We now state bounds on the first order coefficients $b^f$ in~\eqref{e.rLandau}.
\begin{lemma}
	\cite[Lemma~5.3]{HSTT}
	\label{l.b-upper}
	Suppose that $h\in L^\infty(\R^3)\cap L^1_1(\R^3)$.  Then, for all $p\in\R^3$,
	\be
		|b^h(p)|
			\lesssim \pp^{\sfrac13} \|h\|_{L^\infty\cap L^1_1}. 
	\ee
	If, in addition, $h\in L^\infty_1(\R^3)$, then 
	\be
		|b^h(p)|
			\lesssim \|h\|_{L^\infty_1\cap L^1_1}. 
	\ee
\end{lemma}

Finally, we give upper bounds on the zeroth order coefficient $c^f$.
\begin{lemma}
	\cite[Lemma~5.2]{HSTT}
	\label{l.c-upper}
	For $h\in L^\infty(\R^3)\cap L^1(\R^3)$, we have, for any $p\in \R^3$,
	\be
		|c^h(p)|
			\lesssim \|h\|_{L^\infty \cap L^1}.
	\ee
\end{lemma}

\subsection{Lower bounds on the diffusivity $a$}

Here we present a new estimate which provides a direct link between pointwise lower bounds and the ellipticity of the matrix $a^f$. It may be of independent interest because, in contrast to previous results, it holds without any conditions on $h$ from above.
\begin{proposition}\label{l.a^f_lower}
Suppose that $h: \R^3 \to [0,\infty)$ is measurable and satisfies
\be
	h \geq \delta \1_{B_r(p_0)}
\ee
for some $r>0$ and $p_0 \in \R^3$ with $r \lesssim \ppo$.  Then
\be
	\xi \cdot a^h(p)\xi
		\gtrsim  \frac{\delta r^5}{\ppo^4}|\xi|^2,
\ee
for any $\xi\in \R^3$.  
The implied constant depends only on the one in the inequality $r \lesssim \ppo$.
\end{proposition}
The proof of \Cref{l.a^f_lower} is postponed until \Cref{ss.a^f_lower}.

\section{The lower bound of $f$}\label{s.lower}

In order to establish \Cref{t.lower}, we prove a preliminary version that quantifies mass spreading via diffusion (\Cref{p.diffusion}) and transport (\Cref{p.transport}).   We state this intermediate result here.  It contains the majority of the work in proving \Cref{t.lower}.  

\begin{proposition}
\label{p.lower}
Let $f$ be a solution of the relativistic Landau equation \eqref{e.rLandau} satisfying the  assumptions of \Cref{t.lower}. The following holds: 
\begin{enumerate}[(i)]

    \item \label{i.generic_l}
        (Generic bound) For any compact set
        \be 
            \tilde K \subset \{(t,x,p) \in [0,T) \times \R^3 \times \R^3 : |x-x_0| < t\},
        \ee
        we have
        \be
            \inf_{\tilde K} f > 0,
        \ee
        where the infimum depends only on $r_x$, $r_p$, $\delta$, $\tilde K$, $p_0$, and the quantities in~\eqref{e.quantities}.
        
    \item\label{i.fast_decay_l_vacuum}
        (Improved bound in the fast decay case near vacuum) Under the assumptions of \Cref{t.lower}.\eqref{i.fast_decay}, there is $\bar\theta > 0$ such that, if
   \be\label{e.c111401}
    0
        < t - |x-x_0|
        < \bar\theta\min\left\{
        t,
        r_p^2,
        r_x,
        \frac{1}{\max\{1,t^{-\sfrac12}\} \langle \frac{t}{r_x}\rangle}
    \right\},
   \ee
   then
        \be
        \begin{split}
            f(t,x,p)
            \gtrsim
                \delta
                \exp\Bigg\{- &\frac{\tt^5}{r_x^5}\exp\left\{ \frac{\ppo^4}{\bar \theta \delta r_p^5} \left(\frac{|p_0|^2}{t-|x-x_0|} + \frac{t^2}{(t-|x-x_0|)^3}\right)\right\}
                \\&\qquad
                \cdot \left[\frac{|p|^2}{t - |x-x_0|} + \frac{t^2}{(t - |x-x_0|)^3}\right]
                \Bigg\}.
        \end{split}
        \ee
        The constant $\bar \theta$ depends only on $\delta$, $r_p$, $r_x$, and the quantities in~\eqref{e.fast_decay_conditions}.
                
        \item\label{i.fast_decay_good_momentum}
        Suppose that $p$ is a ``good'' momentum to reach $x$ from $x_0$:
        \be
            |p| \geq \frac{1}{\left(1 - \frac{|x-x_0|}{t}\right)}
            \qquad\text{ and }\qquad
            \frac{p}{|p|} \cdot \frac{x-x_0}{|x-x_0|}
                \geq 1 - \frac{\bar \theta r_x^2}{\langle t_e\rangle^2}.
        \ee
        Under the assumptions of~\eqref{i.fast_decay_l_vacuum}, we have
        \be
            f(t,x,p)
                \gtrsim \delta \exp\left\{ - \frac{\ppo^4}{\bar \theta \delta r_p^5} \frac{|p_0 - p|^2 + |p|^2 \left[1 - \frac{p}{|p|}\cdot \frac{x-x_0}{|x-x_0|}\right]}{t - |x-x_0|}\right\}.
        \ee
        The constant $\bar \theta$ depends only on $\delta$, $r_p$, $r_x$, and the quantities in~\eqref{e.fast_decay_conditions}.

        \item\label{i.fast_decay_l_interior}
            (Improved bound in the fast decay case away from vacuum) Under the assumptions of \Cref{t.lower}.\eqref{i.fast_decay}, if
            \be
               t - |x-x_0|
        \geq \bar\theta \min\left\{t, r_p^2, r_x, \sfrac{r_x}{t} \right\},  
            \ee
            then there is a constant $\gamma$ depending on $t$, $\delta$, $r_x$, $r_p$, $p_0$, and the quantities in~\eqref{e.fast_decay_conditions} such that
            \be
                f(t,x,p) \geq \exp\left\{-\gamma - \gamma |p|^2\right\}.
            \ee
    
\end{enumerate}
\end{proposition}

The main difference between \Cref{t.lower} and \Cref{p.lower} is that \Cref{p.lower} quantifies mass spreading from the {\em center} of the ball $x_0$ while \Cref{t.lower} allows mass to spread from any part of the ball $B_{r_x}(x_0)$.   This is, roughly, seen by assuming that the endpoint of the spreading $x_e$ satisfies $|x_e - x_0| < t$ in \Cref{p.lower} and $|x_e-x_0| < r_x + t$ in \Cref{t.lower}.

Let us now show how to bootstrap from the proposition to the theorem.

\begin{proof}[Proof of \Cref{t.lower}]
We consider only the case of fast decay near the boundary.  The slow decay case and the interior fast decay case are simpler.  Indeed, the desired upper bound in these cases is stated less precisely, making its proof easier.  See the proof of \Cref{p.lower} for an illustration of this. 

Without loss of generality, we take $x_0 = 0$. Additionally, we abuse notation and take
\begin{equation}
    \eps_{t,x} = 1 - \frac{|x|-r_x}{t}.
\end{equation}
Our assumptions yield that $\eps_{t,x} \ll 1$.

We define some parameters that allow us to apply \Cref{p.lower}.  Let $\bar \theta \in (0,1)$ be as in~\eqref{e.c111401}.  Let
\be\label{e.c111602}
    \tilde r_x
		:= \tilde \theta t \eps_{t,x}
		= \tilde \theta( t + r_x - |x| ),
	\quad
	\tilde \theta = \frac{1}{1+\frac{\bar\theta}{2\tt}},
	\quad
	\tilde x
		= \alpha x,
	\quad\text{ and }\quad
	\alpha = \frac{r_x - \tilde r_x}{|x|}.
\ee
See \Cref{f.theorem figure} for an illustration of these constants.
\begin{figure}
    \begin{tikzpicture}

        \coordinate (E) at (.9333,.35898);
        \coordinate (P) at (.65,.25);
        \def\rx{1.5};
        \def\trx{.35};
        \def\nx{3.5};
        \def\alpha{\rx-\trx};
        \coordinate (tX) at (${\alpha}*(E)$);
        \coordinate (X) at (${\nx}*(E)$);

        \draw[<->] (-5,0) -- (5,0);
        \draw[<->] (0,-2) -- (0,2);

        \draw[red] (0,0) circle (\rx);
        \fill[red, opacity=.1] (0,0) circle (\rx);
            \node[red, left] at (${\rx}*(-1,.2)$) {\scriptsize $B_{r_x}$};

        \fill[blue] (tX) circle (1pt);
            \node[blue,left] at (tX) {\scriptsize $\tilde x$};
        \draw[blue, thick, dotted] (tX) circle ({\trx});
            \node[blue,below] at ($(tX) - {1.3*\trx}*(0,1)$) {\scriptsize $B_{\tilde r_x}(\tilde x)$};

        \fill[violet] (X) circle (1pt);
            \node[violet, above left] at (X) {\scriptsize $x$};
        \draw[thick, dashed] (-25:{\nx+\trx}) arc (-25:35:{\nx+\trx});
        \draw[thick, dashed] (145:{\nx+\trx}) arc (145:205:{\nx+\trx});
        
    \end{tikzpicture}
    \caption{Here we illustrate the change to the tilde quantities.  This figure of physical space, not phase space or momentum space.  The large dashed circle is the edge of the light cone, the red circle is the initial support, and the dotted blue circle is the restricted support on which we apply \Cref{p.lower}.  We note that the distance of $x$ to $\partial B_{r_x}$ is the same order as the distance from $x$ to the edge of the light cone.  This is what allows \Cref{p.lower} to provide a meaningful lower bound.}
    \label{f.theorem figure}
\end{figure}
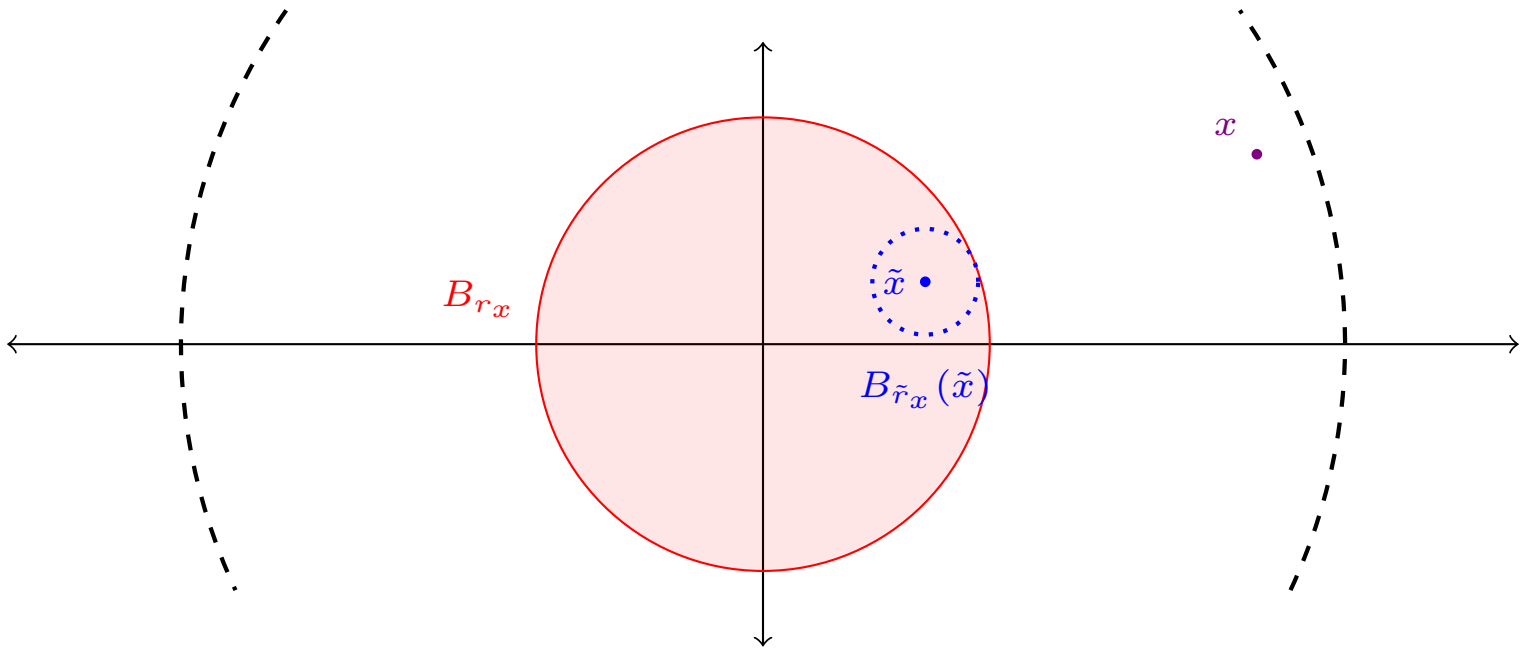
Observe that $B_{\tilde r_x}(\tilde x) \subset B_{r_x}$; indeed, by construction,
\be
	|\tilde x| + \tilde r_x
		= \frac{r_x - \tilde r_x}{|x|} |x| +  \tilde r_x
		= r_x.
\ee
Hence,
\be
	f_{\rm in} \geq \delta \1_{B_{\tilde r_x}(\tilde x) \times B_{r_p}(p_0)}.
\ee
Let us now check that the assumption of \Cref{p.lower}.\eqref{i.fast_decay_l_vacuum} is satisfied for this choice of parameters.  Indeed, from~\eqref{e.c111401}, we require that
\be\label{e.lemma_use_condition}
	t - |x - \tilde x|
    \leq \bar \theta \min\left\{t, r_p^2, \tilde r_x, \frac{1}{\langle t^{-\sfrac12}\rangle \langle \frac{t}{\tilde r_x}\rangle}\right\}.
\ee
We first observe that, by construction,
\be\label{e.t eps_t}
\begin{split}
	t - |x - \tilde x|
		&= t - (1-\alpha) |x|
		= t - |x| + \alpha |x|
		= t - |x| + r_x - \tilde r_x
		= t\eps_{t,x} - \tilde \theta t\eps_{t,x}
		\\&
		=  ( 1 - \tilde \theta)t\eps_{t,x}
		= \frac{\frac{\bar\theta}{2\tt}}{1+ \frac{\bar \theta}{2\tt}} t\eps_{t,x}
		= \frac{\bar \theta}{ 2\tt + \bar \theta} t \eps_{t,x}. 
\end{split}
\ee
Recall that, by assumption,
\be
	t \eps_{t,x} \leq \min\left\{t, r_p^2\right\}.
\ee
We clearly see that
\be
	t - |x - \tilde x|
		\leq \bar \theta t \eps_{t,x}
		\leq \bar \theta \min\{t, r_p^2\},
\ee
as desired. 
Additionally, by~\eqref{e.t eps_t}, we find
\be
	t - |x - \tilde x|
		= \bar \theta \left( \frac{1}{2\tt + \bar \theta}\right)  t \eps_{t,x}
        = \frac{\bar \theta}{2\tt} \left( \frac{1}{1 + \frac{\bar \theta}{2\tt}}\right)  t \eps_{t,x}
        = \frac{\bar \theta}{2\tt} \tilde \theta  t \eps_{t,x}
		= \frac{\bar \theta}{2\tt} \tilde r_x.
\ee
We immediately verify that
\be\label{e.c102601}
    t - |x-\tilde x| \leq \bar \theta \tilde r_x,
\ee
as desired.  
Finally, in order to see that
\be
    t - |x-\tilde x| \leq \frac{\bar \theta}{\langle t^{-\sfrac12}\rangle \langle \frac{t}{\tilde r_x}\rangle},
\ee
One can easily check that $\tilde r_x < t$ and that
\be
    \frac{t}{2 \tt} \leq \frac{1}{\langle t^{-\sfrac12}\rangle}.
\ee
As a result,
\be\label{e.c102602}
    t - |x - \tilde x|
    = \frac{\bar \theta}{2\tt} \tilde r_x
    = \bar \theta \frac{t}{2\tt} \frac{1}{ \langle\frac{t}{\tilde r_x}\rangle}
    \leq \frac{\bar \theta}{\langle t^{-\sfrac12}\rangle}\frac{1}{ \langle\frac{t}{\tilde r_x}\rangle}.
\ee
Hence,~\eqref{e.lemma_use_condition} is satisfied.
We point out here and in~\eqref{e.c102601} that is crucial that a $\tilde r_x$ appears in the conditions of \Cref{p.lower} instead of $\tilde r_x^2$.  See the remark below~\eqref{e.r_x squared point}.

As a result, we may apply \Cref{p.lower}.\eqref{i.fast_decay_l_vacuum} to deduce that
\be
\begin{split}
	f(t,x,p)
        \gtrsim \delta
        \exp\Bigg\{- \frac{(1+t)^5}{\tilde r_x^5}
            &\exp\left\{\frac{\ppo^4}{\bar\theta \delta r_p^5} \left(\frac{|p_0|^2}{t-|x-\tilde x|} + \frac{t^2}{(t-|x-\tilde x|)^3}\right)\right\}
            \\&
            \left[
                \frac{|p|^2}{t - |x-\tilde x|}
                + \frac{t^2}{(t - |x-\tilde x|)^3}
            \right]
        \Bigg\}.
\end{split}
\ee
Recalling~\eqref{e.t eps_t}, we find
\be
\begin{split}
	f(t,x,p)
        \gtrsim
        \delta
        \exp\Bigg\{
            - \exp\left\{ \frac{\ppo^4}{\bar \theta \delta r_p^5} \left(\frac{\ott |p_0|^2}{\eps_{t,x}} + \frac{ \ott \tt^2 }{\eps_{t,x}^3}\right)
            \right\}
            \left[\frac{\ott |p|^2}{\eps_{t,x}} + \frac{\ott \tt^2}{\bar \theta^2 \eps_{t,x}^2}\right]
        \Bigg\}.
\end{split}
\ee
After absorbing the additional $\bar \theta$-terms into the double exponential, we have exactly the claimed asymptotics in \Cref{t.lower}.\eqref{i.fast_decay}.

We now consider the improved bound at ``good'' momenta. 
This is immediate from \Cref{p.lower}.\eqref{i.fast_decay_good_momentum} if its assumptions are satisfied.  Since $x \parallel \tilde x$ by construction, we immediately have that
\be\label{e.c070602}
    \frac{p}{|p|} \cdot \frac{x-\tilde x}{|x-\tilde x|}
    = \frac{p}{|p|}\cdot \frac{x}{|x|}
	\geq 1 - \frac{\theta\eps_{t,x}^2}{\tt^2}.
\ee
Using~\eqref{e.c111602}, it is easy to check that, up to decreasing $\theta$ in the assumption~\eqref{e.c070601}, we have
\be
	\frac{p}{|p|} \cdot \frac{x- \tilde x}{|x - \tilde x|} \geq 1 - \frac{\bar \theta \tilde r_x^2}{(1+t)^2}.
\ee
Next, we need to check that
\be
	|p| \geq \frac{1}{\left(1 - \frac{|x-\tilde x|}{t}\right)}.
\ee
Using~\eqref{e.t eps_t}, this is equivalent to
\be\label{e.c101501}
	|p|
		\geq \frac{1}{\frac{\bar \theta}{\tt+\bar \theta} \eps_{t,x}}
		= \frac{\tt + \bar \theta}{\bar \theta} \frac{1}{\eps_{t,x}}.
\ee
Again, up to decreasing $\theta$ in~\eqref{e.c070601}, this holds by assumption.  Hence,~\eqref{e.c101501} holds.  
As a result, \Cref{p.lower}.\eqref{i.fast_decay_good_momentum} implies that
\be
	f(t,x,p)
		\gtrsim \delta \exp\left\{ - \frac{\ppo^4}{\bar \theta \delta r_p^5} \frac{|p-p_0|^2 + |p|^2\left[1 - \frac{p}{|p|}\cdot \frac{x}{|x|}\right]}{t - |x-\tilde x|}\right\}.
\ee
We used~\eqref{e.c070602} above.
Using~\eqref{e.t eps_t} once more, we find the desired inequality
\be
	f(t,x,p)
		\gtrsim \delta \exp\left\{ -  \frac{\ppo^4}{\bar \theta^2 \delta r_p^5}  \ott \left(\frac{|p-p_0|^2 + |p|^2\left[1 - \frac{p}{|p|}\cdot \frac{x}{|x|}\right]}{\eps_{t,x}}\right)\right\}.
\ee
which finishes our proof.
\end{proof}

\subsection{Spreading from the center of the ball: \Cref{p.lower}}\label{ss.lower_center}

We now prove the simpler spreading result that is the heart of the proof of the main theorem.  

\begin{proof}[Proof of \Cref{p.lower}] 
Without loss of generality, we may take
\be\label{e.x_0}
	x_0 = 0.
\ee
Fix an endpoint $(t_e,x_e,p_e) \in (0,T]\times \R^3 \times \R^3$ such that
\be
	|x_e| = |x_e - x_0| < t_e.
\ee
Our goal is to obtain a lower bound on $f(t_e,x_e, p_e)$.

The bounds that we obtain on the coefficients depend sensitively on the decay of $f$; see \Cref{l.a^f_upper,l.b-upper}.  The skeleton of the argument, however,  does not change substantially.  As a result, we aim to prove all estimates in one argument by defining the following upper bounds:
\be\label{e.overline_A}
	\bar A(p)
		= \begin{cases}
			1
				\qquad &\text{ if } f \in L^\infty_{t,x}\left(L^\infty\cap L^1_s\right) \text{ for some $s>2$},\\
			\pp
				\qquad &\text{ if } f \in L^\infty_{t,x}\left( L^\infty \cap L^1_1\right)
		\end{cases}
\ee
and
\be\label{e.overline_B}
	\bar B(p)
		= \begin{cases}
			1
				\qquad &\text{ if } f \in L^\infty_{t,x}\left(L^1_1 \cap L^\infty_1\right),\\
			\pp^{\sfrac13}
				\qquad &\text{ if } f \in L^\infty_{t,x}\left(L^1_1 \cap L^\infty\right).
		\end{cases}
\ee
We then have that
\be\label{e.overline_bounds}
	|a^f(p)| \lesssim \bar A(p),
	\quad\text{ and }\quad
	|b^f(p)| \lesssim \bar B(p).
\ee
The implied constant above depends on various norms of $f$ depending on the particular case; see \Cref{l.a^f_upper, l.b-upper}.  We do not track the dependence in this proof.  Recall also that
\be
    c^f \geq 0,
\ee
so we may simply ignore its contributions in this proof.

Observe that
\be
	r_p \lesssim \ppo
\ee
so that, for all $p \in B_{r_p}(p_0)$,
\be\label{e.Bp_reduction}
	\bar A(p) \lesssim \bar A(p_0)
	\quad\text{ and }\quad
	\bar B(p) \lesssim \bar B(p_0).
\ee
We use this to simplify various estimates.

We perform the proof in several steps.   In these steps, we allow $\theta >0$ to be a small constant that will change line by line for the remainder of the proof.  We do not allow it to depend on the constants $r_x$, $p_0$, $r_p$, and $\delta$.  It can depend on the norms of $f$ occurring in the implied constants in~\eqref{e.overline_bounds}; that is, it depends on the $L^1_s$-norm of $f$ and the $L^\infty_m$-norm of $f$.  The ``fast decay'' case is when $s>2$ and $m = 1$, while the ``slow decay'' case is when $s=1$ and $m=0$.

We are now in position to begin the main thrust of the proof.

\medskip
\noindent
{\bf \#  Step one: retaining a core of mass for small times.} 
We begin by applying \Cref{p.transport} on a small time interval $[0,t_0]$, where
\be\label{e.t_0_1}
	t_0 := \min\left\{T, \frac{\theta r_p^2}{\bar A(p_0)}, \frac{\theta r_p}{\bar B(p_0)}, \frac{ r_x \log 2 }{3 r_p}, \frac{r_x}{8}\right\}.
\ee
\begin{figure}
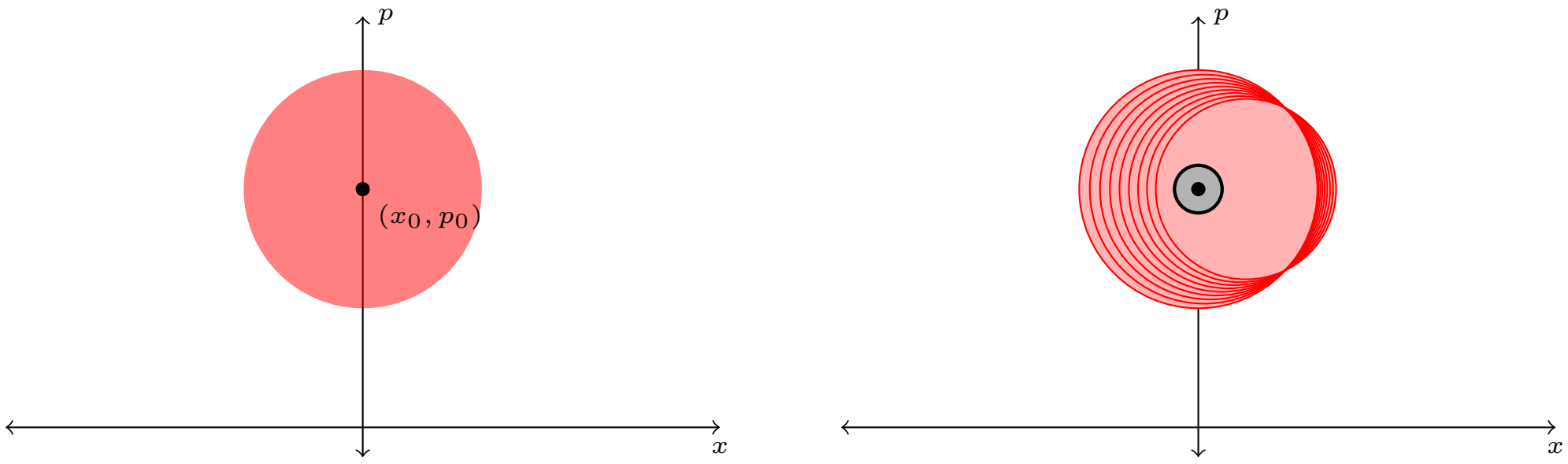

\centering
	\masscore
	\caption{A picture of the first step of the proof of \Cref{t.lower}.  The first picture is the lower bound on the support of $f_{\rm in}$.  The second picture shows the lower bound in \Cref{p.transport} over time as it traces out the path along $x_t$.  These are the shrinking red circles, one each for a uniform selection of times over $[0,t_0]$.  The gray circle shows the area where $f$ is bounded below for all $t \in [0,t_0]$, which is asserted in~\eqref{e.c071701}.}
	\label{f.small_time_transport}
\end{figure}
Due to~\eqref{e.Bp_reduction} and the choice~\eqref{e.t_0_1}  of $t_0$, the conditions of \Cref{p.transport} are satisfied.  Let us note that~\eqref{e.Bp_reduction} is used several times below; however, this is the last time we note it.  Now, applying \Cref{p.transport}, we have that, on $[0,t_0]$, 
\be\label{e.c071701}
	f(t)
		\gtrsim
			\delta \exp\left\{ - \frac{t}{\theta\ppo}\right\}
					\1_{B_{\theta r_x} \times B_{\frac{r_p}{2}}(p_0)}
		=: \delta \mu_{\rm Step1}(t,p_0)\, \1_{B_{\theta r_x} \times B_{\frac{r_p}{2}}(p_0)}.
\ee
Here we are using that, for all $t\in [0,t_0]$,
\be\label{e.c052001}
	B_{\theta r_x} \subset B_{\frac{r_x}{2}}(x_t),
\ee
due to the smallness of $\theta$, $\mu$, and $t_0$.  We justify the inclusion~\eqref{e.c052001} now, but note that it is illustrated in \Cref{f.small_time_transport}. First, observe that $t_0 \leq \theta$ (recall that $r_p \leq 1$ and $\bar A \geq 1$).  Then, up to decreasing $\theta$,  if $x \in B_{\theta r_x}$,
\be
	|x_t-x| 
		\leq |x_t| + |x|
		\leq t_0 + \theta r_x
		\leq \frac{r_x}{8} + \theta r_x
		\leq \frac{r_x}{4}
		\qquad\text{ for all } t \in [0,t_0].
\ee
Here we used that, for all $t\in[0,t_0]$,
\be
	|x_t| = \left|x_0 + \int_0^t \rel{p_0} ds\right|
        = \left|\int_0^t \rel{p_0} ds\right|
        \leq t_0
\ee
in the second inequality, and we used~\eqref{e.t_0_1} in the third inequality.  We also note that the relativistic transport is useful here because $x_t$ has a maximum speed at any momentum.


The important consequence of~\eqref{e.c071701} is the following ellipticity lower bound on $a^f$. By \Cref{l.a^f_lower}, we find
\be\label{e.c061601}
	a^f \gtrsim \delta \mu_{\rm Step1}(t,p_0)\, \frac{r_p^5}{\ppo^4} \1_{B_{\theta r_x} \times \R^3}.
\ee
This is used crucially in the next step.

\medskip
\noindent
{\bf \#  Step two: spreading in $p$.} With the lower bound~\eqref{e.c061601} on $a^f$, we are able to spread in $p$ via \Cref{p.diffusion}.  See \Cref{f.spreading_in_p}.

Fix any $p \in \R^3$.   In order to apply \Cref{p.diffusion}, we have to restrict to a (possibly) smaller time interval depending on $p$; let
\be\label{e.t_p}
	t_p = \min\left\{t_0, \frac{\theta r_p^2}{\bar A(p)}\right\}
\ee
and consider the time interval $[0,t_p]\subset[0,t_0]$. 
Thus, \Cref{p.diffusion} yields, for any $t\in [0,t_p]$,
\begin{equation}\label{e.step2}
	\begin{split}
		f(t,x,p)
			&\gtrsim
				\delta \mu_{\step{1}}(t,p_0)\,
				\exp\left\{\frac{-\ppo^4}{\delta \mu_{\rm Step1}(t,p_0)\,  r_p^5}\left(\bar B(p)^2t + \bar B(p_0)^2 t + \frac{|p- p_0|^2}{t}\right)\right\}
				\1_{B_{\theta r_x}}(x)
			\\&
			=: \mu_{\step{2}}(\delta, r_p, p_0, p, t)\, \1_{B_{\theta r_x}}(x).
	\end{split}
\end{equation}
We note that we have simplified some of the terms from the statement of \Cref{p.diffusion} using the fact that $t_0, r_p \leq 1$, and we used that $\bar B(p_0) + \bar B(p)$  bounds the maximum of $\bar B(p_t)$ (resp. $\bar A(p_0) + \bar A(p)$ bounds the maximum of $\bar A(p_t)$) along the path $p_t$ connecting $p_0$ and $p$ in the statement of \Cref{p.diffusion}.

\begin{figure}
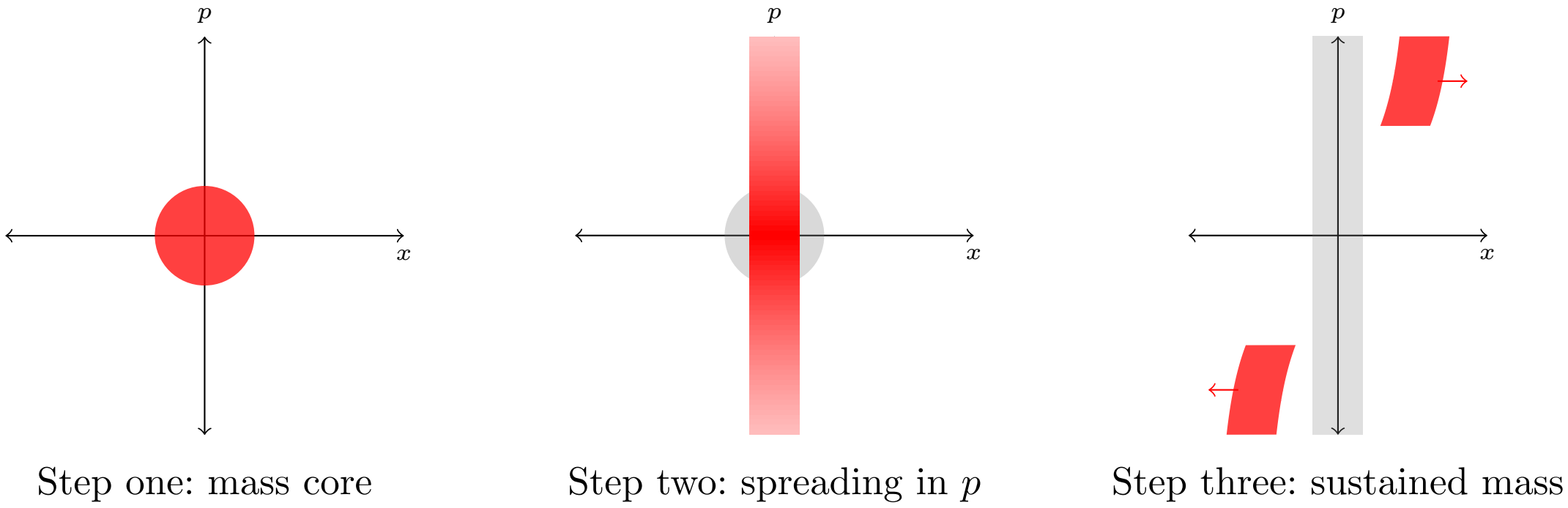

\centering
	\spreadinginp
	\caption{A picture of the first three steps of the proof of \Cref{t.lower}.  The first picture is the mass core at $p_0$.  Here, $p_0 = 0$, in contrast to \Cref{f.small_time_transport}.  The second picture shows how this support has grown in $p$ over time $[0,t_p]$ in the second step.  The third picture shows the third step, wherein mass is ``stored'' at large momenta until near the end time $t \approx t_e$.}
	\label{f.spreading_in_p}
\end{figure}

Here we are again using that $t_0$ is small enough that transport is negligible.  This is just as in~\eqref{e.c052001} and as illustrated in \Cref{f.small_time_transport}.  
We note that $\mu_{\step{2}}$ depends additionally on $p_0$, $\delta$,  $r$, and the $L^1_s$ and $L^\infty_m$-norms of $f$.  We denote the dependence only on $t$ and $p$ because these quantities vary over the course of the proof, while the others ($p_0$,  etc.) do not.

\medskip
\noindent
{\bf \#  Step three: sustained mass at large momenta.}  In order to preserve mass for large times, we ``store it'' at large momenta (see \Cref{f.spreading_in_p}), where the condition~\eqref{e.t_0} in \Cref{p.transport} is satisfied by the choice $t_0 = t_e$.   For any $\rho \geq 1$ and $u\in \S^2$,  let
\be
	u_\rho
		= \rho u,
\ee
and the radius
\be\label{e.c101702}
	\bar r_p = \frac{\theta^2 \rho}{\langle \frac{t_e}{r_x}\rangle}.
\ee
To satisfy the hypotheses of \Cref{p.transport}, $r_p$ must be large enough, depending on $\eps$. In light of \eqref{e.c101702}, this means our $\rho$ must be large enough.  As such, let $\rho_{\min}\geq 1$ be such that,  if $\rho\geq \rho_{\min}$, then we may apply \Cref{p.transport} starting from the set
\be
    B_{\theta r_x}\times B_{\bar r_p}(u_{\rho_{\min}})
\ee
in phase space and on the time interval $[s, t_e]$ for any $s \ll t_e$.
Unpacking the hypotheses of \Cref{p.transport}, we see that
\be\label{e.rho_min}
    \frac{\langle \frac{t_e}{r_x}\rangle^2\bar A(u_{\rho_{\min}})}{\theta^2 \rho_{\min}^2}
	+ 
	\frac{\langle \frac{t_e}{r_x}\rangle\bar B(u_{\rho_{\min}})}{\theta \rho_{\min}}
	=
    \frac{\bar A(u_{\rho_{\min}})}{\bar r_p^2}
	+ 
	\frac{\bar B(u_{\rho_{\min}})}{\bar r_p}
    \approx
		\frac{\theta}{t_e}.
\ee  
In the fast decay case, in which $\bar A$ and $\bar B$ are bounded, we see that
\begin{equation}\label{e.rho_min2}
    \rho_{\min}
        \approx \max\left\{1, \max\{t_e, \sqrt{t_e}\}\left\langle\frac{t_e}{r_x}\right\rangle\right\}.
\end{equation}
We note that the second smallness condition in~\eqref{e.integral smallness condition} is satisfied because:
\begin{equation}\label{e.c082801}
    \frac{\bar r_p}{\theta r_x} \int_s^{t_e} \left\|D \frac{p}{\pp} \right\|_{L^\infty(B_{\bar r_p}(u_\rho))} dt
    \approx \frac{\theta^2 \rho }{\langle \frac{t_e}{r_x} \rangle \theta r_x} \int_s^{t_e} \frac{1}{\rho}
    \leq \theta.
\end{equation}
Here, we chose $\theta$ small enough so that, by \eqref{e.c101702}, one has $|p| \approx \rho$ for all $p\in B_{\bar r_p}(u_\rho)$, which in turn implies $\|D (p/\pp)\|_{L^\infty(B_{\bar r_p}(u_\rho))} \approx 1/\rho$. Since $r_x < 1$ by assumption, we can make this choice of $\theta$ independently of $r_x$ and $\rho$.

Now, for any $\rho \geq \rho_{\min}$, we apply \Cref{p.transport} at momentum $u_\rho$ with spatial radius $\theta r_x$ and momentum radius $\bar r_p$ on the time interval $[s,t_e]$.   
We then obtain, for any $s$ satisfying~\eqref{e.t_0_1} and~\eqref{e.t_p} for $p = u_\rho$ (so that steps one and two can be applied) and any $t \in (s,t_e]$, we have
\be
	\begin{split}
	f(t)
		&\gtrsim
			 \delta\,
			 \mu_{\step{2}}(s,u_\rho)\,
			\1_{B_{\theta r_x}(x_{s,t}(u_\rho))\times B_{\theta\bar r_p}(u_\rho)}.
	\end{split}
\ee
Here we introduced the notation $x_{s,t}$, where we included the ``$s$'' in order to emphasize the starting time (cf.~\eqref{e.x_t}).

\medskip
\noindent
{\bf \# Interlude: setting notation.}
At this point, we separate our proof into three cases; near the edge of the light cone, near the edge of the light cone with ``good'' alignment, and the interior of the light cone.    To this end, let us set some notation. 
Let
\be
	q_e
		= \rho_e \frac{x_e}{|x_e|}
	\quad\text{ and }\quad
	\rho_e
		= \frac{|x_e|}{\sqrt{t_e^2 - |x_e|^2}}
\ee
(cf.~\eqref{e.rho_x}). These are the momentum and its magnitude, respectively, that bring mass to $x_e$ from the origin.  We also denote the speed necessary to move from the center of the initial support to the endpoint $x_e$ over time $t_e$:
\be \label{e.ee}
	\eps_e
        := \eps_{t_e,x_e}
        = 1 - \frac{|x_e|}{t_e}.
\ee
We continue the proof with the radius $\bar r_p$ defined in~\eqref{e.c101702} with $\rho=\rho_e$.

\medskip
\noindent
{\bf \# Step four: general estimate for mass at the edges of vacuum.} 
The case we consider here is that $\eps_e$ satisfies a smallness condition~\eqref{e.constraint1}-\eqref{e.constraint2}.  In order to state it, we begin by defining some additional notation.

 While the ``correct'' quantities are those defined in step three, we require some wiggle room.  We define the modified quantities 
\be\label{e.tilde_quantities}
		\tilde \rho_e = \frac{1}{\eps_e},
		\qquad
		\tilde q_e = \tilde \rho_e \frac{x_e}{|x_e|},
		\qquad\text{and}\qquad
		\tilde t_e = |x_e| \sqrt{ 1 + \eps_e^2}.
\ee
We make several observations.  First, by construction,
\be\label{e.c101701}
	\rel{\tilde q_e} \tilde t_e = x_e.
\ee
This encodes the idea that we can move mass at momentum $\tilde q_e \approx q_e$ from the origin to $x_e$ over time $\tilde t_e$.  Second,
\be
	\tilde t_e
	= t_e\left(1 - \eps_e\right) \sqrt{1 + \eps_e^2}
	\sim t_e \left(1 - \eps_e\right) \left(1 + \frac{\eps_e^2}{2}\right)
	\sim t_e (1-\eps_e).
\ee
Here we are using $\sim$ to denote the asymptotic value as $\eps_e \to 0$ up to first approximation in $\eps_e$ (in contrast to $\approx$; see \Cref{ss.notation}).

Finally, we point out that, by~\eqref{e.rho_x},
\be\label{e.r_x squared point}
	\tilde \rho_e \approx \rho_e^2.
\ee
This choice, although seemingly not optimal, saves us a factor of $r_x$ in the hypotheses in \Cref{p.lower}.  Indeed, without it, we would have, ignoring time factors, $\eps_e \ll r_x^2$. This can be seen by plugging the choice $\tilde \rho_e = \rho_e$ into the restriction $\tilde \rho_e \geq \rho_{\min}$ with~\eqref{e.rho_min}.  Compare this with the computation of the constraint starting at~\eqref{e.constraint2} with the choice $\tilde \rho_e \approx \rho_e^2$.  This is important because the restriction $\eps_e \ll r_x^2$ causes irreparable issues in the proof of \Cref{t.lower}; see the discussion below~\eqref{e.c102602}.

%

We can now state a smallness condition to utilize steps one through three throughout our argument; that is, both at small times $\approx 0$ and large times $\approx t_e$.  First, for steps one and two applied on a time interval of size $\approx \eps_e t_e$, we require that
\be\label{e.constraint1}
	t_e \eps_e
	\leq \theta
		\min\left\{
			t_e,
			\frac{r_p^2}{\bar A(p_0)},
			\frac{r_p}{\bar B(p_0)},
			r_x,
            \frac{r_p^2}{\bar A(u_{\rho_e})}
		\right\}.
\ee
(Recall that $r_x, r_p < 1$.)
In the fast decay case $f \in L^1_{2+}\cap L^\infty_1$, this becomes
\be\label{e.fast_constraint1}
	t_e \eps_e
	\leq \theta
		\min\left\{
			t_e,
			r_p^2,
			r_x
		\right\}.
\ee

In order to use step three on an interval of size $\approx t_e$, we require~\eqref{e.rho_min} to hold.  We do not simplify that constraint further in general.  In the fast decay case $f \in L^1_{2+}\cap L^\infty_1$, however, recalling~\eqref{e.rho_min2},~\eqref{e.rho_min} becomes,
\begin{equation}\label{e.constraint2}
	\frac{1}{\eps_e}
    \approx \tilde \rho_e
    \geq \rho_{\min}
    \approx \max\left\{1,\max\{t_e, \sqrt{t_e}\} \left\langle\frac{t_e}{r_x}\right\rangle\right\}.
\end{equation}
Recalling that $\eps_e \leq \theta$ by~\eqref{e.fast_constraint1}, this yields the additional requirement that
\begin{equation}\label{e.fast_constraint2}
    t_e \eps_e
    \leq \frac{\theta}{\max\{1, t_e^{-\sfrac12}\} \langle \sfrac{t_e}{r_x}\rangle}.
\end{equation}

In summary, in the fast decay case $f \in L^1_{2+} \cap L^\infty_1$, we note that~\eqref{e.fast_constraint1} and~\eqref{e.fast_constraint2} become
\be\label{e.fast_decay_constraints12}
	t_e\eps_e
    \leq \theta
    \min\left\{
    	t_e,
        r_p^2,
        r_x,
        \frac{1}{
        \max\{1, t_e^{-\sfrac12}\} \left\langle\frac{t_e}{r_x}\right\rangle}
    \right\}.
\ee
This is simpler to digest. Observe that this is exactly~\eqref{e.c111401} after unpacking the notation.  The general condition is more complicated to write and is omitted; however, it is straightforward to calculate.

In short, the conditions~\eqref{e.constraint1}-\eqref{e.constraint2} say that the endpoint $x_e$ is ``close enough'' to vacuum that one must move to very ``large'' momentum to move from the initial data to $x_e$.  This jump to large momenta comes with a heavy cost, which is where the smallness near vacuum comes from.  Specifically, we find
\be\label{e.c102001}
\begin{split}
    f(t_e(1 - \sfrac{\eps_e} 2))
        &\gtrsim
            \mu_{\step{2}}\left(\delta, r_p, p_0, \tilde q_e, \frac{t_e \eps_e}{2}\right)
            \1_{B_{\theta r_x}(x_e)\times B_{\frac{\bar r_p}{2}}(\tilde q_e)}.
\end{split}
\ee
The spatial center of the ball is due to~\eqref{e.c101701}. For notational ease, let us temporarily write
\be\label{e.mu_e}
    \mu_e := \theta\mu_{\step{2}}\left(\delta, r_p, p_0, \tilde q_e, \frac{t_e \eps_e}{2}\right)
\ee
for use below.  Here $\theta$ is small enough that the constant $\mu_e$ bounds the right hand side of~\eqref{e.c102001} from below.

This estimate has the correct spatial endpoint, but not the correct endpoint in momentum.  As such, we must now spread mass in momentum down to $p_e$.  We do so by once again reapplying steps one and two.  
Indeed, we find
\be\label{e.final_lower_bound_generic}
    f(t_e,x_e,p_e)
    \gtrsim \mu_{\step{2}}\left(\mu_e, \frac{\rho_e}{4}, \tilde q_e, p_e,\frac{t_e\eps_e}{2}\right).
\ee
The conditions to reapply steps one and two in order to obtain~\eqref{e.final_lower_bound_generic}, above, are essentially the same as those from the first application of steps one and two; indeed, the time interval length is the same, the radius in momentum is even larger here than previously, and the spatial radii are comparable.

To conclude, we need only unpack the notation in~\eqref{e.final_lower_bound_generic}.  We begin with $\mu_e$.  Using~\eqref{e.step2}, which implicitly defines $\mu_{\step{2}}$, we find
\be\label{e.mu_step4}
\begin{split}
    \mu_e
    &\approx \mu_{\step{2}}\left(\delta, r_p, p_0, \tilde q_e, \frac{t_e \eps_e}{2}\right)
    \\&
    \gtrsim
        \delta \mu_{\step{1}}\left(\frac{t_e\eps_e}{2}\right)\, \exp\left\{
        - \frac{\ppo^4}{\theta \delta \mu_{\step{1}}\left(\frac{t_e\eps_e}{2}\right) r_p^5} \left(1 + \frac{|\tilde q_e - p_0|^2}{t_e \eps_e}\right)        
        \right\}
\\&
    \gtrsim
        \delta \mu_{\step{1}}\left(\frac{t_e\eps_e}{2}\right)\, \exp\left\{
        - \frac{\ppo^4}{\theta \delta  r_p^5} \left(1 + \frac{|\tilde q_e - p_0|^2}{t_e \eps_e}\right)        
        \right\}.
\end{split}
\ee
In the last step, we used that  $\mu_{\step{1}} \approx 1$.  Recalling~\eqref{e.tilde_quantities} yields
\be\label{e.c101502}
    \mu_e
    \gtrsim \delta \, \exp\left\{
        - \frac{\ppo^4}{\theta \delta  r_p^5} \left(\frac{|p_0|^2}{t_e \eps_e} + \frac{1}{t_e \eps_e^3}\right)        
        \right\}.
\ee
Now we fold this back into~\eqref{e.final_lower_bound_generic}, once again using the implicit definition~\eqref{e.step2} of $\mu_{\step{2}}$ to find
\be
\begin{split}
    \mu_{\step{2}}\left(\mu_e, \frac{\rho_e}{2}, \tilde q_e, p_e, \frac{t_e \eps_e}{2}\right)
    &\gtrsim \mu_e
        \exp\left\{
            - \frac{\langle \tilde q_e\rangle^4}{\theta \mu_e \bar r_p^5}
            \left( 1 + \frac{|\tilde q_e - p_e|^2}{t_e \eps_e}\right)
        \right\}
    \\&
    \gtrsim
        \mu_e
        \exp\left\{
            - \frac{\eps_e \langle t_e\rangle^5}{\theta r_x^5 \mu_e}
            \left( 1 + \frac{|\tilde q_e - p_e|^2}{t_e \eps_e}\right)
        \right\}.
\end{split}
\ee
Here, we again used that $\mu_{\step{1}}\left(\frac{t_e\eps_e}{2},\tilde q_e\right) \approx 1$ and, by~\eqref{e.c101702} and~\eqref{e.tilde_quantities},
\be
    \frac{\langle \tilde q_e\rangle^4}{\bar r_p^5}
    \approx \frac{1}{\eps_e^4} \frac{\eps_e^5 \langle t_e\rangle^5}{r_x^5}
    = \frac{\eps_e \langle t_e\rangle^5}{r_x^5}.
\ee
We rewrite this in a more digestible, if less precise, form.  
Recalling~\eqref{e.tilde_quantities}, we have
\be\label{e.p q_e triangle}
    |p-\tilde q_e|
        \leq |p| + |\tilde q_e|
        \lesssim |p| + \eps_e^{-1}
\ee
for any $p\in \R^3$.  Using this in~\eqref{e.final_lower_bound_generic}, we find
\be
	\begin{split}
		f(t_e,x_e,p_e)
			&\gtrsim
				\delta \exp\left\{- \frac{1}{\theta}\frac{\ppo^4}{\delta r_p^5} \left(\frac{|p_0|^2}{\eps_e t_e} + \frac{1}{\eps_e^3 t_e}\right)\right\}\,
				\\&\qquad
				\times \exp\left\{- \frac{\eps_e \langle t_e\rangle^5}{\theta r_x^5 \delta}
						\exp\left\{\frac{1}{\theta} \frac{\ppo^4}{\delta r_p^5} \left(\frac{|p_0|^2}{\eps_e t_e} + \frac{1}{\eps_e^3 t_e}\right)\right\}
						\left[\frac{|p_e|^2}{\eps_e t_e} + \frac{1}{\eps_e^3 t_e}\right]
					\right\}
			\\&
			\gtrsim \delta \exp\left\{- \frac{\langle t_e\rangle^5}{r_x^5}
						\exp\left\{ \frac{\ppo^4}{\delta \theta r_p^5} \left(\frac{|p_0|^2}{\eps_e t_e} + \frac{1}{\eps_e^3 t_e}\right)\right\}
						\left[\frac{| p_e|^2}{t_e} + \frac{1}{\eps_e^3 t_e}\right]
					\right\}.
	\end{split}
\ee
The last inequality above follows by decreasing $\theta$ if necessary and subsuming the negative exponential into the negative double exponential. 
This completes the proof of \Cref{p.lower}.\eqref{i.fast_decay_l_vacuum}.

\medskip
\noindent
{\bf \#  Step five: mass near the edges of vacuum with ``good'' momenta.}
In the ``fast decay'' regime,  we obtain an improved estimate under the assumption that $|p_e|$ is large and $p_e$ is aligned with $q_e$.  This comes from not having to apply \Cref{p.diffusion} one last time in step four.

Suppose that~\eqref{e.fast_decay_constraints12} holds, and, in addition, we have
\be\label{e.p_e q_e}
	|p_e| \geq \frac{1}{\eps_e}
	\qquad\text{ and }\qquad
	\frac{p_e}{|p_e|} \cdot \frac{x_e}{|x_e|}
		\geq 1 - \frac{\theta \bar r_p^2}{|p_e|^2},
\ee
where $\bar r_p$ is given by~\eqref{e.c101702} with $\rho = |p_e|$. 
In this case we may argue as in step four, although with modified quantities.

We redefine $\tilde q_e$ to be the directionally correct momentum with the same magnitude as $p_e$; that is,
\be\label{e.tilde q_e 2}
	\tilde q_e = |p_e| \frac{x_e}{|x_e|}.
\ee
With this momentum, let us understand the time it takes to arrive at $x_e$.  Indeed, letting
\be
	s_e = \frac{|x_e| \langle p_e\rangle}{|p_e|}
	\qquad\text{ we see that }\qquad
	x_e = \frac{\tilde q_e}{\langle q_e\rangle} s_e.
\ee
We aim to show that $t_e - s_e \approx t_e \eps_e$.  This allows us to use steps one and two out of the box once again; see below.  Observe that, decreasing $\theta$ (allowing us to apply a Taylor approximation), we have, using $|x_e| = t_e(1-\eps_e)$ from \eqref{e.ee},
\be
\begin{split}
	t_e - s_e
		&= t_e \left(1 - \left(1 - \eps_e\right)\left(1 + \frac{1}{|p_e|^2}\right)^{\sfrac12}\right)
		\leq t_e \left(1 - \left(1 - \eps_e\right)\left(1 + \frac{1}{4|p_e|^2}\right)\right)
		\\&
		= t_e \left(- \frac{1}{4|p_e|^2} + \eps_e \left(1 + \frac{1}{4|p_e|^2}\right)\right)
		\leq t_e \eps_e
\end{split}
\ee
A similar lower bound establishes the opposite inequality; that is, $t_e - s_e \approx t_e \eps_e$.  Indeed,
\be
\begin{split}
	t_e - s_e
		&= t_e \left(1 - \left(1 - \eps_e\right)\left(1 + \frac{1}{|p_e|^2}\right)^{\sfrac12}\right)
		\geq t_e \left(1 - \left(1 - \eps_e\right)\left(1 + \frac{1}{|p_e|^2}\right)\right)
		\\&
		= t_e \left(- \frac{1}{|p_e|^2} + \eps_e \left(1 + \frac{1}{|p_e|^2}\right)\right)
		= t_e \left( \eps_e - \frac{1}{|p_e|^2}\left(1 - \eps_e\right)\right)
		\\&
		\geq t_e \eps_e \left(1 - \eps_e(1 - \eps_e) \right)
		\geq \frac{t_e \eps_e}{2},
\end{split}
\ee
where the second-to-last inequality uses the assumption~\eqref{e.p_e q_e} and that $\eps_e  \ll 1$.

We now argue as in step four; however, in~\eqref{e.tilde_quantities}, one simply replaces all $\sfrac{t_e\eps_e}{2}$ terms and with $(t_e - s_e)$.   Indeed, doing so yields
\be\label{e.c061701}
	f(t_e)
		\gtrsim \mu_{\step{2}}\left(\delta, r_p, p_0, \tilde q_e, t_e - s_e\right)
        \1_{B_{\theta r_x}(x_e) \times B_{\frac{\bar r_p}{2}}(\tilde q_e)}
\ee
in place of~\eqref{e.c102001}.  Recall that $\tilde q_e$ was redefined in~\eqref{e.tilde q_e 2}.  One can easily verify that
\be\label{e.p_e tilde q_e}
	|p_e - \tilde q_e|^2
		= 2 |p_e|^2 \left[1 - \frac{p_e}{|p_e|}\cdot \frac{x_e}{|x_e|}\right]
		< 2 \theta \bar r_p^2
		\leq \left(\frac{\bar r_p}{2}\right)^2.
\ee
In the second-to-last step, we used the hypothesis in \Cref{p.lower}.\eqref{i.fast_decay_good_momentum} and the choice $\rho = |p_e|$ in the definition of $\bar r_p$, and in the last step, we decreased $\theta$ if necessary. 
Hence, $(x_e,p_e)$ is in the support of the right hand side of~\eqref{e.c061701}. It follows that
\be
    f(t_e,x_e,p_e)
		\gtrsim \mu_{\step{2}}\left(\delta, r_p, p_0, \tilde q_e, t_e - s_e\right).
\ee
Unpacking the notation, as in~\eqref{e.mu_step4}, 
\be
\begin{split}
	f(t_e,x_e, p_e)
		&\gtrsim  \delta \exp\left\{- \frac{1}{\theta}\frac{\ppo^4}{\delta r_p^5} \frac{|p_0 - \tilde q_e|^2}{\eps_e t_e}\right\}
		\\&
		\gtrsim  \delta \exp\left\{- \frac{1}{\theta}\frac{\ppo^4}{\delta r_p^5} \frac{|p_0 - p_e|^2+|p_e - \tilde q_e|^2}{\eps_e t_e}\right\}
\end{split}
\ee
Using the first equality in~\eqref{e.p_e tilde q_e}, we obtain the desired inequality
\begin{equation}
	f(t_e,x_e,p_e)
		\gtrsim \delta \exp\left\{- \frac{1}{\theta}\frac{\ppo^4}{\delta r_p^5} \left(\frac{|p_0 - p_e|^2}{\eps_e t_e} + \frac{|p_e|^2 \left[1 - \frac{p_e}{|p_e|}\cdot\frac{x_e}{|x_e|}\right]}{\eps_e t_e}\right)\right\}.
\end{equation}
This concludes the proof of \Cref{p.lower}.\eqref{i.fast_decay_good_momentum}.

\medskip
\noindent
{\bf \#  Step six: mass away from vacuum.}
We now investigate what happens when~\eqref{e.constraint1} does not hold.  If $x_e$ is sufficiently far from the initial support at $x_0 = 0$ that $\rho_e \geq \rho_{\min}$, we may simply apply step three and find the desired lower bound at $t=t_e$.  If not, we apply step three twice, first to move mass to momentum $\rho_{\min} x_e/ |x_e|$ that ``overshoots'' $x_e$ then to $-\rho_{\min} x_e/|x_e|$ to ``come back'' to $x_e$.   Recall the definition of $\rho_{\min}$ from~\eqref{e.rho_min}.  Then we apply \Cref{p.diffusion} to spread in momentum space to $p_e$.

In either case, we immediately see that there is a constant $\mu >0$, depending only on $r_x$,  $r_p$, $\delta$, and $t_e$, such that
\be
	f(t_e, x_e, p_e)
		\gtrsim \exp\left\{ - \mu - \mu |p_e|^2\right\}.
\ee
It is clear that, in general, $\mu \to \infty$ as either $t_e\to 0$ or $t_e\to \infty$.

On the other hand, by supplementing this estimate with the lower bound in step one for small times, we see that $f(t_e,x_e,p_e)$ can be bounded from below uniformly for small times if $(x_e,p_e) \in B_{r_x} \times B_{r_p}(p_0)$.  In this case, the lower bound will depend, however, on the smallness of $r_x - |x_e|$ and $r_p - |p_e - p_0|$.  This concludes the proof.
\end{proof}

\section{Upper bounds}
\label{s.upper}

The proof proceeds by analyzing the underlying stochastic process.  We first introduce this, then state a preliminary {\em linear} upper bound as well as an application of it to understanding the coefficients $a^f$ and $b^f$ near the edge of the light cone, and, finally, show how to combine these into \Cref{t.upper}.

\subsection{The stochastic process}
Suppose that $g$ satisfies
\be\label{e.rkfp_upper}
	\begin{cases}
		\Y{p} g
			\leq \Tr(a D^2_p g) + b\cdot \nabla_p g
				\qquad&\text{ in } (0,T)\times \R^{2d},\\
		g = g_{\rm in}
			\qquad &\text{ on } \{0\} \times \R^{2d}.
	\end{cases}
\ee 
Then $g$ can be written in terms of the expectation of a certain stochastic process.  We state this result here; however, we omit the proof as it is essentially the Feynman-Kac theorem. 
\begin{lemma}\label{l.FK}
Suppose that $g$ solves~\eqref{e.rkfp_upper}.  Fix any $t>0$ and $(x,p) \in \R^{2d}$.  Suppose that $a \in C^2([0,t]\times \R^{2d})^{d\times d}$ is symmetric and strictly positive definite, and suppose that $b\in C^1([0,t]\times \R^{2d})^d$.  There is a unique stochastic process $(X_s^{t,x,p}, P_s^{t,x,p})$ satisfying
\be
	\begin{cases}
		d X_s^{t,x,p} = -\rel{P^{t,x,p}_s} ds,
			&\quad X_0^{t,x,p} =x,\\
		d P_s^{t,x,p} = \sigma(t-s,X_s^{t,x,p}, P_s^{t,x,p}) dB_s + b(t-s,X_s^{t,x,p}, P_s^{t,x,p}) ds,
			& \quad P_0^{t,x,p} = p,
	\end{cases}
\ee
where $\sigma(t,x,p)$ is the symmetric matrix such that
\be
	a = \frac{1}{2} \sigma \sigma.
\ee
Moreover, for $g$ satisfying~\eqref{e.rkfp_upper} in the classical sense, we have
\be
	g(t,x,p)
		\leq \E\left[g_{\rm in}\left(X_t^{t,x,p}, P_t^{t,x,p}\right) \right].
\ee
\end{lemma}

When no confusion arises, we often suppress the $(t,x,p)$ superscript in the process $(X, P)$. 
Our estimates are based on analyzing the types of trajectories that processes like $(X_s, P_s)$ can take.  For example, a na\"ive argument could proceed as follows.  The momentum component $P_s$ has to move from magnitude $|p|$ (its position at time $s=0$) to approximately $\rho_{t,x}$ in order to attain a speed large enough for $X_t$ to be in the spatial support of $f_{\rm in}$.  We also require that $P_t$ is in the $p$-support of $f_{\rm in}$, which, in view of~\eqref{e.B_R support}, necessitates $|P_s|$ to move from $\approx \rho_{t,x} \gg 1$ to at most $R$. This trajectory is seen clearly by reversing the arrows in the second plot of \Cref{f.alignment}.
As a result, we see that understanding these large changes in $P$ is central to our arguments.  This makes the following bound the basis for our estimates.
\begin{lemma}
	\label{l.diffusion_bounds}
	Fix any diffusion process
	\be
		dY_s
			= \tilde b(s,Y_s) \ds + \tilde \sigma(s, Y_s) \, dB_s
	\ee
	in $\R^d$, where $\tilde \sigma$ and $\tilde b$ are bounded.  
	For $\theta ,t>0$, it follows that
	\be
		\PP\left( \max_{s\in[0,t]}|Y_s - Y_0| \geq \theta\right)
			\leq 2d\exp\left\{ - \frac{ (\theta - \|\tilde b\|_{L^\infty}t)_+^2}{2 \|\tilde \sigma\|_{L^\infty}^2 t}\right\}.
	\ee
\end{lemma}
The proof of this is somewhat standard, but we include it in \Cref{ss.diffusion_bounds}.

\subsection{The linear upper bound and improved coefficient bounds near vacuum}

We begin by stating a preliminary linear upper bound on $g$.
\begin{lemma}\label{l.basic_upper}
	Suppose that $g$ satisfies~\eqref{e.rkfp_upper} classically with initial data $g_{\rm in}$ satisfying~\eqref{e.vacuum_property} and the additional assumption that
	\be\label{e.c092502}
		g_{\rm in}(x,p)
			\leq \|g_{\rm in}\|_{L^\infty} \1_{B_R}(p)
	\ee
	for some $R>0$.
	Fix $(t,x,p)$ such that $d_x > 0$, where $d_x$ is defined by~\eqref{e.d_x}.  
 If $d_x \in[0,t)$ and $\eps_{t,x} < \theta \min\{1,t^{-2}\}$ for $\theta$ sufficiently small depending on $\|a\|_{L^\infty}$ and $\|b\|_{L^\infty}$, then
    \be
        \frac{g(t,x,p)}{\|g_{\rm in}\|_{L^\infty}}
            \lesssim
            \exp\left\{ - \frac{\left( \frac{|p|}{2} - R - t\|b\|_{L^\infty}\right)_+^2 + \left(\frac{3\rho_{t,x}}{4} - (|p| + t\|b\|_{L^\infty})\right)_+^2}{\|a\|_{L^\infty} t}\right\}.
    \ee
\end{lemma}
We omit its proof because it is a simpler version of the proof of \Cref{t.upper}.\eqref{i.upper_general}.  Indeed, the same computations used there can be applied to obtain \Cref{l.basic_upper}.  One can, roughly, think of the proof of \Cref{t.upper} as applying the proof of \Cref{l.basic_upper} twice, once to obtain the preliminary estimate that we then pass to the coefficients (see \Cref{l.coefficients_near_vacuum}, below) and a second time to obtain the final estimate.

Using this, we obtain a sharper estimate on the behavior of coefficients near vacuum.  This is what provides the double exponential estimate in \Cref{t.upper}.
\begin{lemma}\label{l.coefficients_near_vacuum}
	Under the assumptions of \Cref{t.upper}, there is a constant $C$, depending on $\|a^f\|_{L^\infty}$, $\|b^f\|_{L^\infty}$, and $\|c^f\|_{L^\infty}$, such that
	\be
		|a^f(t,x,p)| \lesssim \langle R + Ct\rangle^6 \exp\left\{Ct - \frac{(\rho_{t,x} - R - Ct)_+^2}{Ct}\right\}
	\ee
	and
	\be
		|b^f(t,x,p)|
			\lesssim \langle R + Ct \rangle^4 \exp\left\{Ct - \frac{(\rho_{t,x} - R - Ct)_+^2}{Ct}\right\}.
	\ee
In particular, if
\be\label{e.small_coefficients_condition}
	\eps_{t,x} = 1 - \frac{d_x}{t} \leq \frac{\theta}{(R + t)^2}
\ee
for $\theta>0$ sufficiently small, then
	\be
		|a^f(t,x,p)|, |b^f(t,x,p)|
        \lesssim \exp\left\{ - \frac{1}{Ct \eps_{t,x}}\right\}
			= \exp\left\{ - \frac{1}{C(t - d_x)}\right\}.
	\ee
\end{lemma}
\begin{proof}
Recalling the second bound from \Cref{l.a^f_upper} and using \Cref{l.basic_upper}, we find
\be
	f(t,x,p)
		\lesssim \exp\left\{Ct - \frac{(|p| - \rho_{t,x} - Ct)_+^2 + (\rho_{t,x} - R - Ct)_+^2}{Ct} \right\}.
\ee
It follows that
\be
	\|f(t,x,\cdot)\|_{L^1_s \cap L^3}
		\lesssim \langle \rho_{t,x} + Ct\rangle^{s+3} \exp\left\{Ct - \frac{(\rho_{t,x} - R - Ct)_+^2}{Ct}\right\}.
\ee
The desired bound follows directly from taking $s=3$ in \Cref{l.a^f_upper}.  A similar argument, that we omit, yields the claim for $b^f$.
\end{proof}

\subsection{Establishing the upper bound: the proof of \Cref{t.upper}}

\subsubsection{The generic bound: \Cref{t.upper}.\eqref{i.upper_general}}
\begin{proof}[Proof of \Cref{t.upper}.\eqref{i.upper_general}]
We establish the claim assuming that $c^f_+ = 0$ without loss of generality.  Indeed, one can instead work with
\be
	\tilde f(t,x,p) = \exp\left\{-C\int_0^t \|c^f(s)\|_{L^\infty \cap L^\infty_xL_v^1} ds\right\} f(t,x,p)
\ee
as it satisfies~\eqref{e.rkfp_upper} with coefficients $a^f$ and $b^f$.

Let us now obtain the desired bounds.  For fixed $(t,x,p)$, consider the stochastic representation in \Cref{l.FK}.  An obvious obstruction to applying \Cref{l.FK} is that it requires $a^f$ to be strictly positive definite.  This is, of course, not true here.  The assumption of positivity is a qualitative one, not quantitative.  Hence, there is no issue with simply adding $\delta \Id$ to $a^f$ to verify the assumption, obtaining the desired estimates, and then taking $\delta \to 0$.  This is straightforward, so we omit the details.

We define the stopping times:
\begin{equation}
\begin{split}
	&\tau_1 = \inf\left\{s \in [0,t] : |P_s| \geq \sfrac{3\rho_{t,x}}{4}\right\},
	\\&\tau_2 = \inf\left\{s \in [\tau_1,t] : |P_s| \leq L_{t,x,p}\right\},
	\qquad\text{and}
	\\&
	\tau_3 = \inf\left\{s \in [\tau_2,t]: (X_s,P_s) \in \supp f_{\rm in}\right\},
\end{split}
\end{equation}
where, for compact notation, we let
\be\label{e.Ltxp}
	L_{t,x,p} := \frac{1}{2} \max\left\{|p|, \rho_{t,x}\right\}.
\ee
These are, heuristically, the first time $|P_s|$ becomes large enough to provide a velocity allowing $X_s$ to make it from $x$ to $\supp f_{\rm in}$, the first time it becomes small again, and the moment that the process enters the support of $f_{\rm in}$, respectively.  It follows that
\be
	\{f_{\rm in}(X_t, P_t) \neq 0\} \subset \{ \tau_1, \tau_2, \tau_3 \leq t\}.
\ee
In other words, all three events discussed above must occur.  Thus, we can reduce our estimate to as follows:
\be\label{e.c052801}
	f(t,x,p)
		\leq \E\left[ f_{\rm in}(X_t, P_t)\right]
		\leq \|f_{\rm in}\|_{L^\infty} \PP\left(\tau_1, \tau_2, \tau_3 \leq t\right).
\ee

Fix $N \gg 1$ to be determined.  We decompose the probability in the right hand side of~\eqref{e.c052801} as follows:
\be\label{e.c052802}
\begin{split}
	\PP\left(\tau_1, \tau_2, \tau_3 \leq t\right)
		&= \PP\left( \tau_1 \leq \sfrac{3t}{4}\ ,\ \tau_2 \geq  t - N t \eps_{t,x}\ ,\  \tau_3 \leq t\right)
		\\&\qquad
		+ \PP\left( \tau_1 \leq \sfrac{3t}{4}\ ,\ \tau_2 \leq  t - N t \eps_{t,x}\ ,\  \tau_3 \leq t \right)
		\\&\qquad\qquad
		+ \PP\left( \tau_1 \geq \sfrac{3t}{4}\ ,\ \tau_3 \leq t\right).
\end{split}
\ee
We now bound each term on the right hand side of~\eqref{e.c052802}.

\medskip
\noindent
{\bf \# The first term:} $\PP\left( \tau_1 \leq \sfrac{3t}{4} \ , \ \tau_2 \geq t - N t \eps_{t,x} \ , \  \tau_3 \leq t\right)$.  
If $P_s$ were a Brownian motion, we would proceed by using the independent-increments property.  Since that does not hold for a general diffusion process, we must be more careful. The main idea is to use the Markov property of the process.  To prepare for this, let $\cF_s$ be the filtration for our stochastic process at time $s$ and apply the tower property of conditional expectation:
\begin{equation}\label{e.c060302}
    \begin{split}
		\PP\left(\tau_1 \leq \sfrac{3t}{4}, \tau_2 \geq t - Nt \eps_{t,x}, \tau_3 \leq t\right)
		&= \E\big[ \E\left[ \1\{\tau_1 \leq \sfrac{3t}{4}\}\1\{\tau_2 \geq t - Nt \eps_{t,x}, \tau_3 \leq t\} | \cF_{\tau_1}\right]\big]
		\\&
		= \E\big[\1\{\tau_1 \leq \sfrac{3t}{4}\} \E\left[\1\{\tau_2 \geq t - Nt \eps_{t,x}, \tau_3 \leq t\} | \cF_{\tau_1}\right]\big].
	\end{split}
\end{equation}
We consider how the inner event depends on $\cF_{\tau_1}$.   To do this more effectively, it is helpful to add back in the notation denoting the starting point: 
\be
	P_s = P^{t,x,p}_s,
	\quad
	X_s = X^{t,x,p}_s
	\quad\text{ and }\quad
	\tau_i^{t,x,p}.
\ee
Returning to~\eqref{e.c060302} and using the Markov property, we see that
\be\label{e.c060306}
\begin{split}
	&\E\left[\1\{\tau_2^{t,x,p} \geq t - Nt \eps_{t,x}, \tau_3^{t,x,p} < t\} \ | \ \cF_{\tau_1}\right]
	\\&\qquad
	= \PP\left(\tau_2^{t-\tau_1,X^{t,x,p}_{\tau_1}, P^{t,x,p}_{\tau_1}} \geq t- Nt\eps_{t,x} - \tau_1,\ \tau_3^{t-\tau_1,X^{t,x,p}_{\tau_1}, P^{t,x,p}_{\tau_1}} < t - \tau_1 \ \Big|\ \cF_{\tau_1} \right).
\end{split}
\ee
The equality is essentially encoding that the only information $\cF_{\tau_1}$ yields about the event is the time $\tau_1$ and the starting point $(X_{\tau_1}, P_{\tau_1})$.  Hence, we may ``restart'' the process anew at $(X_{\tau_1}^{t,x,p}, P_{\tau_1}^{t,x,p})$, taking care to appropriately time shift the coefficients (see \Cref{l.FK}).

The event considered in the right hand side of~\eqref{e.c060306} requires the diffusion process to move from magnitude at least $L_{t,x,p}$ at time $s=t - N t \eps_{t,x} - \tau_1$ (this corresponds to $t-Nt\eps_{t,x}$ in the original process) to no more than $R$ at some time in $[t - N t \eps_{t,x} - \tau_1, t- \tau_1]$ (this corresponds to time $[t-Nt\eps_{t,x}, t]$ in the original process).  Thus,
\be\label{e.c060303}
\begin{split}
    &\PP\left(\tau_2^{t-\tau_1,X^{t,x,p}_{\tau_1}, P^{t,x,p}_{\tau_1}} \geq t- Nt\eps_{t,x} - \tau_1,\ \tau_3^{t-\tau_1,X^{t,x,p}_{\tau_1}, P^{t,x,p}_{\tau_1}} < t - \tau_1 \ \Big| \ \cF_{\tau_1} \right)
	\\&\qquad
	\leq \max_{\bar x, \bar p}\PP\left(\max_{s\in[0, N t \eps_{t,x}]} |P^{N t \eps_{t,x}, \bar x, \bar p}_s - \bar p| \geq L_{t,x,p} - R \right).
\end{split}
\ee
Note that the right hand side no longer has any dependence on $\cF_{\tau_1}$.  
Of course, applying \Cref{l.diffusion_bounds} yields, for any $\bar x, \bar p$,
\be\label{e.c052902}
\begin{split}
	&\PP\left(\max_{s \in [0, Nt\eps_{t,x}]} | P^{Nt\eps_{t,x},\bar x, \bar p}_s - \bar p| \geq L_{t,x,p} - R\right)
	\\&\hspace{1in}
	\lesssim \exp\left\{ - \frac{(L_{t,x,p} - R - C N t \eps_{t,x})_+^2}{C t \eps_{t,x}}\right\}
	\lesssim \exp\left\{ - \frac{(L_{t,x,p}-R)_+^2}{C t \eps_{t,x}}\right\}.
\end{split}
\ee
In the last inequality, we used  that $t\eps_{t,x} \ll 1$ by assumption.
This is the desired estimate.

Putting the above together, we have
\be\label{e.c060305}
\begin{split}
	\PP&\left( \tau_1\leq \sfrac{3t}{4}, \tau_2 \geq t- N t\eps_{t,x}, \tau_3 \leq t\right)
	\lesssim \exp\left\{ - \frac{(L_{t,x,p}-R)_+^2}{C t \eps_{t,x}}\right\}
		\PP\left( \tau_1 \leq \frac{3t}{4}\right)
	\\&\qquad
	\leq
	\exp\left\{ - \frac{(L_{t,x,p}-R)_+^2}{C t \eps_{t,x}}\right\}
		\PP\left( \max_{s\in[0,\sfrac{3t}{4}]} |P_s^{t,x,p} - p|\geq \frac{3\rho_{t,x}}{4} - |p|\right).
\end{split}
\ee
Using that $|P_r|/\langle P_r\rangle \leq 1$, that is, that the speed of light is $1$, we find, recalling the notation~\eqref{e.d_x},
\be\label{e.d_X_s}
	d_{X_s}
		= d_{x - \int_0^s \rel{P_r} \, dr}
		\geq d_x - s.
\ee 
We aim to use \Cref{l.coefficients_near_vacuum} to deduce that
\be\label{e.small_coefficients}
\begin{split}
	|a^f(t-s, X_s, P_s)|, |b^f(t-s,X_s,P_s)|
		&
		\lesssim \exp\left\{- \frac{1}{C \left((t-s) - d_{X_s} \right) }\right\}
		\leq \exp\left\{- \frac{1}{C \left(t - d_x\right) }\right\}
		\\&
		= \exp\left\{- \frac{1}{C t \eps_{t,x}}\right\}.
\end{split}
\ee
For~\eqref{e.small_coefficients} to hold, we must check that the assumptions of \Cref{l.coefficients_near_vacuum} are satisfied.  This translates to establishing~\eqref{e.small_coefficients_condition} at $t-s$.  
This is satisfied because, by~\eqref{e.d_X_s} and recalling that $s\in [0,\sfrac{3t}{4}]$,
\be\label{e.c052905}
	1 - \frac{d_{X_s}}{t-s}
		\leq 1 - \frac{d_x - s}{t-s}
		= 1 - \frac{d_x - t}{t-s} - \frac{t-s}{t-s}
		= \frac{t \eps_{t,x}}{t-s}
		< 4 \eps_{t,x}.
\ee
By assumption, $\eps_{t,x} \ll (1+t)^{-2}$, so that~\eqref{e.small_coefficients_condition} is satisfied and the application of \Cref{l.coefficients_near_vacuum} is justified.

With~\eqref{e.small_coefficients} in hand, we can apply \Cref{l.diffusion_bounds} once more to find
\be\label{e.c052903}
\begin{split}
	&\PP\left( \max_{s \in [0, \sfrac{3t}{4}]} |P_s-p| \geq \frac{3\rho_{t,x}}{4}  -|p|\right)
	\\&\quad
	\lesssim \exp\left\{ - \frac{\left(\frac{3 \rho_{t,x}}{4} - |p| - C t \eps_{t,x} e^{-\frac{1}{Ct \eps_{t,x}}}\right)_+^2}{C te^{-\frac{1}{Ct \eps_{t,x}}}} \right\}
	\lesssim \exp\left\{ - \frac{\left(\frac{3\rho_{t,x}}{4} - |p|\right)_+^2}{C t } \exp\left\{\frac{1}{Ct \eps_{t,x}}\right\} \right\}.
\end{split}
\ee
The combination of~\eqref{e.c060305} and~\eqref{e.c052903} with the fact that $L_{t,x,p} \geq \sfrac{|p|}{2}$ yields the claim.  The proof is complete in this case.

\medskip
\noindent
{\bf \# The second term:} $\PP\left( \tau_1  \leq \sfrac{3t}{4}\ , \ \tau_2 \leq t - N t \eps_{t,x} \ , \  \tau_3 \leq t\right)$. 
This proceeds similarly as in the previous case; however, the main difference is that the trajectory of $P$ between $\tau_1$ and $\tau_2$ happens with ``small'' diffusion.   In other words, \Cref{l.coefficients_near_vacuum} applies.

Let us verify this here.  Keeping in mind the time change in \Cref{l.FK}, we must check that 
\be\label{e.c060304}
	1 - \frac{d_{X_s}}{t-s} \leq \frac{\theta}{(R+t-s)^2}
\ee
for all $s\in [\tau_1,\tau_2]$.  Arguing as in~\eqref{e.d_X_s}, we have
\be
	d_{X_s} \geq d_x - s.
\ee
Hence,
\be
\begin{split}
	1 - \frac{d_{X_s}}{t - s}
		&\leq 1 - \frac{d_x - s}{t-s}
		= 1 - \frac{t - t \eps_{t,x} - s}{t-s}
		= \frac{t \eps_{t,x}}{t-s}
		\leq \frac{t \eps_{t,x}}{N t \eps_{t,x}}
		= \frac{1}{N}.
\end{split}
\ee
On the other hand,
\be
	\frac{\theta}{(R + t-s)^2}
		\geq \frac{\theta}{(R + N t \eps_{t,x})^2}
		\gtrsim 1.
\ee
In the last step, we used that, by assumption, $t\eps_{t,x} \ll 1$.  Hence, we can choose $N$ sufficiently large that~\eqref{e.c060304} holds, and, thus, \Cref{l.coefficients_near_vacuum} applies for $s\in [\tau_1,\tau_2]$ in this event.

We may, thus, argue exactly as in the previous step.  Indeed,
\be
\begin{split}
	\PP&\left(\tau_1 \leq \sfrac{3t}{4}, \tau_2 \leq t - Nt\eps_{t,x}, \tau_3 \leq t\right)
	\\&= \E[ \1\{\tau_1 \leq \sfrac{3t}{4}\} \E[\1\{\tau_2 \leq t - N t \eps_{t,x}, \tau_3 \leq t\}| \cF_{\tau_1}]].
\end{split}
\ee
The inner (conditional) expectation requires a trajectory over time $[\tau_1, \tau_2]$ from magnitude $\max\{|p|, \sfrac{3\rho_{t,x}}{4}\}$ to magnitude $L_{t,x,p}$.  The difference of these is, up to a multiplicative constant, comparable to $L_{t,x,p}$.   By \Cref{l.coefficients_near_vacuum}, however, the diffusivity (and drift) of this process is bounded above by $\exp\{-(Ct \eps_{t,x})^{-1}\}$.  Hence, incorporating these ideas into the argument of the previous step, \Cref{l.diffusion_bounds} implies that
\be
\begin{split}
	\E[\1\{\tau_2 \leq t - N t \eps_{t,x}, \tau_3 \leq t\}| \cF_{\tau_1}]
	&\lesssim \exp\left\{ - \frac{\left(L_{t,x,p} - Ct e^{- \frac{1}{Ct \eps_{t,x}}}\right)_+^2}{Ct e^{-\frac{1}{Ct \eps_{t,x}}}}\right\}
	\leq \exp\left\{ - \frac{L_{t,x,p}^2}{Ct e^{-\frac{1}{Ct \eps_{t,x}}}}\right\}.
\end{split}
\ee
In the second inequality, we used the smallness of $t\eps_{t,x}$.

We deduce that
\begin{equation}
	\PP\left( \tau_1\leq \sfrac{3t}{4}, \tau_2 \leq t- N t\eps_{t,x}, \tau_3 \leq t\right)
	\lesssim \exp\left\{ - \frac{L_{t,x,p}^2}{C t e^{-\frac{1}{Ct \eps_{t,x}}}}\right\}
		\PP\left( \tau_1 \leq \frac{3t}{4}\right)
\end{equation}
Notice that this is even stronger than the estimate in~\eqref{e.c060305}.  Hence, the proof is concluded in this case.

\medskip
\noindent
{\bf \# The third term:} $\PP\left( \tau_1 \geq \sfrac{3t}{4} \ , \ \tau_3 \leq t\right)$.   We show that this probability is equal to zero. The main idea is that, if $P_s$ has not made it to magnitude $\rho_{t,x}$ by time $\sfrac{3t}{4}$, then $X_s$ is too far behind to make it to the support of the initial data by time $t$, regardless of the momentum on $[\sfrac{3t}{4}, t]$.

Fix $\delta>0$ sufficiently small to be chosen.  Since $|P_s| \leq \sfrac{3\rho_{t,x}}{4}$ for all $s \leq \sfrac{3t}{4}$, then, by a Taylor expansion,
\be
	\left|\rel{P_s}\right|
		= \frac{1}{\sqrt{1 + \frac{1}{|P_s|^2}}}
		\leq \frac{1}{\sqrt{1 + \frac{16}{9 \rho_{t,x}^2}}}
		\leq \frac{1}{\sqrt{1 + \frac{32(1-\delta)\eps_{t,x}}{9}}}.
\ee
Here we used that $\rho_{t,x} \leq \sfrac{1}{\sqrt{2(1-\delta)\eps_{t,x}}}$ if $\eps_{t,x} \ll 1$; recall~\eqref{e.rho_x}.  By a Taylor expansion, 
\be
	\frac{1}{\sqrt{1 + \frac{32(1-\delta)\eps_{t,x}}{9}}}
		\leq 1 - \frac{16(1-\delta)^2\eps_{t,x}}{9}.
\ee
Hence,
\be
	\left|\rel{P_s}\right|
		\leq 1 -  \frac{16(1-\delta)^2 \eps_{t,x}}{9}.
\ee
We find that
\be
\begin{split}
	\left| \int_0^t \rel{P_s} \, ds\right|
		&\leq \left| \int_0^{\frac{3t}{4}} \rel{P_s} \, ds\right| + \left| \int_\frac{3t}{4}^t \rel{P_s} \, ds\right|
		\\&
		< \frac{3t}{4}\left(1 - \frac{16 (1-\delta)^2\eps_{t,x}}{9}\right) + \frac{t}{4}
		= t - \frac{4(1-\delta)^2}{3}t \eps_{t,x}
		< t - t\eps_{t,x}.
\end{split}
\ee
where the last inequality holds by choosing $\delta < 1 - \sqrt{\sfrac34}$.  Hence,
\be
	d_{X_t}
		> d_x - \left(t -  t \eps_{t,x}\right)
		= \left( t- t\eps_{t,x}\right) - \left(t -  t \eps_{t,x}\right)
		> 0.
\ee
In other words, $\tau_3 > t$.  This implies that
\be
    \PP\left( \tau_1 > \sfrac{3t}{4}\ ,\ \tau_3 \leq t\right) = 0.
\ee
Thus, the proof is complete in this step, which is the last one.  Hence, we have established \Cref{t.upper}.\eqref{i.upper_general}.
\end{proof}

\subsubsection{The bound involving orientation: proof of \Cref{t.upper}.\eqref{i.upper_orientation}}

In order to use orientation, we have to first understand how to modify the above argument to take into account direction.  To this end, we first discretize $\cV_t(x,f_{\rm in})$.  Observe that
\be
	\cV_t(x, f_{\rm in})
		\subset \bar B_1 \setminus B_{1-\eps_{t,x}}.
\ee
Using this, one can choose
\be\label{e.c092705}
	N_{t,x} \lesssim \eps_{t,x}^{-1}
\ee
elements $v_1,\dots, v_{N_{t,x}}$ of $B_1 \setminus B_{1-\eps_{t,x}}$ such that
\be\label{e.c092501}
	\cV_t(x, f_{\rm in})
		\subset \bigcup_{i=1}^{N_{t,x}} B_{\frac{\sqrt{\eps_{t,x}}}{100}} (v_i).
\ee
The main idea is to project $P_s$ onto the $v_i$.
To this end, notice that
\be
	\frac{f(t,x,p)}{\|f_{\rm in}\|_{L^\infty}}
		\leq \PP\Big( \frac{1}{t}\int_0^t \rel{P_s} \ds \in\cV_t(x,f_{\rm in}) \Big).
\ee
By~\eqref{e.c092501}, in the case of the event above, there is $i$ such that
\be\label{e.v_i_close}
	\left| \frac{1}{t} \int_0^t \rel{P_s} ds - v_i \right|
		< \frac{\sqrt{\eps_{t,x}}}{100}.
\ee
This informs the following reduction, which says that, plainly, $X_t$ can end up in the non-vacuum region only if there is a time $\tau$ at which $P_\tau$ is aligned with a ``good velocity'' $v_i$ and has sufficient magnitude.

\begin{lemma}\label{l.stopping_times}
Fix $t>0$, $x\in \Vac(f_{\rm in})$, and any $p$.  Suppose that $\eps_{t,x} \leq \theta$ for some $\theta \in (0,1)$ sufficiently small.  
Then
\be
	\begin{split}
		&\left\{X_t \in \Fill(f_{\rm in})\right\}
			\subset \left\{P_\tau\cdot v_i \geq \frac{3\rho_{t,x}}{4} 
				\text{ for some } \tau \in [0,t], i \in\{1,\dots, N_{t,x}\}\right\}.
	\end{split}
\ee
\end{lemma}

The proof of this is contained in \Cref{ss.stopping_times}. 
We are now ready to prove the upper bound on $f$ using orientation.

\begin{proof}[Proof of \Cref{t.upper}.\eqref{i.upper_orientation}]
Recalling the quantity $N_{t,x}$ and the points $v_1, v_2, \dots, v_{N_{t,x}}$ defined above~\eqref{e.c092501}, let
\be
\begin{split}
	&\tau^{(i)}_1 = \inf\Big\{s \in [0,t] : P_s \cdot v_i \geq\frac{3\rho_{t,x}}{4}\Big\},
	\\&
	\tau^{(i)}_2 = \inf\Big\{s \in [\tau^{(i)}_1,t] : P_s \cdot v_i \leq \frac{\rho_{t,x}}{2}\Big\},\qquad\text{and}
	\\&
	\tau^{(i)}_3 = \inf\Big\{s \in [\tau^{(i)}_2,t] : P_s \cdot v_i \leq R\Big\}
\end{split}
\ee
for each $i=1,2,\dots, N_{t,x}$.  
By \Cref{l.stopping_times}, we have
\be\label{e.c092402}
	\begin{split}
		\frac{f(t,x,p)}{\|f_{\rm in}\|_{L^\infty}}
			&\leq \sum_{i=1}^{N_{t,x}} \PP\left( \tau^{(i)}_1, \tau^{(i)}_2, \tau^{(i)}_3 < t\right).
	\end{split}
\ee
Let us define the process, for fixed $i$,
\be
	Y_s^{(i)} = P_s \cdot v_i
		\qquad\text{ for all } s \in [0,t].
\ee
We point out that, by definition of $\cO_t$ and construction of $v_i$,
\be
	Y_0^{(i)} \leq |p| \cO_t(p,x).
\ee
By It\^o's lemma, we have that $Y_t$ is the one dimensional drift-diffusion process satisfying
\be
	dY_s^{(i)} = v_i \cdot b \ds + v_i \cdot \sigma \, dB_s.
\ee
Hence, we have arrived at a one dimensional version of the argument we considered in \Cref{t.upper}.\eqref{i.upper_general}.  In other words, arguing exactly as in that proof yields
\be
\begin{split}
	\PP\left( \tau^{(i)}_1, \tau^{(i)}_2, \tau^{(i)}_3 < t\right)
		&\lesssim 
			\exp\left\{
                - \frac{1}{C t \eps_{t,x}^2}
				- \frac{\left(\frac{3\rho_{t,x}}{4} - p\cdot v_i\right)_+^2}{C t}
					\exp\left\{\frac{1}{Ct \eps_{t,x}}\right\}
			\right\}
		\\&
		\leq
			\exp\left\{
                - \frac{1}{C t \eps_{t,x}^2}
				- \frac{\left(\frac{3\rho_{t,x}}{4} - |p|\cO_t\right)_+^2}{C t}
					\exp\left\{\frac{1}{Ct \eps_{t,x}}\right\}
			\right\}.
\end{split}
\ee
Putting this together with~\eqref{e.c092402} and recalling~\eqref{e.c092705} 
concludes the proof.
\end{proof}



\section{Ellipticity lower bounds: proof of \Cref{l.a^f_lower}}
\label{ss.a^f_lower}

Before we begin, we remind the reader of the following explicit bounds on $\tau$:
\begin{lemma}\cite[Lemma~3.1]{glasseystrauss}
\label{l.tau_bounds}
    For any $p,q \in \R^3$, we have
\begin{equation}
    \frac{|p-q|^2 + |p\times q|^2}{2 \langle p \rangle \langle q \rangle}
    \leq \tau-2 \leq \frac{|p-q|^2}{2} .    
\end{equation}
\end{lemma}

We now begin the proof of our lower bound on $a^h$.

\begin{figure}
    \begin{tikzpicture}

        \coordinate (E) at (.9333,.35898);
        \coordinate (P) at (.65,.25);
        \def\r{1.5}

        \draw[<->] (-2.5,0) -- (2.5,0);
        \draw[<->] (0,-1.5) -- (0,2);

        \fill[red] (P) circle (.05);
            \node[red,left] at (P) {\scriptsize $\bar p$};
        \draw[red] (P) circle (\r);
            \node[red, left] at ($(P) + {\r}*(-1,.2)$) {\scriptsize $B_r(\bar p)$};


        \coordinate (tP) at ($(P)+ {.6666*\r}*(E)$);
        \fill[blue] (tP) circle (1pt);
            \node[blue,left] at (tP) {\scriptsize $\tilde p$};
        \draw[blue, thick, dotted] (tP) circle ({.3333*\r});
            \node[blue, above right] at ($(P) + 1.4*(E)$) {\scriptsize $B_{\tilde r}(\tilde p)$};
        
    \end{tikzpicture}
    \caption{Here we show why the assumption~\eqref{e.r ll bar p} can be taken without loss of generality by redefining $\bar p$ and $r$ as $\tilde p$ and $\tilde r$. This figure is of momentum space, not phase space or physical space. The large red circle is where the support of $h$ is assumed.  We may restrict to the smaller blue circle with dotted boundary, where the relationship $\tilde r \leq \sfrac{|\tilde p|}{2}$ holds.}
    \label{f.r and bar p}
\end{figure}
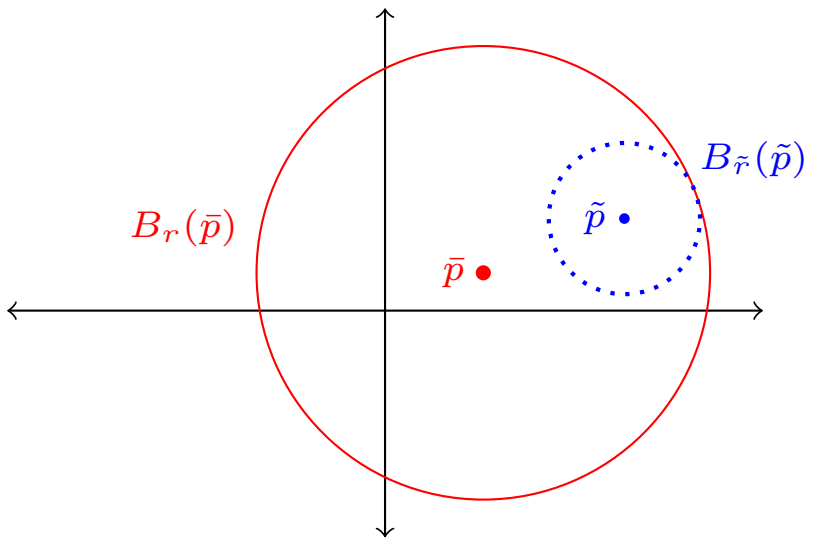

\begin{proof}[Proof of \Cref{l.a^f_lower}]
We begin with a few notational changes and reductions.  Let us reset the notation $p_0$ to be $\bar p$.  This allows us to avoid notational clashes when we use subscripts to denote coordinates. Since the estimate is linear in $h$, we may take $\delta = 1$. Moreover, we may assume that
\begin{equation}\label{e.r ll bar p}
    r \leq \frac{|\bar p|}{2}.
\end{equation}
Indeed, suppose that $r \geq \sfrac{|\bar p|}{2}$. Let $e = \sfrac{\bar p}{|\bar p|}$ if $\bar p \neq 0$ or, if $\bar p = 0$, let $e$ be any unit vector.  Then we may replace $\bar p$ and $r$ by
\be
    \tilde p = \bar p + \frac{2r}{3} e
    \qquad\text{and}\qquad
    \tilde r = \frac{r}{3}.
\ee
See \Cref{f.r and bar p} for a figure illustrating this choice. 
It is easy to verify that $\tilde r$ and $\tilde p$ satisfy~\eqref{e.r ll bar p} and that
\be
    h
    \geq \delta \1_{B_r(\bar p)}
    \geq \delta \1_{B_{\tilde r}(\tilde p)}.
\ee
Moreover, the conclusion holds with our new $\tilde r$ and $\tilde p$ since
\begin{equation}
    \frac{\tilde r^5}{\langle \tilde p\rangle^4}
    =
    \frac{\tilde r^5}{\left\langle \bar p + \frac{2r}{3} \right\rangle^4}
    \approx \frac{r^5}{\bpp^4}.
\end{equation}
In the $\approx$, above, we used that $\sfrac{|\bar p|}{2} \leq r \leq C \langle \bar p\rangle$, where $C$ came from the hypothesis of \Cref{l.a^f_lower}. Thus, if the result holds assuming~\eqref{e.r ll bar p},
then it will also hold under the weaker assumption that $r \leq C \langle \bar p \rangle$ (at the cost of a different constant).

Let us point out that
\begin{equation}
    \label{e.bpp_qq comparable}
    \frac{1}{2} \bpp \leq \qq \leq \frac{3}{2} \bpp
    \qquad\text{ for any } q \in B_r(\bar p).
\end{equation}
due to~\eqref{e.r ll bar p}.
We now begin the proof in earnest.

From~\cite[Proof of Lemma 7]{strain2019relativistic}, the matrix $S^{ij}(p,q)$ has eigenvalues
\begin{equation}\label{e.lambdas}
    \lambda_1 = 0,
    \qquad
    \lambda_2 = |\langle q \rangle p - \langle p \rangle q|^2 - |p \times q|^2 = \tau(\tau-2),
    \qquad\text{ and }\qquad
    \lambda_3 = |\langle q \rangle p - \langle p \rangle q|^2
\end{equation}
with corresponding orthonormal eigenvectors
\begin{equation}\label{e.eigenvectors}
    \hat{v}_1 = \frac{\langle q \rangle p - \langle p \rangle q}{|\langle q \rangle p - \langle p \rangle q |},
    \qquad
    \hat{v}_2 = \frac{p\times q}{|p \times q|},
    \qquad\text{ and }\qquad
    \hat{v}_3 = \hat{v}_1 \times \hat{v}_2.
\end{equation}
We note that $\hat v_i$ depends on $p$ and $q$ but that we suppress this dependence notationally. 
Technically, when $p$ and $q$ are parallel, $\lambda_2 = \lambda_3$ and we have a two-dimensional eigenspace given by $\hat{v}_1^\perp$. This is a measure zero set and plays no role in our analysis. Observe that
\begin{equation}\label{e.lambda ordering}
    \lambda_1 \leq \lambda_2 \leq \lambda_3.
\end{equation}
The first inequality uses the straightforward observation that $\tau \geq 2$; see \Cref{l.tau_bounds}.

For any fixed $p\in \R^3$ and unit vector $\xi \in \S^2$, the lower bound for $h(q)$ implies
\begin{equation}\label{e.xi ah xi}
\begin{split}
    \xi \cdot a^h \xi
    &\geq \int_{B_r(\bar{p})} \Lambda(p,q) \left( \lambda_2 (\hat{v}_2 \cdot \xi)^2 + \lambda_3 (\hat{v}_3 \cdot \xi)^2 \right) \dd q 
    \\&
    \geq
    \int_{B_r(\bar{p})} \Lambda(p,q) \tau (\tau-2) \left( (\hat{v}_2 \cdot \xi)^2 + (\hat{v}_3 \cdot \xi)^2 \right) \dd q 
    \\&
    = \int_{B_r(\bar{p})} \frac{(\tau-1)^2}{\langle p \rangle \langle q \rangle \sqrt{\tau(\tau-2)}} \left( 1 - (\hat{v}_1 \cdot \xi)^2 \right) \dd q .
\end{split}
\end{equation}
In the first two lines above, we have used~\eqref{e.lambdas} and~\eqref{e.lambda ordering}.  In the last line, we used that, for any orthonormal basis and unit vector $\xi$,
\begin{equation}
    \sum (\hat{v}_i \cdot \xi)^2
        = |\xi|^2
        = 1 .
\end{equation}
As a result of~\eqref{e.xi ah xi}, to conclude a lower bound for the diffusion matrix, we must find a nontrivial subset of $q\in B_r(\bar p)$ on which the inner product of the unit vectors $(\hat{v}_1(p,q) \cdot \xi)^2$ separates away from $1$.  On this set, we also require an understanding of the behavior of $\tau$.  We begin with the former.

\begin{figure}
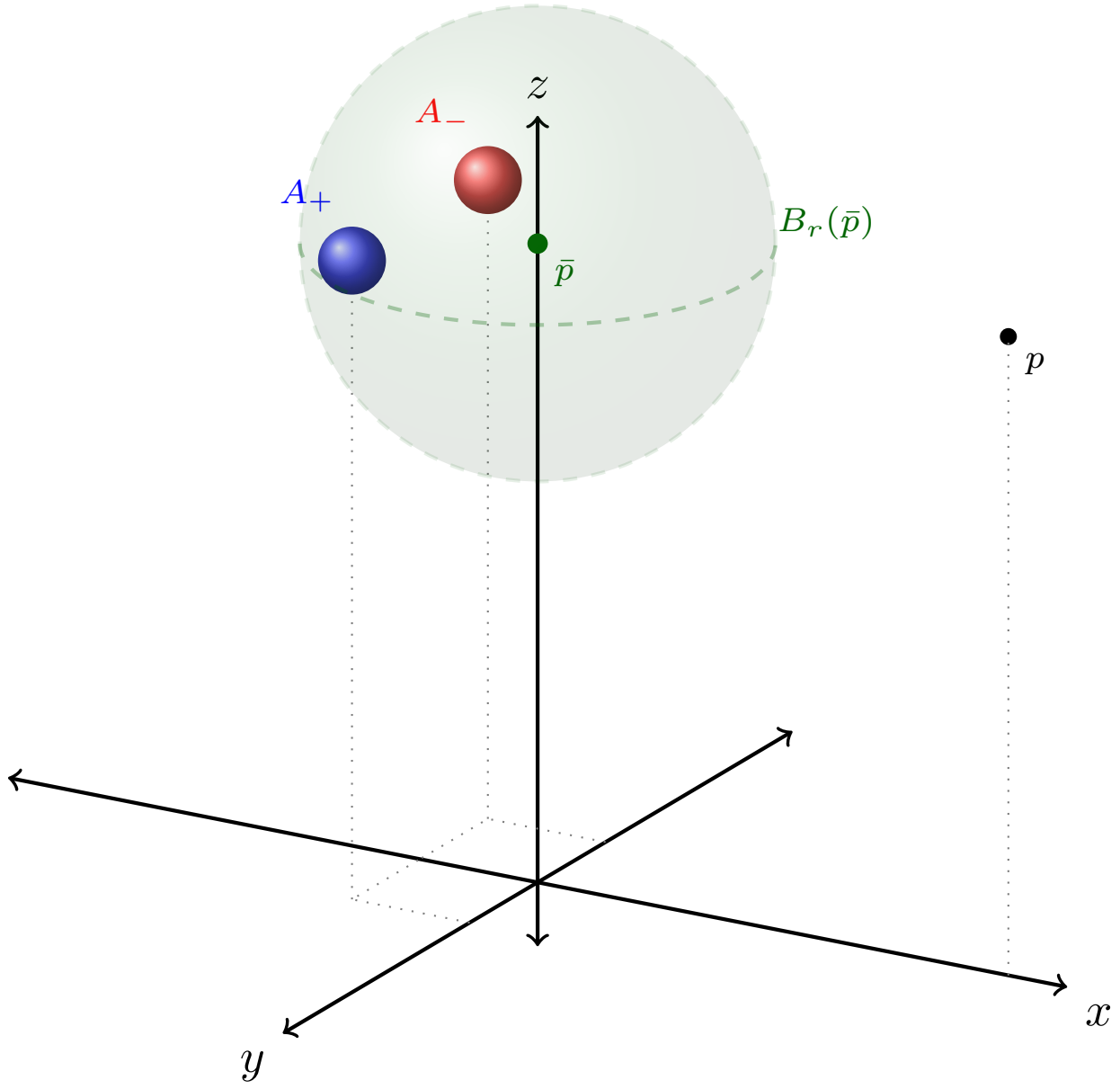

    \Aplusminus
    \caption{A depiction of $\bar p$, $p$, $A_\pm$, and $B_r(\bar p)$.}
    \label{f.Aplusminus}
\end{figure}

Up to rotation, we may assume that
\be
    \bar p = (0,0,|\bar p|)
    \qquad\text{and}\qquad
    p = (p_1, 0, p_3)
\ee
where $p_1\geq 0$.  We define our candidate ``good'' subsets
\be
    \begin{split}
        A_+ = B_{\frac{r}{10}}(q_+)
        \qquad\text{and}\qquad
        A_- = B_{\frac{r}{10}}(q_-),
    \end{split}
\ee
where we let
\be
    q_+
    = \left(-\frac{9r}{10\sqrt 2}, \frac{9r}{10\sqrt 2},|\bar{p}|\right)
    \qquad\text{and}\qquad
    q_-
    = \left(-\frac{9r}{10\sqrt 2}, -\frac{9r}{10\sqrt 2},|\bar{p}|\right).
\ee
Observe that, crucially,
\be\label{e.A_pm subset}
    A_\pm \subset B_r(\bar p)
    \qquad\text{ and, for all } q \in A_\pm,
    \qquad q_1 \leq -\frac{7}{10\sqrt{2}}r ,~ |q_2| \geq \frac{7}{10\sqrt{2}}r.
\ee
The sets $A_\pm$ are on opposite sides of the $xz$-plane (which contains both $\bar{p}$ and $p$) and behind the $yz$-plane (in the half-space \emph{not}
containing $p$). 
See \Cref{f.Aplusminus} for an illustration of all of these facts.

We may assume that $\xi_1 \geq 0$.  If not, we may consider $-\xi$, which does not change the value of $\xi \cdot a^h \xi$. We further assume that $\xi_2 \geq 0$.  If not, the proof follows similarly, but with $q_-$ and $A_-$ used in place of $q_+$ and $A_+$. We claim that the following bound holds:
\begin{equation}\label{e.v_1 not too big}
    \frac{r^2}{\bpp^2}
    \leq 40\left( 1 - \left(\hat v_1(p,q)\cdot\xi\right)^2 \right)
    \qquad\text{ for all } q \in A_+.
\end{equation}
The first step to establishing~\eqref{e.v_1 not too big} is to observe that, for $q \in A_+$ and any $t\in \R$,
\begin{equation}\label{e.line distance}
    \frac{r}{\bpp}
    \leq \frac{30}{7\sqrt{2}} \left| \rel{p} + t \xi - \rel{q}\right|.
\end{equation}
Indeed, if $t \geq 0$, then 
since $p_1, \xi_1 \geq 0$ and (by~\eqref{e.A_pm subset}) $q_1 \leq \sfrac{-7r}{10\sqrt{2}}$, we have
\[
\left| \frac p {\pp} + t\xi - \frac q \qq\right| \geq \left|\frac{p_1} \pp + t\xi_1 - \frac {q_1} \qq \right| \geq \frac{7}{10\sqrt{2}} \frac {r} {\qq} \geq \frac{7 \sqrt{2}}{30} \frac r {\langle \bar p \rangle}, 
\]
 thanks to~\eqref{e.bpp_qq comparable}.  On the other hand, if $t \leq 0$, then one uses $p_2 = 0$, $\xi_2\geq 0$, and $q_2 \geq \sfrac{7r}{10\sqrt{2}}$, and the proof follows similarly.  Hence,~\eqref{e.line distance} holds.

With~\eqref{e.line distance} in hand, we conclude as follows:
\begin{equation}
\begin{split}
    \frac{r^2}{\bpp^2}
    &\leq 10 ~\min_{t\in\R}\left|\rel{p} + t \xi - \rel{q}\right|^2 \\
    &= 10\left|\rel{p}- \rel{q}\right|^2 - 10\left(\left(\rel{p}- \rel{q}\right)\cdot \xi\right)^2
    \\&
    = 10\left|\rel{p}- \rel{q}\right|^2\left( 1 - (\hat v_1(p,q)\cdot \xi)^2\right) \\
    &\leq 40 \left( 1 - (\hat v_1(p,q)\cdot \xi)^2\right),
\end{split}
\end{equation}
where we used $|\xi| = 1$ in the second line, and the definition \eqref{e.eigenvectors} of $\hat v_1$ in the third line.
Hence,~\eqref{e.v_1 not too big} holds as claimed.

Having established~\eqref{e.v_1 not too big}, we invoke~\eqref{e.A_pm subset} and~\eqref{e.xi ah xi} to obtain
\begin{equation}\label{e.xi ah xi2}
    \xi \cdot a^h \xi
    \geq \frac{1}{40} \int_{A_+} \frac{(\tau-1)^2}{\pp \qq \sqrt{\tau (\tau-2)}} \frac{r^2}{\bpp^2} \dd q.
\end{equation}
We consider four cases.


\medskip
\noindent
{\bf \#Case one:  $10 \pp \leq \bpp$.} In this case, $|\bar{p}| \geq |\bar{p}-q|+|q-p|+|p|$, from which we deduce that $|p-q| \geq \sfrac{|\bar{p}|}{2}-\sfrac{\bpp}{10}$. Since we also have $\bpp \geq 10$, which implies $|\bar{p}| \geq \sfrac{9\bpp}{10}$, we get
\begin{equation}
    |p-q| \geq \frac{9}{20}\bpp - \frac{1}{10}\bpp \geq \frac{7}{2}\pp.
\end{equation}
From \Cref{l.tau_bounds}, we then find
\begin{equation}
    \tau
    \geq \frac{|p-q|^2}{2 \pp \qq}
    \geq \frac{49 \pp^2}{8 \pp \qq}
    \geq 8 \frac{\pp}{\bpp}.
\end{equation}
Here, we remark that for every $\tau \geq 2$,
\begin{equation}\label{e.tau lower bound}
    \frac{(\tau-1)^2}{\sqrt{\tau(\tau-2)}}
    \geq \tau.
\end{equation}
Folding this into~\eqref{e.xi ah xi2} yields
\begin{equation}
    \xi \cdot a^h\xi
    \geq \frac{8}{40} \int_{A_+} \frac{1}{\pp \qq} \frac{\pp}{\bpp} \frac{r^2}{\bpp^2} \dd q
    \geq \frac{2}{15}\int_{A_+} \frac{r^2}{\bpp^4} \dd q
    \geq \frac{\pi}{6000} \frac{r^5}{\bpp^4}.
\end{equation}
Note that we again used~\eqref{e.bpp_qq comparable} here.
This is exactly the desired estimate.

\medskip
\noindent
{\bf \#Case two:  $10 \bpp \leq \pp$.} In this case, $|p-q| \geq |p|-|q| \geq \sfrac{9 \pp}{10} - \sfrac{3 \bpp}{2} \geq \sfrac{3\pp}{4}$. From \Cref{l.tau_bounds}, we find
\begin{equation}
    \tau
    \geq \frac{|p-q|^2}{2 \pp \qq}
    \geq \frac{9 \pp^2}{32 \pp \qq}
    \geq \frac{3 \pp}{16 \bpp}.
\end{equation}
Again, combining this with~\eqref{e.xi ah xi2} and~\eqref{e.tau lower bound} yields
\begin{equation}
    \xi \cdot a^h\xi
    \geq \frac{3}{640} \int_{A_+} \frac{1}{\pp \qq} \frac{\pp}{\bpp} \frac{r^2}{\bpp^2} \dd q
    \geq \frac{1}{320} \int_{A_+} \frac{r^2}{\bpp^4} \dd q
    \geq \frac{\pi}{240000}\frac{r^5}{\bpp^4}.
\end{equation}
Here we also used~\eqref{e.bpp_qq comparable}.
This is exactly the desired bound.

\medskip
\noindent
{\bf \#Case three:  $\sfrac{\pp}{10} < \bpp < 10 \pp$.} This is the simplest of the three estimate. Since $\tau \geq 2$,~\eqref{e.xi ah xi2} and ~\eqref{e.tau lower bound} immediately give
\begin{equation}
    \xi \cdot a^h \xi
    \geq \frac{2}{40} \int_{A_+} \frac{1}{\pp \qq} \frac{r^2}{\bpp^2} \dd q
    \geq \frac{1}{300} \int_{A_+} \frac{r^2}{\bpp^4} \dd q
    \geq \frac{\pi}{225000} \frac{r^5}{\bpp^4}.
\end{equation}
This completes the proof.
\end{proof}

\section{Proof of the general spreading lemmas}
\label{ss.general_mass_spreading}

Here we establish the two general mass spreading lemmas: \Cref{p.diffusion} and \Cref{p.transport}.  These do not use the nonlinear structure.

\subsection{Proving the spreading-by-diffusion estimate \Cref{p.diffusion}}\label{sss.diffusion}

Here we show that mass is spread out in $p$ by the ellipticity of $a^f$.

\begin{proof}[Proof of \Cref{p.diffusion}]
First, we notice that, without loss of generality, we may assume that $g>0$.  Indeed, if not, we let
\be\label{e.c122303}
	g_\theta = g + \theta
\ee
for any $\theta >0$.  Notice that $g_\theta$ also satisfies~\eqref{e.rkfp_lower}.  If we prove the bound~\eqref{e.c073101} for $g_\theta$, then we recover it for $g$ in the limit $\theta\to 0$. We also take $c=0$ without loss of generality; otherwise, one considers simply
\begin{equation}
    \tilde g(t,x,p)
        = \exp\left\{ \int_0^t \|c_-\|_{L^\infty(\cP_s)} \ds\right\} g(t,x,p),
\end{equation}
which is a supersolution of the same PDE but with $c=0$.

The proof is based on constructing a moving subsolution to~\eqref{e.rkfp_lower}.   Let $R: [0,\infty) \to [0,1]$ be a $C^{1,1}$-function that is decreasing and satisfies $R(0) = 1$.  We take $R$ to be $C^2$ except at $s=1$.  Further, we assume that
\be
	R(s) = 0 \quad\text{ for all } s\geq 1,
\ee
and, for all $s \in (\sfrac12,1)$,
\be\label{e.D2R}
	R''(s) \gtrsim 1.
\ee
This yields that $R(|p|)$ is uniformly convex in the radial direction on $\{|p|\geq \sfrac 1 2\}$.  As a result, we have
\begin{equation}\label{e.R_DR}
	R(s)
        \approx (1-s)^2
    \qquad\text{ and }\qquad
    |R'(s)|
    	\approx (1-s)
        \approx \sqrt{R(s)}, \qquad {\color{blue} s > \sfrac 1 2}.
\end{equation} 
It is quite straightforward to construct $R$.  One can, for example, use the square of cosine up to scaling. See \Cref{f.R} for a plot of such a function.  We often abuse notation and simply write
\begin{equation}
    R(z) = R(|z|)
\end{equation}
for vectors $z$ whenever the radial symmetry is unimportant.

\begin{figure}
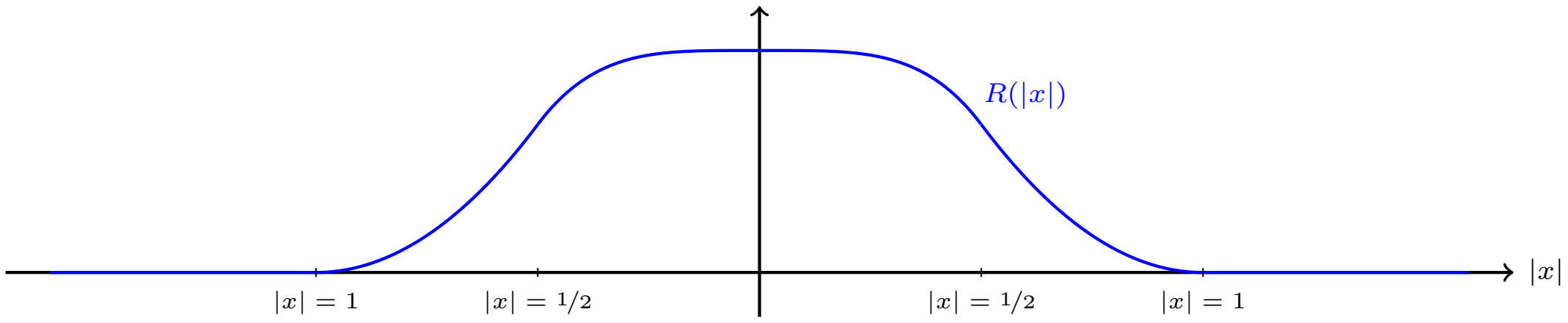

    \Rfigure
    \caption{A plot of the candidate subsolution component $R(|x|)$.}
    \label{f.R}
\end{figure}

Additionally,  in the sequel we choose a nonnegative function $\alpha(t)$ and decreasing functions $\rho_x(t),\rho_p(t)$ such that $\rho_x(0) = r_x$ and $\rho_p(0) = r_p$.  These are chosen so that
\be\label{e.rho_x_rho_p_big}
    \rho_x \geq \frac{r_x}{2}
    \quad\text{ and }\quad
    \rho_p \geq \frac{r_p}{2}
    \qquad\text{ for all } t \in [0,t_0].
\ee
We define
\be
	\underline g(t,x,p)
		= \delta e^{-\int_0^t \alpha(s) ds} R\Big( \frac{y}{\rho_x(t)}\Big) R\Big( \frac{q}{\rho_p(t)}\Big),
\ee
where we are letting $y = x-x_t$ and $q = p-p_t$.  
We claim that, for $t>0$ and $(y, q) \in B_{\rho_x(t)} \times B_{\rho_p(t)}$,
\be\label{e.c071902}
	\Yt{p} \underline g - \Tr(a D^2_p \underline g) - b\cdot \nabla_p \underline g < 0.
\ee
If this inequality is true, a standard comparison principle argument shows that $\underline g \leq g$ for all $t$, from which the conclusion follows.  Indeed, since, by assumption, $g>0$ (recall the discussion around~\eqref{e.c122303}), $\underline g$ cannot cross $g$ except in $B_{\rho_x}\times B_{\rho_p}$, where a first touching point would create a contradiction.  We omit these (standard) details.

Let us now prove~\eqref{e.c071902}.   For simplicity, let us write
\be
	R_x
		= R\Big( \frac{x - x_t}{\rho_x(t)}\Big)
		= R\Big( \frac{y}{\rho_x(t)}\Big)
	\quad\text{ and }\quad
	R_p
		= R\Big( \frac{p-p_t}{\rho_p(t)}\Big)
		= R\Big( \frac{q}{\rho_p(t)}\Big).
\ee
A direct computation, using the formulas for $x_t$ and $p_t$ from \eqref{e.spreading_trajectory},  yields
\be
	\begin{split}
		\frac{1}{\underline g} &\left( \left(\partial_t + \tau(p) \cdot \nabla_x\right) \underline g - \Tr(a D^2_p \underline g) - b\cdot \nabla_p \underline g\right)
			\\&
			=
				- \alpha
				+ \frac{\nabla R_x}{R_x} \cdot \frac{ \tau(p_t + q) - \tau(p_t)}{\rho_x}
				- \frac{y \cdot \nabla R_x}{R_x} \frac{\dot \rho_x}{\rho_x^2}
				\\&\qquad
				- \frac{q\cdot \nabla R_p}{R_p} \frac{\dot \rho_p}{\rho_p^2}
				- \frac{\nabla R_p}{R_p} \cdot \frac{p_{t_0}-p_0}{t_0\rho_p}
				- \frac{1}{\rho_p^2 R_p} \Tr(a D^2 R_p)
				- \frac{b\cdot \nabla R_p}{R_p \rho_p}.
	\end{split}
\ee
By the radial symmetry of $R$, we have
\begin{equation}
    y\cdot \nabla R_x = -|y||\nabla R_x|
    \qquad\text{ and }\qquad
    q\cdot \nabla R_p = -|q||\nabla R_p|.
\end{equation}
From this and the $W^{1,\infty}$ bound on $\tau$, we find
\be\label{e.c051501}
	\begin{split}
		\frac{1}{\underline g} &\left( \left(\partial_t + \tau(p) \cdot \nabla_x\right) \underline g - \Tr(a D^2_p \underline g) - b\cdot \nabla_p \underline g\right)
			\\&
			\leq
				- \alpha
				+ \frac{|\nabla R_x|}{R_x} \frac{\|D\tau\|_{L^\infty}\rho_p}{\rho_x}
				+ \frac{|y| |\nabla R_x|}{R_x} \frac{\dot \rho_x}{\rho_x^2}
				\\&\qquad
				+ \frac{|q| |\nabla R_p|}{R_p} \frac{\dot \rho_p}{\rho_p^2}
				+ \frac{|\nabla R_p|}{\rho_p R_p} \left( \frac{|p_{t_0}-p_0|}{t_0} + \|b\|_{L^\infty}\right)
				- \frac{1}{\rho_p^2 R_p} \Tr(a D^2 R_p).
	\end{split}
\ee
Recall that $\dot\rho_x, \dot \rho_p \leq 0$, so the associated terms have a ``good'' sign.

We first take care of the $R_x$ terms.  Before beginning, we comment on the strategy.  The bad term is the one containing $\|D\tau\|_{L^\infty}$ because $|\nabla R_x|/R_x$ blows up at $|y| = 1$; recall~\eqref{e.R_DR}.  Hence, we must use the term involving a $\dot \rho_x$ to compensate for this as $|y|\to1$.  This is possible because, by our choice of $R_x$, $y\cdot\nabla R_x$ is negative and bounded away from zero as $|y| \to 1$.   On the other hand, when $y$ is near the origin, we instead absorb the bad term into $\alpha$.

We now proceed with the $R_x$ terms.  Let 
\begin{equation}\label{e.R_x choices1}
    \alpha(t) = \alpha_1(t) + \frac{\rho_p}{\rho_x} \|D\tau\|_{L^\infty} \sup_{|z| \leq \sfrac23} \frac{|\nabla R(z)|}{R(z)} ,
\end{equation}
where $\alpha_1$ is a nonnegative function to be chosen.   Also, let
\begin{equation}\label{e.R_x choices2}
	\rho_x(t) = r_x e^{-\mu(t)}
	\qquad\text{ where } \mu(t) = \frac{3r_p}{r_x} \int_0^t\|D\tau\|_{L^\infty}ds.
\end{equation}
Observe that, by the smallness condition~\eqref{e.integral smallness condition}, we have $\rho_x\geq \sfrac{r_x}{2}$ on $[0,t_0]$.

When $|y| \leq \sfrac{2\rho_x}3$, we have
\be
\begin{split}
	- \alpha
		+ \frac{\rho_p}{\rho_x}\frac{|\nabla R_x|}{R_x} \|D\tau\|_{L^\infty}
		+ \frac{|y| |\nabla R_x|}{R_x} \frac{\dot \rho_x}{\rho_x^2}
		&
		\leq - \alpha_1,
\end{split}
\ee
and when $|y| \geq \sfrac{2\rho_x}3$, we have
\be
	\begin{split}
		- \alpha
		+ \frac{\rho_p}{\rho_x}\frac{|\nabla R_x|}{R_x} &\|D\tau\|_{L^\infty}
		  + \frac{|y| |\nabla R_x|}{R_x} \frac{\dot \rho_x}{\rho_x^2}
		=- \alpha
		+ \frac{\rho_p}{\rho_x}\frac{|\nabla R_x|}{R_x} \|D\tau\|_{L^\infty}
		- \frac{|y| |\nabla R_x|}{R_x} \frac{\dot\mu}{\rho_x}
		\\&
		\leq
			- \alpha_1
			- \frac{2}{3\rho_x} \frac{|\nabla R_x|}{R_x}\left(\frac{3\dot\mu |y|}{2} - \frac{3\rho_p}{2}\|D\tau\|_{L^\infty}\right)
        \\&
        \leq 
		- \alpha_1
			- \frac{2}{3\rho_x}\frac{|\nabla R_x|}{R_x}\left(\rho_x \dot \mu - \frac{3\rho_p}{2}\|D\tau\|_{L^\infty}\right)
		\leq - \alpha_1.
	\end{split}
\ee
In the last inequality, we used that $\rho_p$ is decreasing and, hence, is smaller than $r_p$ (note that the exact form of $\rho_p$ has not been chosen yet) while $\rho_x\geq \sfrac{r_x}{2}$ by~\eqref{e.rho_x_rho_p_big}.  
Note that, in both cases, we find $-\alpha_1$ on the right-hand side.

Using the above in~\eqref{e.c051501}, we arrive at the following inequality without the $R_x$ terms:
\be\label{e.c052201}
	\begin{split}
		\frac{1}{\underline g} &\left( \left(\partial_t + \tau(p) \cdot \nabla_x\right) \underline g - \Tr(a D^2_p \underline g) - b\cdot \nabla_p \underline g\right)
			\\&
			\leq
				- \alpha_1
				+ \frac{|q| |\nabla R_p|}{R_p} \frac{\dot \rho_p}{\rho_p^2}
				+ \frac{|\nabla R_p|}{\rho_p R_p} \left( \frac{|p_{t_0}-p_0|}{t_0} + \|b\|_{L^\infty}\right)
				- \frac{1}{\rho_p^2 R_p} \Tr(a D^2 R_p).
	\end{split}
\ee
Several of these terms blow up in the limit $|q|\to \rho_p$.  It is important to keep track of the order of these.  Using~\eqref{e.R_DR}, we see that
\be\label{e.grad R over R}
	\frac{|\nabla R_p|^2}{R_p^2} \approx \frac{1}{R_p}
\ee
in this limit.  This singular behavior pushes us to separate into the small and large $|q|$ regimes.

We begin with the large $|q|$ case because it determines $\rho_p$.  
Suppose that $|q| \geq \sfrac{2\rho_p}{3}$. Let us, for a large constant $C_0$ to be chosen, use Young's inequality in~\eqref{e.c052201} to find
\be\label{e.c102301}
	\begin{split}
		\frac{1}{\underline g} &\left( \left(\partial_t + \tau(p) \cdot \nabla_x\right) \underline g - \Tr(a D^2_p \underline g) - b\cdot \nabla_p \underline g\right)
			\\&
			\leq
				- \alpha_1
				+ \frac{|q| |\nabla R_p|}{R_p} \frac{\dot \rho_p}{\rho_p^2}
				+ \frac{|\nabla R_p|^2}{C_0 \lambda  \rho_p^2 R_p^2}
				+ C_0 \lambda \left( \frac{|p_{t_0}-p_0|}{t_0} + \|b\|_{L^\infty}\right)^2
				- \frac{1}{\rho_p^2 R_p} \Tr(a D^2 R_p).
	\end{split}
\ee
Incorporating the asymptotics~\eqref{e.grad R over R} in the differential inequality~\eqref{e.c102301} yields
\be\label{e.c082701}
	\begin{split}
		\frac{1}{\underline g} &\left( \left(\partial_t + \tau(p) \cdot \nabla_x\right) \underline g - \Tr(a D^2_p \underline g) - b\cdot \nabla_p \underline g\right)
			\\&
			\leq
				- \alpha_1
				+ \frac{1}{C\sqrt{R_p}} \frac{\dot \rho_p}{\rho_p}
				+ \frac{1}{C_0 \lambda  \rho_p^2 R_p}
				+ C_0 \lambda \left( \frac{|p_{t_0}-p_0|}{t_0} + \|b\|_{L^\infty}\right)^2
				- \frac{1}{\rho_p^2 R_p} \Tr(a D^2 R_p).
	\end{split}
\ee
Above, the most problematic term is $\Tr(a D^2 R_p)$.  Here we use the positive definiteness of $a$ with the radial convexity of $R$ in this regime. Recall that 
\begin{equation}
    R_p = R(\sfrac{|q|}{\rho_p(t)}).
\end{equation} 
As a result, we find, letting $z= \sfrac{q}{\rho_p}$, 
\begin{equation}
    \nabla R_p
    = \frac{z}{|z|} R'
    \qquad\text{ and }\qquad
    - D^2 R_p
    = -\frac{z\otimes z}{|z|^2} R''
        - \left(\frac{\Id}{|z|}  -  \frac{z \otimes z}{|z|^3}\right) R'.
\end{equation}
Observe that the first term in $- D^2 R_p$ is nonpositive definite (good sign) while the second is nonnegative definite (bad sign). 
Using the bounds~\eqref{e.ellipticity} on $a$, along with~\eqref{e.D2R} and~\eqref{e.R_DR} and the assumption $|q|>2\rho_p/3$, we deduce that: 
\be
	- \frac{1}{\rho_p^2 R_p} \Tr(a D^2 R_p)
		\leq - \frac{1}{\rho_p^2 R_p} \frac{1}{C\lambda} + \frac{C \|a\|_{L^\infty}|\nabla R_p|}{\rho_p^2R_p}
		\leq - \frac{1}{C\lambda \rho_p^2R_p} + \frac{C \|a\|_{L^\infty}}{\rho_p^2\sqrt R_p}.
\ee
Using this in~\eqref{e.c082701}, we find
\be\label{e.c051502}
	\begin{split}
		\frac{1}{\underline g} \big( (\partial_t + &\tau(p) \cdot \nabla_x) \underline g - \Tr(a D^2_p \underline g) - b\cdot \nabla_p \underline g\big)
			\\&
			\leq
				- \alpha_1 
				+ C_0 \lambda \left( \frac{|p_{t_0}-p_0|}{t_0} + \|b\|_{L^\infty}\right)^2
				+ \frac{1}{\sqrt{R_p}} \left(
					\frac{\dot \rho_p}{C \rho_p} + \frac{C \|a\|_{L^\infty}}{\rho_p^2}
				\right)
			\\&\qquad
            - \frac{1}{ \rho_p^2 R_p}
				\left(
					 \frac{1}{C \lambda }
					 - \frac{1}{C_0\lambda}
				\right).
	\end{split}
\ee
Here it becomes clear that we must choose $C_0 = C$,
\begin{equation}\label{e.choices}
\begin{split}
	&\rho_p^2 = r_p^2 - 2C^2 \int_0^t \|a(s)\|_{L^\infty} ds,
	\qquad\text{ and }\quad
	\alpha_1 = \alpha_2 + C_0\|\lambda\|_{L^\infty} \left( \frac{|p_{t_0} - p_0|}{t_0} + \|b\|_{L^\infty}\right)^2,
\end{split}
\end{equation}
for some $\alpha_2\geq 0$. 
We must also restrict to $t\in [0,t_0]$ with the condition
\be\label{e.t_0 restriction}
	\int_0^{t_0} \|a(s)\|_{L^\infty} ds \leq \frac{r_p^2}{16 C^2},
	\qquad\text{ which implies that } \rho_p \in \Big[ \frac{3r_p}{4}, r_p\Big].
\ee
Then, as desired,
\be
	\frac{1}{\underline g} \left( \left(\partial_t + \tau(p) \cdot \nabla_x\right) \underline g - \Tr(a D^2_p \underline g) - b\cdot \nabla_p \underline g\right)
		\leq -\alpha_2
		\leq 0.
\ee
The proof is complete in this case.

We now consider the case $|q| \leq \sfrac{2\rho_p}{3}$.  In this regime, $R_p$ is bounded below.  We use this, along with the choices~\eqref{e.choices} and~\eqref{e.t_0 restriction}, to transform~\eqref{e.c052201} into
\be
	\begin{split}
		\frac{1}{\underline g} &\left( \left(\partial_t + \tau(p) \cdot \nabla_x\right) \underline g - \Tr(a D^2_p \underline g) - b\cdot \nabla_p \underline g\right)
			\leq
				- \alpha_2
				+ \frac{C}{r_p} \left( \frac{|p_{t_0}-p_0|}{t_0} + \|b\|_{L^\infty}\right)
				+ \frac{C\|a\|_{L^\infty}}{\rho_p^2}.
	\end{split}
\ee
The proof is complete after choosing
\be
	\alpha_2 \approx \frac{1}{r_p}\left(\frac{|p_{t_0}-p_0|}{t_0} + \|b\|_{L^\infty}\right) + \frac{\|a\|_{L^\infty}}{r_p^2}.
\ee
\end{proof}

\subsection{Proving the spreading-by-transport estimate \Cref{p.transport}}\label{sss.transport}

Here we show that we can move by transport without using the ellipticity of $a^f$.

\begin{proof}[Proof of \Cref{p.transport}]
As before, we assume that $c \geq 0$ and ignore it in our computations.  We proceed by constructing a moving subsolution to~\eqref{e.rkfp_lower} as we did in \Cref{p.diffusion}.    Indeed, with the same set-up as before, we let
\be
	\underline g(t,x,p)
		= \delta e^{-\int_0^t \alpha(s) ds}
			R\Big( \frac{y}{\rho_x(t)}\Big)
			R\Big( \frac{q}{\rho_p(t)}\Big),
\ee
where
\be
	y = x - x_t,
	\qquad\text{ and }\qquad
	q = p - p_t {\color{blue} = p- p_0}.
\ee
Moreover,  $\rho_x$ and $\rho_p$ are decreasing functions to be determined that satisfy $\rho_x(0) = r_x$ and $\rho_p(0) = r_p$.  
We note that there is essentially no difference at this stage from our subsolution in \Cref{p.diffusion}.  The difference comes from (i) how we choose $\alpha$, $\rho_x$, and $\rho_p$ below, and (ii) the fact that $p_t = p_0$ for all $t$, whereas $p_t$ varied with time in \Cref{p.diffusion}.

As in the proof of \Cref{p.diffusion}, we may assume $g > 0$. This implies that $\underline g < g$ at time $t=0$.  It therefore suffices to show that, for $(y, q) \in B_{\rho_x}\times B_{\rho_p}$,
\be\label{e.c072901}
	\Y{p}\underline g - \Tr(a D^2_p \underline g) - b\cdot \nabla_p \underline g < 0.
\ee
This reduction was discussed in the proof of \Cref{p.diffusion}.   We omit the details here.

A direct computation yields
\be
	\begin{split}
		\frac{1}{\underline g} &\left( \left(\partial_t + \tau(p) \cdot \nabla_x\right) \underline g - \Tr(a D^2_p \underline g) - b\cdot \nabla_p \underline g\right)
			\\&
			=
				- \alpha
				+ \frac{\nabla R_x}{R_x} \cdot \frac{ \tau(p_t + q) - \tau(p_t)}{\rho_x}
				- \frac{y \cdot \nabla R_x}{R_x} \frac{\dot \rho_x}{\rho_x^2}
				- \frac{q \cdot \nabla R_p}{R_p} \frac{\dot \rho_p}{\rho_p^2}
				\\&\qquad
				- \frac{1}{R_p \rho_p^2} \Tr(a D^2 R_p)
				- \frac{b\cdot \nabla R_p}{R_p \rho_p}.
	\end{split}
\ee
It is possible to handle the $R_x$ cases here exactly as in \Cref{p.diffusion} with the choices~\eqref{e.R_x choices1}-\eqref{e.R_x choices2}.  Thus, 
\be
	\begin{split}
		\frac{1}{\underline g} &\left( \left(\partial_t + \tau(p) \cdot \nabla_x\right) \underline g - \Tr(a D^2_p \underline g) - b\cdot \nabla_p \underline g\right)
			\\&
			\leq
				- \alpha_1
				- \frac{q \cdot \nabla R_p}{R_p} \frac{\dot \rho_p}{\rho_p^2}
				- \frac{1}{R_p \rho_p^2} \Tr(a D^2 R_p)
				- \frac{b\cdot \nabla R_p}{R_p \rho_p}.
	\end{split}
\ee
We again separate into two cases.

Consider first the case where $|q| \geq \sfrac{2\rho_p}3$.  As before, this is the more technical case.  Using the same arguments as used in \Cref{p.diffusion} to derive~\eqref{e.c051502}, we easily find
\be\label{e.c051601}
	\begin{split}
		\frac{1}{\underline g} &\left( \left(\partial_t + \tau(p) \cdot \nabla_x\right) \underline g - \Tr(a D^2_p \underline g) - b\cdot \nabla_p \underline g\right)
			\\&
			\leq
				- \alpha_1 
				+ \frac{C}{\rho_p \sqrt{R_p}} \left( \frac{|q|}{\rho_p}
					\frac{\dot \rho_p}{C}
					+ \frac{\|a\|_{L^\infty}}{\rho_p}
					+ \|b\|_{L^\infty}
				\right).
	\end{split}
\ee
The main difference here compared to~\eqref{e.c051502} is the lack of the $|p_{t_0}-p_0|$ term, which is absent because $q = p-p_0$ is constant in time. While this may seem like a minor change, it is crucial here and worth commenting on.  In \Cref{p.diffusion}, the diffusive term compensates for the bad $|p_{t_0}-p_0|$ term.  Here, we do not have a diffusive term, so we must use the $\dot \rho_p$ term to absorb the positive terms.  One might ask why we could not use the $\dot \rho_p$ term to compensate for the $|p_{t_0}- p_0|$ term in \Cref{p.diffusion}.  If we tried this, our radius would shrink faster than our ball would move, making the support of $\underline g(t)$ a subset of our initial support regardless of $t$. This would be a useless estimate.

We now proceed with the estimate.  When $|q| \geq \sfrac{2\rho_p}{3}$, we require the term in parentheses in~\eqref{e.c051601} to be negative.  To this end, we choose
\begin{equation}\label{e.c051602}
    \dot\rho_p = - \frac{3C}{2} \left( 2\frac{\|a\|_{L^\infty}}{r_p} + \|b\|_{L^\infty}\right).
\end{equation}
In this case, we have
\begin{equation}
    \rho_p = r_p - \int_0^t \frac{3C}{2} \left( 2\frac{\|a\|_{L^\infty}}{r_p} + \|b\|_{L^\infty}\right) ds.
\end{equation}
If we impose the condition on $t_0$ that
\begin{equation}
    \int_0^{t_0} \frac{3C}{2} \left( 2\frac{\|a\|_{L^\infty}}{r_p} + \|b\|_{L^\infty}\right) ds \leq \frac{3r_p}{4},
\end{equation}
then we see that $\rho_p \geq \sfrac{3r_p}{4}$.  Hence, using~\eqref{e.c051602} in~\eqref{e.c051601} yields
\be
	\begin{split}
		\frac{1}{\underline g} &\left( \left(\partial_t + \tau(p) \cdot \nabla_x\right) \underline g - \Tr(a D^2_p \underline g) - b\cdot \nabla_p \underline g\right)
			\\&
			\leq
				- \alpha_1 
				+ \frac{C}{\rho_p \sqrt{R_p}} \left( \frac{|q|}{\rho_p}
					\frac{\dot \rho_p}{C}
					+ \frac{\|a\|_{L^\infty}}{\rho_p}
					+ \|b\|_{L^\infty}
				\right)
			\leq 0.
	\end{split}
\ee
The proof is finished in this case.

We now consider what happens when $|q| \leq \sfrac{2\rho_p}{3}$.  In this case, recalling that $R_p$ is bounded from below and that $\rho_p \approx r_p$, we are finished after choosing
\begin{equation}
    \alpha_1 \approx \frac{\|a\|_{L^\infty}}{r_p^2} + \frac{\|b\|_{L^\infty}}{r_p}.
\end{equation}
The proof is complete.
\end{proof}

\subsection{Diffusion bounds: proof of \Cref{l.diffusion_bounds}}\label{ss.diffusion_bounds}

\begin{proof}[Proof of \Cref{l.diffusion_bounds}]
	The general case follows from the case $t=1$ by scaling.  Hence, we set $t=1$ in this proof.
	We begin by reducing the problem to considering a pure diffusion process.  Indeed, letting
	\be
		Y_t = \tilde Y_t + \int_0^t \tilde b(s,Y_s)\ds,
	\ee
	we have that $\tilde Y_s$ is a martingale and that
	\be
		\PP\left( \max_{0\leq s \leq 1} |Y_s - Y_0| \geq R\right)
			\leq \PP\left( \max_{0\leq s \leq 1} |\tilde Y_s - Y_0| \geq R - \|\tilde b \|_{L^\infty}\right).
	\ee
	Next, we reduce this to considering each dimension one at a time and we remove the absolute value:
	\be\label{e.c090401}
		\PP\left( \max_{0\leq s \leq 1} |\tilde Y_s - Y_0| \geq R - \|\tilde b \|_{L^\infty}\right)
			\leq \sum_{i=1}^d \sum_{j=1}^2 \PP\left( \max_{0\leq s \leq 1} (-1)^j \left(\tilde Y_s^{(i)} - Y_0^{(i)}\right) \geq R - \|\tilde b \|_{L^\infty}\right).
	\ee
    Here, the $(i)$ superscript refers to the $i$th coordinate. 
	For the remainder of the proof, we consider only the case where $R\geq \|\tilde b \|_{L^\infty}$.  The proof is obvious otherwise.
	
	Next, we obtain an exponential moment for $\tilde Y$.  Fix $\lambda \in \R^d$.  Let $Z_s^{(\lambda)} = \exp\{ \lambda \cdot (\tilde Y_s - Y_0)\}$.  Then
	\be\label{e.c083002}
		dZ_s^{(\lambda)}
			= \frac{Z_s^{(\lambda)}}{2} |\tilde \sigma \lambda|^2 \ds
				+ Z_s^{(\lambda)} \lambda \cdot \tilde \sigma \, dB_s.
	\ee
	Thus, for every $t$,
	\be
		\E[Z_t^{(\lambda)}]
			= 1 + \E\Big[ \int_0^t \frac{Z_s^{(\lambda)}}{2} |\tilde \sigma \lambda|^2 \ds\Big]
			\leq 1 + \frac12 |\lambda|^2 \|\tilde \sigma\|_{L^\infty}^2 \int_0^t \E[Z_s^{(\lambda)}] \ds.
	\ee
	Thus, by the integral form of Gr\"onwall's inequality, we deduce that, for any $t\in[0,1]$,
	\be\label{e.c083001}
		\E[Z_t^{(\lambda)}]
			\leq \exp\left\{ \frac{t}{2} |\lambda|^2 \|\tilde \sigma\|_{L^\infty}^2\right\}.
	\ee

    Let us relate this expectation back to a probability related to $Z_s^{(\lambda)}$.  To do this, we note that, in view of~\eqref{e.c083002}, $Z_t$ is a submartingale.  Hence, we may apply Doob's inequality to deduce that
	\be\label{e.c090402}
		\begin{split}
			\PP&\left( \max_{0\leq s \leq 1} Z_s^{(\lambda)} \geq \alpha\right)
				\leq \frac{\E[ Z_1^{(\lambda)}]}{\alpha}
				= \frac{\exp\left\{\frac{1}{2}|\lambda|^2  \|\tilde \sigma\|_{L^\infty}^2\right\}}{\alpha}
		\end{split}
	\ee
	for any $\alpha>0$. 
	
	Fix $\beta>0$ to be chosen.  For any indices $i,j$ as in~\eqref{e.c090401}, let 
	\be
		\lambda_{i,j} = (-1)^j \beta e_i
	\ee
	Applying~\eqref{e.c090402} with $\alpha = \exp\{\beta (R - \|\tilde b \|_{L^\infty})\}$ yields
	\be
		\begin{split}
		\PP\left( \max_{0\leq s \leq 1} (-1)^j \left(\tilde Y_s^{(i)} - Y_0^{(i)}\right) \geq R - \|\tilde b \|_{L^\infty}\right)
			&= \PP\left( \max_{0\leq s \leq 1} \lambda_{i,j} \cdot \left(\tilde Y_s - Y_0\right) \geq \beta(R - \|\tilde b \|_{L^\infty})\right)
			\\&
			= \PP\left( \max_{0\leq s \leq 1} Z_s^{(\lambda_{ij})} \geq \exp\left\{\beta(R - \|\tilde b \|_{L^\infty})\right\}\right)
			\\&
			\leq \exp\left\{ \frac{1}{2} \beta^2 \|\tilde \sigma\|_{L^\infty}^2 - \beta \left( R - \|\tilde b \|_{L^\infty}\right) \right\}.
		\end{split}
	\ee
	Optimizing in $\beta$ with the choice
	\be
		\beta = \frac{R - \|\tilde b\|_{L^\infty}}{\|\tilde \sigma\|_{L^\infty}^2},
	\ee
	we obtain
	\be
		\PP\left( \max_{0\leq s \leq 1} (-1)^j \left(\tilde Y_s^{(i)} - Y_0^{(i)}\right) \geq R - \|\tilde b \|_{L^\infty}\right)
			\leq \exp\left\{- \frac{ (R - \|\tilde b\|_{L^\infty})^2}{2\|\tilde \sigma\|_{L^\infty}^2}\right\}.
	\ee
	Combining this with~\eqref{e.c090401} completes the proof.
\end{proof}

\section{Proof of a stopping times lemma}
\label{ss.stopping_times}

In this section, we prove \Cref{l.stopping_times}, which is used to understand the stopping times in the proof of \Cref{t.upper}.

\begin{proof}[Proof of \Cref{l.stopping_times}]
Fix $\delta>0$ to be determined.  Let
\be\label{e.c092401}
	\tau_i
		= \inf\Big\{s \in [0,t] :
				\frac{1}{s}\int_0^s \rel{P_{s'}}\cdot v_i \ds'
					= 1- 3 \eps_{t,x}\Big\},
\ee
and define
\be
	\tau = \min\left\{\tau_1, \dots, \tau_{N_{t,x}}\right\}.
\ee
We first show that $\tau < t$ if $X_t \in \overline{\Vac(f_{\rm in})^c}$.  To this end, notice that
\be
	\bar P_t
		:= \frac{1}{t}\int_0^t \rel{P_s} \ds
		\in \cV_t(x,f_{\rm in}).	
\ee
As a result, there is $i$ such that $v_i$ is close to $\bar P_t$; that is,~\eqref{e.v_i_close} holds.   Thus, as long as $\eps_{t,x}$ is sufficiently small,
\be\label{e.average_alignment}
\begin{split}
	\bar P_t \cdot v_i
		&= \frac{\left|\bar P_t\right|^2 + |v_i|^2 - \left| \bar P_t - v_i\right|^2}{2}
		\geq \frac{2\left(1 - \eps_{t,x}\right)^2 - \left(\frac{\sqrt{\eps_{t,x}}}{100}\right)^2}{2}
		\geq 1 - 3\eps_{t,x}. 
\end{split}
\ee
Hence,~\eqref{e.average_alignment} shows that $\tau_i < t$ for some $i$; that is, $\tau < t$.

Let us first consider the case where $\tau = 0$.  Let $i$ be such that $0 = \tau = \tau_i$.  In this case, we find
\be
	\rel{P_0} \cdot v_i
		\geq 1 - 3 \eps_{t,x}.
\ee
The Cauchy-Schwarz inequality and the fact that $|v_i| \leq 1$ yield  
\be
	\frac{|P_0|}{\langle P_0\rangle}
		\geq\frac{|P_0|}{\langle P_0\rangle}|v_i|
		\geq \frac{P_0}{\langle P_0\rangle} \cdot v_i
		\geq 1 - 3\eps_{t,x}.
\ee
Using the speed to absolute momentum correspondence~\eqref{e.momentum_to_velocity}, this, in turn, implies that
\be
	|P_0|
		\geq \frac{1 - 3 \eps_{t,x}}{\sqrt{1 - (1 -3\eps_{t,x})^2}}
		= \frac{1 - 3 \eps_{t,x}}{\sqrt{6 \eps_{t,x} - 9 \eps_{t,x}^2}}.
\ee
Moreover, after decreasing $\theta$, we have
\be
	P_0 \cdot v_i
		\geq (1-3\eps_{t,x}) |P_0|
		\geq (1-3\eps_{t,x}) \frac{1 - 3 \eps_{t,x}}{\sqrt{6 \eps_{t,x} - 9 \eps_{t,x}^2}}
		> \frac{\rho_{t,x}}{2}.
\ee
In the last step we also used~\eqref{e.rho_x}.  The proof is, thus, finished in this case.

We now consider the case where $\tau \in (0,t)$.  Again let $i$ be such that $\tau_i = \tau$. 
Differentiating, we see that
\be
	0 \leq \tau \frac{d}{ds} \frac{1}{s} \int_0^s \rel{P_{s'}}\cdot v_i \ds' \Big|_{s=\tau}
		= \rel{P_\tau}\cdot v_i
			- \frac{1}{\tau} \int_0^\tau \rel{P_{s'}} \cdot v_i \ds'
		= \rel{P_\tau}\cdot v_i
			- \left(1 - 3\eps_{t,x}\right).
\ee
Thus we have that
\be\label{e.c092304}
	1 - 3\eps_{t,x}
		\leq \rel{P_\tau} \cdot v_i.
\ee
The argument proceeds exactly as in the previous case to find that
\be
	P_\tau \cdot v_i
		> \frac{\rho_{t,x}}{2}.
\ee
The proof is complete.
\end{proof}

\bibliographystyle{abbrv}
\bibliography{references}

\end{document}